\pdfoutput=1
\documentclass[11pt,reqno]{amsart}
\usepackage[T1]{fontenc}
\usepackage[margin=1.05in]{geometry}
\usepackage{lmodern,amsmath,amssymb,amsthm,mathtools,microtype}
\usepackage{enumitem,xcolor}
\usepackage{hyperref}
\allowdisplaybreaks[2]
\numberwithin{equation}{section}
\hypersetup{
  colorlinks=true,linkcolor=blue!55!black,citecolor=green!45!black,
  urlcolor=blue!55!black,bookmarksnumbered=true,
  pdftitle={Long-time Strichartz estimates for quadratic forms on four-dimensional tori with an application to the growth of Sobolev norms for the cubic Schr\"odinger equation},
  pdfauthor={Kailong Yang}
}
\newtheorem{theorem}{Theorem}[section]
\newtheorem{proposition}[theorem]{Proposition}
\newtheorem{lemma}[theorem]{Lemma}
\newtheorem{corollary}[theorem]{Corollary}
\theoremstyle{definition}
\newtheorem{definition}[theorem]{Definition}
\theoremstyle{remark}
\newtheorem{remark}[theorem]{Remark}
\newcommand{\T}{\mathbb T}
\newcommand{\R}{\mathbb R}
\newcommand{\Z}{\mathbb Z}

\newcommand{\N}{\mathbb N}
\newcommand{\eps}{\varepsilon}
\newcommand{\supp}{\operatorname{supp}}

\newcommand{\C}{\mathbb C}
\newcommand{\Ggood}{\mathfrak{G}_{\mathrm{good}}}
\newcommand{\dd}{\mathfrak{d}}
\newcommand{\D}{\mathcal{D}}
\newcommand{\NK}{\mathcal{N}}
\newcommand{\Il}{\mathcal{I}}

\newcommand{\wh}{\widehat}
\newcommand{\jb}[1]{\langle #1\rangle}
\newcommand{\LT}{\mathrm{LT}}
\newcommand{\AC}{\mathrm{AC}}
\newcommand{\LTS}{\mathrm{LTS}}
\newcommand{\Cenv}{C_{\mathrm{env}}}
\newcommand{\CAC}{C_{\mathrm{AC}}}
\newcommand{\loc}{\mathrm{loc}}
\DeclareMathOperator{\Var}{Var}
\DeclareMathOperator{\diag}{diag}
\setlist[enumerate,1]{label=\textup{(\arabic*)},leftmargin=*,itemsep=3pt}
\title[Long-time Strichartz estimates on four-dimensional tori]
{Long-time Strichartz estimates for quadratic forms on four-dimensional tori with an application to the growth of Sobolev norms for the cubic Schr\"odinger equation}
\author{Kailong Yang}
\address{National Center for Applied Mathematics in Chongqing,\newline
Chongqing Normal University, Chongqing 401331, China}
\email{ykailong@mail.ustc.edu.cn}
\date{}

\begin{document}
\begin{abstract}
We study scale-invariant Strichartz estimates on time intervals of
length $N^g$ for the Schr\"odinger equation associated with a fixed
real quadratic form on the four-dimensional torus. Starting from the
long-time estimates on irrational tori, we show that the problem is
governed first by an arithmetic property of the form, namely the
simultaneous approximation of its coefficients, and then by the
position of the null cone relative to the lattice. Finite projective
type is necessary for any positive time power, and it is sufficient
above the exponent determined by the maximal dimension of a definite
subspace. For the
sum of two nonsingular rational binary forms with relative coefficient
$\alpha$, we determine the supremum of the admissible time powers at
the fourth moment in terms of the irrationality exponent of $\alpha$
and the number of split forms. If one of the binary forms is nonsplit,
a positive time power exists for an arbitrary real second block if and
only if the full form has finite projective type. In signature $(2,2)$,
we give a sharp criterion in terms of rational lines and planes when
all pairwise frequency differences lie close to the null cone, and we
construct pairs of forms with the same rational coefficient span,
simultaneous approximation exponent and rational isotropic dimension,
for which the fourth moment estimates have different behavior. For
indefinite forms of rank two, we determine the optimal frequency
exponent on a unit interval for $4\le p<\infty$, up to arbitrarily
small losses, in terms of the approximation of the two normal
directions by integer vectors.
As an application to the energy-critical cubic Schr\"odinger equation on
$\mathbb T^4$, we prove polynomial bounds for the growth of higher
Sobolev norms of small-energy solutions for every positive definite form
of finite projective type.
\end{abstract}
\maketitle
\tableofcontents

\section{Introduction}\label{sec:intro}

\subsection{Background and motivations}

Strichartz estimates are useful tools to study dispersive equations.
On the Euclidean space $\mathbb R^d$ the Schr\"odinger flow satisfies
them globally in time \cite{Strichartz77}. On a torus the flow does not
disperse for all times, and one asks instead for estimates on bounded
time intervals for frequency localized data. Periodic Strichartz
estimates were initiated by Bourgain \cite{Bourgain93}. For the
Laplacian, the decoupling theorem of Bourgain and Demeter \cite{BD}
gives the critical estimate on a unit time interval with an arbitrarily
small frequency loss,
\[
 \|e^{it\Delta}f\|_{L^q([0,1]\times\mathbb T^d)}
 \lesssim_{\epsilon}N^{\frac d2-\frac{d+2}q+\epsilon}\|f\|_{L^2(\mathbb T^d)},
 \qquad q\ge\frac{2(d+2)}d,\quad \operatorname{supp}\widehat f\subset B(0,N),
\]
on rational and irrational rectangular tori, and the same bound holds
for the flow of any positive definite quadratic form
\cite[Theorem~2.4 and Remark~2.5]{BD}; this follows from the
decoupling theorem \cite[Theorem~1.1]{BD} by a linear change of
variables.

On a unit time interval these estimates do not see whether the
coefficients of the form are rational. On a longer interval they do.
If the coefficients are rational up to a common factor, then the flow
is periodic in time, and a solution which concentrates at time zero
concentrates again after every period. Hence the unit interval cannot
be enlarged by any positive power of the frequency. After Bourgain's work on irrational tori
\cite{Bourgain07}, Deng, Germain and Guth \cite{DGG} proved
estimates on time intervals of length a power of $N$ for generic
irrational rectangular tori; their discussion of refocusing explains
how simultaneous approximation of the coefficients enters the problem.
See \cite{DGGM} for generic nonrectangular two-dimensional tori and
\cite{DDMYY} for waveguide manifolds.

For indefinite forms there is a second phenomenon. For the symmetric
hyperbolic Schr\"odinger equation on rectangular tori, Liu and Zheng
\cite[Theorem~1.1]{LZ} obtained unit-time estimates which are sharp on
rational rectangular tori; in dimension four they give the bound
$N^{1/2}$ at the fourth moment. Already for a diagonal form, keeping
this bound over a longer interval depends on its arithmetic. In two
dimensions Liang, Shen and Wang \cite[Theorems~1.3 and~1.4]{LSW}
identified the role of rational null directions in fourth moment
estimates for integral diagonal forms. Thus the null cone of the form
enters as well, through its position relative to the lattice.

The results above concern either a unit time interval or almost every
form. It is still unknown which properties of a prescribed form decide
whether the unit interval can be enlarged. This is the question we
address in the present paper, in dimension four and with mixed terms
and both signs allowed.

\subsection{The problem and the main line of the paper}

Let $\mathbb T^4=\mathbb R^4/(2\pi\mathbb Z)^4$ be equipped with
normalized Haar measure. For a real symmetric matrix $G\ne0$ of order
four we consider the solution of the linear Schr\"odinger equation
\[
 U_Q(t)f(x)=\sum_{n\in\mathbb Z^4}
 e^{i(n\cdot x-tQ(n))}\widehat f(n),\qquad Q(n)=n^{\mathsf T}Gn.
\]
Throughout the paper $N\ge1$ is dyadic and
$\operatorname{supp}\widehat f\subset B(0,2N)$. We call a power $g>0$
admissible at $2<q<\infty$ if
\begin{equation}\label{window}
 \|U_Q(t)f\|_{L^q(I\times\mathbb T^4)}
 \lesssim_{G,q,g} N^{2-6/q}\|f\|_{L^2(\mathbb T^4)}
 \quad\text{for all intervals } I \text{ with } |I|\le N^g .
\end{equation}
Let $\mathcal W_q(G)$ denote the assertion that there exists such a $g$
and set
\[
 \Gamma_q(Q)=\sup\big(\{0\}\cup\{g>0:g\text{ is admissible at }q\}\big).
\]
In particular, equality of the supremum to a positive number does not
by itself give \eqref{window} at that number. Our question is the
following. For a given matrix $G$, when can the unit time interval in
the scale-invariant Strichartz estimate be enlarged by a positive power
of $N$, and how large can this power be?

We are particularly interested in the case
\[
 n_+(G)=n_-(G)=2,\qquad q=4,
\]
where $n_+(G)$ and $n_-(G)$ are the numbers of positive and negative
eigenvalues of $G$, respectively. To see the difficulty, consider the
two forms
\begin{equation}\label{eq:intro-model}
 \begin{aligned}
 Q_1(x,y)&=|x|^2-\sqrt2\,y_1^2-t_0^2y_2^2,\\
 Q_2(x,y)&=|x|^2-t_0^2|y|^2+\sqrt2(x_1y_2-x_2y_1),
 \end{aligned}
\end{equation}
where $(x,y)\in\mathbb Z^2\times\mathbb Z^2$ denotes the frequency and
$t_0\in(0,1/10)$ is a Liouville number. Both forms have the same
rational span of coefficients, the same simultaneous approximation
exponent, and neither vanishes at a nonzero rational point. We shall
show that \eqref{window} holds at $q=4$ for $Q_1$ and every
$0<g<1/1024$, whereas it fails for $Q_2$ and every $g>0$.

The form $Q_2$ vanishes on the real
plane $x=t_0y$. Approximating $t_0$ by rational numbers gives a large
set of lattice frequencies, lying in a rational plane, on which the
evolution changes very little even on a long time interval. For $Q_1$
the same Liouville number only
produces rational lines close to the null cone, which
restrict the admissible powers only for $g>1$.

This example indicates the main line of the paper. We isolate, step
by step, the properties of $G$ which decide the long-time estimate.
\begin{enumerate}[label=(\roman*)]
\item\emph{Arithmetic.} The coefficients of $G$ must not be too well
approximable by those of a rational matrix, up to a common factor.
This is necessary for every $q$, and sufficient above
an exponent determined by the signature
(Theorem~\ref{thm:general}).
\item\emph{Arithmetic and rational isotropy.} Below that exponent the
rational structure of the form matters. For sums of two rational binary
forms the answer at the fourth moment is given exactly by the
irrationality exponent of the relative coefficient and by the number
of blocks with a rational isotropic line
(Theorem~\ref{thm:binary-four}). If one block has none, the
arithmetic condition alone decides whether a positive power exists
(Theorem~\ref{thm:cone-good}).
\item\emph{Geometry.} The arithmetic invariants alone do not decide
the problem, as \eqref{eq:intro-model} shows. What enters is how close
the rational lines and planes come to the null cone, measured against
their heights (Theorem~\ref{four-geom}).
\item\emph{Degenerate geometry.} For indefinite forms of rank two the
null cone is a pair of hyperplanes, and the critical exponent is
determined by the approximation of their normals by integer vectors
(Theorem~\ref{thm:allbinary}).
\end{enumerate}

\subsection{The arithmetic condition}

For a fixed $G$ we put
\[
 r=r(G)=\dim_{\mathbb Q}\operatorname{span}_{\mathbb Q}
             \{G_{ij}:1\le i\le j\le4\}.
\]
If $r=1$, the flow is periodic. For $r\ge2$, one has to measure how well the entries
can be approximated simultaneously after rescaling.

For a real vector $u$ define
\[
 \omega(u)=\sup\left\{\nu>0:\min_{m\in\mathbb Z^{\dim u}}
 |u-m/b|_\infty<b^{-\nu}\ \text{for infinitely many }b\in\mathbb N\right\}.
\]
For a matrix $G$ we write $\omega(G)$ for this exponent of its ten
upper triangular entries divided by any fixed nonzero entry
(see Lemma~\ref{invariance}). In particular
$\omega(G)=\infty$ if $G$ is proportional to a rational matrix.
Dirichlet's theorem on simultaneous approximation gives
$\omega(G)\ge1+1/9$. We say that $G$ has \emph{finite projective type}
if $\omega(G)<\infty$, or equivalently if the normalized vector $u$
satisfies
\begin{equation}\label{eq:type}
 |u-m/b|_\infty\ge c b^{-\mu}
 \quad\text{for all }m\in\mathbb Z^{10},\ b\in\mathbb N
\end{equation}
for some $c>0$ and $2\le\mu<\infty$. For a scalar $\alpha$ we write
$\omega(\alpha)$ for the quantity defined by the display above with
$u=\alpha$. For irrational $\alpha$ this is the usual irrationality
exponent, while for rational $\alpha$ the definition gives
$\omega(\alpha)=\infty$. A fraction with infinite denominator in a
formula for a time power is understood to be zero.

\begin{theorem}[Arithmetic condition and the signature threshold]\label{thm:general}
Let $G$ be a nonzero real symmetric matrix of order four. Put
\[
 s=\operatorname{rank}G,\qquad a=\max\{n_+(G),n_-(G)\},
 \qquad p_j=2+\frac4j\quad(1\le j\le4).
\]
Then the following assertions hold.
\begin{enumerate}
\item For every $3\le q<\infty$ we have
\begin{equation}\label{eq:univupper}
 \Gamma_q(Q)\le\min\left\{2q-6,\frac{2}{\omega(G)-1}\right\}
 .
\end{equation}
In particular, finite projective type is necessary for $\mathcal W_q(G)$.
\item If $p_a<q<\infty$, then $\mathcal W_q(G)$ holds if and only if
$\omega(G)<\infty$.
\item The estimate fails for $2<q<p_s$, even on intervals of unit
length: there the left side of \eqref{window} can exceed
$N^{2-6/q}\|f\|_2$ by a positive power of $N$. If $Q$ vanishes identically on a rational subspace of dimension
$4-a$, then $\mathcal W_q(G)$ fails for $2<q\le p_a$, and
$\Gamma_q(Q)\le\frac a2\,(q-p_a)$ for $q>p_a$.
\end{enumerate}
\end{theorem}

Here a rational subspace is a real subspace spanned by
rational vectors, and a subspace on which $Q$ vanishes identically is
called totally isotropic, or a null subspace. Since $a$ is the
maximal dimension of a subspace on which $Q$ is definite, for a
nonsingular matrix the range in part (2) is $q>3$ in
the definite case, $q>10/3$ in signature $(3,1)$ or $(1,3)$, and
$q>4$ in signature $(2,2)$. In the definite case $p_s=p_a=3$, and
part (1) gives $\Gamma_3(Q)=0$; hence for a positive definite $G$,
$\mathcal W_q(G)$ holds if and only if $q>3$ and
$\omega(G)<\infty$. For a nonsingular indefinite $G$, $p_a=2(6-\nu)/(4-\nu)$ with
$\nu=\min\{n_+(G),n_-(G)\}$ is the
exponent at and above which decoupling \cite{BD17} gives unit-time estimates
with an arbitrarily small loss for diagonal forms, and part (2) says that above it the long-time problem is purely
arithmetic.

Small values of an indefinite form at single integer
vectors give a further obstruction
(Proposition~\ref{prop:small}). With a quantitative Oppenheim
theorem for generic forms of Athreya and Margulis
\cite{AM18}, it shows that for almost every form of signature $(2,2)$,
$(3,1)$ or $(1,3)$ the estimate fails for $q<22/7$, already on
intervals of unit length and with a loss $N^\epsilon$ for some small
$\epsilon=\epsilon(q)>0$, that $\mathcal W_{22/7}(G)$ fails, and that
$\Gamma_q(Q)\le(14q-44)/(10-q)$ for $22/7<q<4$
(Corollary~\ref{cor:generic}). For a
prescribed form of signature
$(2,2)$, Theorem~\ref{thm:general} does not settle in general the range
$3<q\le4$, and for almost every such form the range $22/7<q\le4$
remains open. The fourth moment is therefore the main problem, and
there the finer properties of the form appear.

For part (2) we use a level set argument as in \cite{KV}: a large
value of the kernel gives simultaneous approximations in ten
fixed directions, and dividing by one of them removes the
time variable, so that \eqref{eq:type} bounds the kernel
away from short times. The argument applies also to singular forms,
given the appropriate unit-time estimate (Proposition~\ref{transfer}).

\subsection{Rational isotropic lines: sums of two binary forms}

The simplest forms of signature $(2,2)$ with
$r=2$ are sums of two rational binary forms with an irrational relative
coefficient. For them we determine the exact supremum of the time
powers, for definite and indefinite forms alike.
A nonsingular rational binary quadratic form is said to be \emph{split}
if it vanishes at some nonzero rational vector, as $x_1x_2$ does and
$x_1^2-2x_2^2$ does not. A split form
has two rational isotropic lines, and a nonsplit form has none. We
write $x,y\in\mathbb Z^2$ for the two pairs of frequency
variables.

\begin{theorem}[Sums of two binary forms]\label{thm:binary-four}
Let $A$ and $B$ be nonsingular rational binary quadratic forms, and let
$\alpha\in\mathbb R\setminus\{0\}$. Suppose that
\[
 Q(x,y)=A(x)+\alpha B(y).
\]
If $s_0$ denotes the number of split forms among $A$ and $B$, then
\begin{equation}\label{eq:two-block-power}
 \Gamma_4(Q)=\min\left\{2-s_0,\frac{2}{\omega(\alpha)-1}\right\}.
\end{equation}
Here the second term is understood to be zero if $\omega(\alpha)=\infty$.
If $\Gamma_4(Q)=2-s_0>0$, the estimate fails at this time power.
\end{theorem}

The second term in \eqref{eq:two-block-power} is the arithmetic bound
of Theorem~\ref{thm:general}(1), since $\omega(G)=\omega(\alpha)$; the
first comes from the rational isotropic lines. For $\alpha=\sqrt2$, the
forms $(x_1^2+x_2^2)-\alpha(y_1^2+y_2^2)$, $x_1x_2+\alpha(y_1^2-2y_2^2)$
and $x_1x_2+\alpha y_1y_2$ have $\Gamma_4=2,1,0$, respectively, although all three
have signature $(2,2)$ and coefficient span $\mathbb Q+\sqrt2\,\mathbb Q$;
here $\omega(\sqrt2)=2$, and the first two suprema are not attained.
When the second term in \eqref{eq:two-block-power} is
strictly smaller than the first and positive,
Theorem~\ref{thm:binary-four} does not assert attainment or failure at
the supremum.

If one of the two forms is nonsplit and we only ask for a positive time
power, we may allow an arbitrary real quadratic form in the other two
variables, and the Diophantine condition can be stated directly in
terms of it.

\begin{theorem}[A nonsplit rational block]\label{thm:cone-good}
Let $A$ be a nonsplit nonsingular rational binary quadratic form and $H$
a real symmetric $2\times2$ matrix, possibly singular. Let $G$ be the
matrix associated with
\[
 Q(x,y)=A(x)+H[y],\qquad H[y]=y^{\mathsf T}Hy.
\]
Then $\mathcal W_4(G)$ holds if and only if there exist $c>0$ and
$2\le\mu<\infty$ such that
\begin{equation}\label{eq:cone-type}
 \max_{1\le i\le j\le2}\left|H_{ij}-\frac{a_{ij}}b\right|
 \ge c b^{-\mu}
 \qquad (b\in\mathbb N,\ a_{ij}\in\mathbb Z).
\end{equation}
In this case one has
\begin{equation}\label{eq:cone-window}
 \|U_Q(t)f\|_{L^4(I\times\mathbb T^4)}
 \lesssim_{G,g} N^{1/2}\|f\|_2,\qquad |I|\le N^g,
 \qquad 0<g<\frac{1}{512\mu},
\end{equation}
provided that $\operatorname{supp}\widehat f\subset\{|n|\le2N\}$.
\end{theorem}

In \eqref{eq:cone-window} the constants may depend on the fixed
witnesses $c,\mu$ in \eqref{eq:cone-type}. One badly
approximable entry suffices in \eqref{eq:cone-type}; this covers $Q_1$ in
\eqref{eq:intro-model}, with $A=|x|^2$ and $\mu=2$. The criterion for
matrices which are not block diagonal in the original coordinates is
Corollary~\ref{cor:cone-rational-plane}.

For the upper bounds, by Plancherel's identity applied to the square
of the solution it suffices to prove the uniform estimate
\[
 \sup_{\tau\in\mathbb R}
 \#\{n\in\mathbb Z^4: |n|\le 4N,\ |Q(n)-\tau|\le (8T)^{-1}\}
 \lesssim N^2/T,\qquad T=N^g .
\]
A pointwise divisor
estimate for the representation numbers loses a power $N^\epsilon$, so
we average the resulting multiplicative weights over the thin region
above with Selberg's upper bound sieve \cite{Ford,HR74}.

\subsection{Geometry: rational planes close to the null cone}

The pair \eqref{eq:intro-model} shows that the arithmetic invariants do
not decide the fourth moment problem in signature $(2,2)$. The role of
nearly isotropic rational planes in lattice point counting for forms of
signature $(2,2)$ has been studied in connection with the
quantitative Oppenheim problem \cite{EMM,KO}. The question
here involves a shrinking interval and a condition on all differences
of the frequencies, which permits a
two-sided estimate in terms of the restrictions of the form to rational
subspaces.

Let $G$ be nonsingular of signature $(2,2)$. For $T\ge1$
let us consider a set $S$ such that
\begin{equation}\label{pair}
 S\subset\mathbb Z^4\cap B(0,2N),\qquad
 |Q(n-n')|\le T^{-1}\quad\text{for all }n,n'\in S.
\end{equation}
We shall refer to \eqref{window} at $q=4$, with the additional assumption
$\operatorname{supp}\widehat f\subset S$ for some $S$ satisfying
\eqref{pair} with $T=N^g$, as the \emph{restricted estimate}.
The constant is required to be independent of $S$.

For a rational subspace $V$ of positive dimension set
\[
 H(V)=\operatorname{covol}_V(V\cap\mathbb Z^4),\qquad
 D(V)=\max_{\substack{v\in V\\ |v|=1}} |Q(v)|.
\]
For $k=1,2$ put
\[
 \eta_k(G)=\inf\{u\ge0:D(V)\gtrsim_{G,u} H(V)^{-u}
       \text{ for every rational }k\text{-dimensional subspace }V\},
\]
with $\inf\varnothing=\infty$.

\begin{theorem}[Rational lines and planes near the null cone]\label{four-geom}
Suppose that $G$ has signature $(2,2)$ and $g>0$ is fixed.
The restricted estimate holds at $g$ if and only if $g\le2$ and
the following two conditions hold.
\begin{enumerate}
\item For every rational plane $V$,
\begin{equation}\label{height-bound}
 D(V)\gtrsim_{G,g} H(V)^{-(2+g)/g}.
\end{equation}
\item If $g>1$, then for every rational line $L$,
\begin{equation}\label{line-bound}
 D(L)\gtrsim_{G,g} H(L)^{-(2+g)/(g-1)}.
\end{equation}
\end{enumerate}
In particular the restricted estimate holds for some positive power
if and only if $\eta_2(G)<\infty$.
\end{theorem}

Let $\Gamma_4^{\rm res}(Q)$ be the corresponding supremum with zero
adjoined. As a consequence,
\begin{equation}\label{eq:sharp-power}
 \Gamma_4(Q)\le \Gamma_4^{\rm res}(Q)
 =\min\left\{2,\frac{2}{\eta_2(G)-1},
                   1+\frac{3}{\eta_1(G)-1}\right\}.
\end{equation}
Here each fraction is taken as $+\infty$ when the corresponding
$\eta_k\le1$, and as zero when $\eta_k=\infty$; at a positive
supremum, \eqref{height-bound} and \eqref{line-bound} decide
attainment. For \eqref{eq:intro-model}, the
rational lines spanned by $(p,0,0,b)$ give $\eta_1(Q_1)=\infty$, so
that $\Gamma_4(Q_1)\le1$, while the rational planes approximating
$x=t_0y$ give $\eta_2(Q_2)=\infty$, so that $\Gamma_4(Q_2)=0$.

Thus in signature
$(2,2)$, the fourth moment estimate for arbitrary data on an interval
of length $N^g$ for some $g>0$ implies both $\omega(G)<\infty$ and
$\eta_2(G)<\infty$. Theorem~\ref{four-geom} concerns a single set as in
\eqref{pair}, not the interactions among different such sets.
Let $w_{\mathbb Q}(G)$ denote the maximal dimension of a rational
totally isotropic subspace. If $r=2$ and $w_{\mathbb Q}(G)<2$, we show
in Proposition~\ref{prop:rank-two-cone} that $\eta_2(G)\le2\omega(G)$
when $\omega(G)<\infty$, so that the geometric condition then follows
from the arithmetic one. This implication can fail for $r=3$. In
Corollary~\ref{cor:cone-pairs} we construct two pairs of forms with the
same rational coefficient span within each pair and
\[
 (r,a,\omega(G),w_{\mathbb Q}(G))=(3,2,2,0)
 \quad\text{or}\quad (3,2,2,1).
\]
In each pair only one form admits a positive time power at $q=4$.
The first pair is precisely \eqref{eq:intro-model}.
Corollary~\ref{cor:cone-iso} gives another pair with the same four
matrix eigenvalues, the same field generated by the entries, and no
nonzero rational null vectors.

\subsection{Degenerate geometry: indefinite forms of rank two}

Finally, let $G$ have one positive and one negative eigenvalue and a
two-dimensional kernel. Then $p_s=4$ and $p_a=6$, and
Theorem~\ref{thm:general} leaves in general the range $4\le q\le6$ open. Write
\[
 Q(n)=(\ell_1\cdot n)(\ell_2\cdot n)
\]
with independent vectors $\ell_1,\ell_2\in\mathbb R^4$, and put
\begin{equation}\label{eq:normal-def}
 \begin{aligned}
 \mu_{\rm n}&=\limsup_{\substack{z\in\mathbb Z^4\\ |z|\to\infty}}
 \frac{\log\big(|z|/\min_{i=1,2}\operatorname{dist}(z,\mathbb R\ell_i)\big)}
      {\log|z|},\\
 w&=\max\{0,\mu_{\rm n}-2\},\qquad q_c=6-\frac8{4+w}.
 \end{aligned}
\end{equation}
We take $\mu_{\rm n}=\infty$ if either normal direction is rational.
By Dirichlet's theorem $\mu_{\rm n}\ge4/3$ always, with equality for
almost every pair of normals (Remark~\ref{rem:normal-dirichlet}).
The number $w$ does not depend on the scaling of the two factors,
and should not be confused with $w_{\mathbb Q}(G)$.

For $2\le p<\infty$ let
\[
 S_p(N)=\sup_{\substack{\|f\|_2=1\\
               \operatorname{supp}\widehat f\subset B(0,2N)}}
        \|U_Q(t)f\|_{L^p([0,1]\times\mathbb T^4)},\qquad
 s_p=\frac12-\frac1p.
\]
\begin{theorem}[Rank two: the unit-time exponent]\label{thm:allbinary}
Let $Q$ be an indefinite quadratic form of rank two on $\mathbb R^4$.
Put $\theta=w/(w+2)$ when $w<\infty$ and $\theta=1$ when $w=\infty$.
For any $4\le p<\infty$, we have
\begin{equation}\label{allrankpower}
 \limsup_{N\to\infty}\frac{\log S_p(N)}{\log N}
 =\max\left\{2-\frac6p,\ (2+\theta)s_p\right\}.
\end{equation}
Moreover, for $2\le p<\infty$ we have
$S_p(N)\lesssim_\epsilon N^{2-6/p+\epsilon}$ for every $\epsilon>0$
if and only if $p\ge q_c$.
\end{theorem}

\begin{corollary}\label{cor:rank-two-window}
Under the assumptions of Theorem~\ref{thm:allbinary}, for any
$q_c<q<\infty$ we have
\[
          \mathcal W_q(G)\quad\Longleftrightarrow\quad
          \omega(G)<\infty.
\]
For $2<q<q_c$, the estimate $\mathcal W_q(G)$ fails. It also fails
at $q=q_c$ if $w>0$ or if $Q$ vanishes on a rational plane.
In particular these conclusions determine the whole range of $q$
when $\ker G$ is rational.
\end{corollary}

At the fourth moment one can use the approximation exponent before
taking its positive part.

\begin{proposition}\label{pr:rank-two-four}
Let $Q$ be as in Theorem~\ref{thm:allbinary} and suppose
$\mu_{\rm n}<\infty$. If $\mathcal W_4(G)$ holds with time
exponent $g>0$, then
\[
                    g\le\frac{2-\mu_{\rm n}}{\mu_{\rm n}-1}.
\]
In particular $\mu_{\rm n}=2$ excludes a positive time exponent,
even if neither normal is proportional to a rational vector.
\end{proposition}

Thus, for finite projective type, $q_c$ is the infimum of all $q$
for which \eqref{window} holds with a positive power. The endpoint
$q=q_c$ is excluded whenever $\mu_{\rm n}\ge2$: for $\mu_{\rm n}>2$ by
Corollary~\ref{cor:rank-two-window} and for $\mu_{\rm n}=2$ by
Proposition~\ref{pr:rank-two-four}. A rational null plane, in
particular a rational kernel, forces
$\mu_{\rm n}\ge2$, since one of the normals then lies in a rational
plane and Dirichlet's theorem in dimension two applies there. In
the
remaining range $4/3\le\mu_{\rm n}<2$, which contains almost every pair
of normals, the endpoint $q=4$ remains undecided in general, apart from
Proposition~\ref{pr:rank-two-four}, which at $\mu_{\rm n}=4/3$ gives only
the trivial bound $g\le2q-6=2$ of Theorem~\ref{thm:general}(1).

For the proof of Theorem~\ref{thm:allbinary} we use the broad--narrow
argument for the hyperbolic paraboloid of Guth, Maldague and Oh
\cite[Section~2]{GMO}, together
with the multilinear estimates of \cite{BCTbin} and decoupling
\cite{BD}. The lattice estimate in the model calculation in
\cite[Section~4.2]{GMO} uses a Diophantine lower bound for a particular
slope. Here the projection of $\mathbb Z^4$ onto the two factors of
$Q$ can even be dense, so we keep the other two coordinates and count
frequencies in a thin rectangle in
terms of \eqref{eq:normal-def}.

\subsection{Application to the cubic Schr\"odinger equation}\label{sec:intro-nonlinear}

In Sections~\ref{sec:tools}--\ref{sec:nonlinear} we apply Theorem~\ref{thm:general} to the cubic Schr\"odinger equation on $\T^4$. Only some admissible power in \eqref{window} is used, at an exponent in the range of Theorem~\ref{thm:general}(2), so, for positive definite $G$, no assumption on $G$ is made beyond finite projective type, which by Theorem~\ref{thm:general}(1) is necessary for \eqref{window} with any $g>0$. In this subsection we write $U_G(t)=U_Q(t)$, and $\Delta_G$ for the Fourier multiplier with symbol $-Q(n)$, so that $U_G(t)=e^{it\Delta_G}$. We also write $A_K=\{n\in\Z^4:K/2\le|n|\le2K\}$ and $B_L=\{n\in\Z^4:|n|\le L\}$. The norms and function spaces below are those of Section~\ref{sec:tools}, where $\T^4$ carries Lebesgue measure.

\emph{A bilinear estimate on long intervals.} For positive definite forms we first prove a bilinear long-time estimate.

\begin{theorem}\label{thm:bilinear}
Let $G$ be a positive definite real symmetric matrix of order four of finite projective type. Suppose $3<p_0<4$ and $0<\gamma_0<\Gamma_{p_0}(Q)$. For dyadic $1\le L\le K/16$, assume that $\wh f$ is supported in $A_K$ and $\wh h$ in $B_{2L}$. Then
\begin{equation}\label{eq:bil-intro}
\|U_G(t)f\,U_G(t)h\|_{L^2(I\times\T^4)}\lesssim_{G,p_0,\gamma_0}L\Big(\frac LK+\frac1L\Big)^{(4-p_0)/8}\|f\|_2\|h\|_2\qquad(|I|\le L^{\gamma_0}).
\end{equation}
\end{theorem}

By Theorem~\ref{thm:general}(2), $\Gamma_{p_0}(Q)>0$ for such $G$, so the hypothesis on $\gamma_0$ can be met. The form of the frequency gain occurs in the unit-interval bilinear estimates of \cite[Proposition~2.8]{HTT14} and \cite[Lemma~3.3]{KV}; Fan, Staffilani, Wang and Wilson obtained a different unit-time bilinear estimate by bilinear decoupling \cite[Theorem~1.1]{FSWW18}. In \eqref{eq:bil-intro} the constant is uniform throughout a window of length equal to a power of the \emph{lower} frequency, which is needed when two solutions at widely separated frequencies are paired. For waveguides, see \cite{DFYZZ24}.

\emph{Growth of higher Sobolev norms.} Consider the defocusing Cauchy problem
\begin{equation}\label{eq:nls}
(i\partial_t+\Delta_G)u=|u|^2u,\qquad u(0)=f,
\end{equation}
on $\R\times\T^4$, for a positive definite $G$. The cubic power is energy-critical in dimension four. The conserved quantities are the mass $M(u)=\int_{\T^4}|u|^2\,dx$ and the energy
\[
E_G(u)=\frac12\int_{\T^4}(G\nabla u)\cdot\overline{\nabla u}\,dx+\frac14\int_{\T^4}|u|^4\,dx .
\]

\begin{theorem}\label{thm:growth}
Let $s>1$ and let $G$ be a positive definite real symmetric matrix of order four of finite projective type. There exist $\gamma>0$ and $\eta_*>0$ such that, for $f\in H^s_G(\T^4)$ with $E_G(f)\le\eta_*^4$, the global solution of \eqref{eq:nls} in $C(\R;H^s_G)\cap X^1_{\loc}$ satisfies
\begin{equation}\label{eq:growth}
\|u(t)\|_{H^s_G}\le C_{G,s,f}\jb t^{(s-1)/\gamma}\qquad(t\in\R).
\end{equation}
\end{theorem}

Here $\jb t=(1+t^2)^{1/2}$, and $H^s_G$ and $X^1_{\loc}$ are defined in Section~\ref{sec:tools}. The exponent in \eqref{eq:growth} can be made explicit: one may take $\gamma=\min\{\gamma_0/8,10^{-6}\}$ for any $0<\gamma_0<\Gamma_{p_0}(Q)$, where $p_0\in(3,4)$ is the fixed exponent of Section~\ref{sec:nonlinear}. We have not tried to optimize $\gamma$. Finite projective type holds for almost every positive definite matrix and for almost every positive diagonal matrix, so that Theorem~\ref{thm:growth} applies on almost every rectangular torus $\prod_j\R/(2\pi\lambda_j\Z)$ (Remark~\ref{rem:ae-finite}).

Deng proved the corresponding small-energy theorem for the three-dimensional quintic equation on generic rectangular tori \cite{Den19}; see also \cite{DG19,DY24,DDMYY,Bor18}. Zhu \cite{Zhu} proved a bound of the form \eqref{eq:growth} on almost every rectangular four-torus, with $\gamma=10^{-7}$, from a linear estimate \cite[Proposition~4.2]{Zhu} which is stronger in form than \eqref{window} on an interval of the same length, and whose window is much longer than the one given by the proof of Theorem~\ref{thm:general}(2) (see Proposition~\ref{transfer}), but which is proved under a Diophantine condition on the side lengths, satisfied by almost every rectangular form. The new feature of Theorem~\ref{thm:growth} is that it applies to every positive definite form of finite projective type, in particular to non-rectangular tori, for which the kernel of $U_G(t)$ is not a product of one-dimensional Weyl sums; we estimate the energy increment on the whole window at once, by H\"older's inequality on the window, and prove the required spacetime bounds on the window with the help of \eqref{eq:bil-intro}, instead of summing over unit intervals (see the beginning of Section~\ref{sec:nonlinear}).

The proof uses an almost conserved quantity \cite{CKSTT02} with a multiplier increasing above a chosen frequency \cite{CKO12,Den19}, nonresonant corrections \cite{CKSTT08,CKO12}, and Deng's long-time argument \cite{Den19}. Two estimates are specific to the four-dimensional cubic equation. First, the two very low inputs generate a quadratic potential; on the union of its exceptional high-output slabs the cardinality gives a gain, and off it one of four factors has large modulation. Second, in the energy variation two high inputs of opposite signs produce a multiplier difference, while two high inputs of the same sign have a phase large enough to integrate by parts in time.

\subsection{Summary and open problems}

In signature $(2,2)$ at $q=4$, finite projective type is always
necessary, and it is also sufficient if, for some $c\ne0$, the
rational form $(G/c)|_{W_c}$ of Corollary~\ref{cor:cone-rational-plane}
has a nonsplit binary subspace. In
general $\eta_2(G)<\infty$ is necessary as
well; it follows from $\omega(G)<\infty$ when $r=2$ and
$w_{\mathbb Q}(G)<2$, but not in general for $r=3$
(Corollary~\ref{cor:cone-pairs}). It remains an interesting problem to decide whether
$\omega(G)<\infty$ and $\eta_2(G)<\infty$ together are sufficient for
$\mathcal W_4(G)$ for every form of signature $(2,2)$. For indefinite
forms of rank two, the corresponding open problem is the endpoint
$q=4$ when $4/3\le\mu_{\rm n}<2$.

In this paper we restrict ourselves to dimension four, where the
arithmetic and the geometry of the null cone can be described
explicitly. In a forthcoming paper we plan to study the corresponding
problems for real symmetric matrices in general dimension.

\subsection{Organization of the paper}

In Section~\ref{sec:prelim} we prove Theorem~\ref{thm:general}, the
obstruction coming from small
values of indefinite forms (Proposition~\ref{prop:small} and
Corollary~\ref{cor:generic}), and a sufficient condition at the
rank-one endpoint. In Section~\ref{sec:binary-four} we prove
Theorems~\ref{thm:binary-four} and~\ref{thm:cone-good}.
Section~\ref{geom} proves Theorem~\ref{four-geom} and the examples.
Finally, in Section~\ref{sec:rank-two} we prove
Theorem~\ref{thm:allbinary} and its consequences for forms of rank two.

In
Section~\ref{sec:tools} we derive from Theorem~\ref{thm:general} the
linear estimates used in the nonlinear part, and collect the function
spaces and the multipliers. Section~\ref{sec:bilinear} proves
Theorem~\ref{thm:bilinear} and the small-energy Cauchy theory for
positive definite forms. In Section~\ref{sec:energy} we bound the
increment of a modified energy, and Section~\ref{sec:nonlinear}
proves Theorem~\ref{thm:growth}.

\subsection{Notation}

In this subsection, we summarize some notations that will be used
throughout this paper. We write $A\lesssim B$ if $A\le CB$ for a
constant independent of $N$, the data and the location of the time
interval. Constants may depend on the fixed form and fixed exponents.
We write $A\asymp B$ or $A\sim B$ if both inequalities hold. The letter
$\epsilon$ denotes an arbitrarily small positive constant whose value
may change from line to line. Euclidean norms are used unless otherwise
specified.

\subsection*{Acknowledgments}
The author thanks Yangkendi Deng, Boning Di, Jiao Ma and Xilu Zhu for
helpful discussions. The author acknowledges support from the National Natural Science Foundation
of China through grants 12301296 and 12371244. He was also supported by the
Chongqing Science and Technology Commission (ncamc2022-msxm04), by the
Natural Science Foundation of Chongqing, China, under grants
CSTB2024NSCQ-MSX0867 and CSTB2024NSCQ-LZX0139, and by the Science and
Technology Research Program of Chongqing Municipal Education Commission
under grant KJZD-K202400505.

\subsection*{Statements and Declarations}
\textbf{Use of generative artificial intelligence.} The author used ChatGPT and Claude during the research process to discuss mathematical ideas and to assist with the preparation of the manuscript. All mathematical statements and proofs in the article were carefully checked and independently verified by the author. The author takes full responsibility for the accuracy and integrity of the work.

\section{Rational changes of variables and the time interval}\label{sec:prelim}

\subsection{Invariance and a necessary condition}

We first record the changes of variables which are allowed on the torus.

\begin{lemma}\label{invariance}
Let $P\in {\rm GL}_4(\mathbb Q)$ and $\lambda\in\mathbb R\setminus\{0\}$.
If $\widetilde G=\lambda P^{\mathsf T}GP$, then the two forms have the
same admissible powers at each $q$, and $\omega(\widetilde G)=\omega(G)$.
The lower bound \eqref{eq:type} is preserved with the same exponent.
Moreover, \eqref{eq:type} holds with exponent $\mu$ for the normalized
entries of $G$ if and only if it holds, with the same $\mu$, for the
ten values $Q(v)$, $v\in\mathcal V$, defined in \eqref{eq:dirs} below,
normalized by any nonzero $Q(v_0)$, and these values give the same
$\omega(G)$.
\end{lemma}

\begin{proof}
Multiplication by a nonzero constant amounts to changing the time
variable. An interval of length $C N^g$ can be covered by a bounded
number of intervals of length $N^g$. Hence we may clear the denominators
of $P$ and assume that it is integral. Set $\widetilde Q(n)=Q(Pn)$.
Given data for $\widetilde Q$, place the Fourier coefficient at $n$ at
the frequency $Pn$ for $Q$. This preserves the $L^2$ norm. The change
in the space variable is $x\mapsto P^{\mathsf T}x$, which preserves
normalized Haar measure by surjectivity. This gives one implication.

For the other implication decompose the data into the finitely many
cosets $b+P\mathbb Z^4$. On each coset we have
\[
 Q(b+Pn)=\widetilde Q(n)+2n\cdot P^{\mathsf T}Gb+Q(b).
\]
The last two terms give a translation in the space variable depending
on time and a scalar factor of modulus one. We now apply the estimate
for $\widetilde Q$ to each part and sum. In both arguments we may
increase $N$ by a fixed dyadic factor to account for the frequency support.

Write $u$ for the normalized list of the entries of $G$. The new
normalized list is $Lu/(Lu)_j$ with $L$ an invertible rational matrix
and $(Lu)_j\ne0$. We may take $L$ integral by multiplying it by a scalar.
If $p/b$ is sufficiently close to $u$, then
\[
 |(Lp)_j|\asymp b,\qquad
 \left|\frac{Lp}{(Lp)_j}-\frac{Lu}{(Lu)_j}\right|
 \lesssim |p/b-u|.
\]
Applying the same argument to the inverse transformation proves the
last two assertions. For the supremum defining $\omega$, a fixed factor
in the error is absorbed by an arbitrarily small decrease of the exponent.
This also proves independence of the normalizing entry. By polarization,
the ten entries can equally well be replaced by the ten values $Q(v)$,
normalized by any nonzero $Q(v_0)$, both in \eqref{eq:type} and in the
definition of $\omega$, since these values are obtained from the entries
by an invertible rational linear map; here
\begin{equation}\label{eq:dirs}
 \mathcal V=\{e_i:1\le i\le4\}\cup\{e_i+e_j:1\le i<j\le4\},
 \qquad v\in\mathcal V.
\end{equation}
\end{proof}

If $\omega(G)<\infty$ and $\mu>\max\{2,\omega(G)\}$, then
\eqref{eq:type} holds with constant one for all large $b$, by definition
of the supremum. No approximation can be exact since all multiples
of its denominator would then give zero error, so for each of the
finitely many smaller denominators the distance from $u$ to
$b^{-1}\mathbb Z^{10}$ is positive, and the minimum of one and these
distances times $b^\mu$ is a uniform constant. Conversely
\eqref{eq:type} excludes every exponent strictly larger than $\mu$.

\begin{proposition}\label{returns}
Any admissible $g>0$ satisfies $g\le 2q-6$ and
$\omega(G)\le 1+2/g$.
\end{proposition}

\begin{proof}
The constant solution gives $N^{g/q}\lesssim N^{2-6/q}$, which
proves the first assertion. Suppose that $\omega(G)>1+2/g$. Fix
\[
 1+2/g<L<\omega(G),\qquad \frac1g<\kappa<\frac{L}{2+g}.
\]
For some nonzero entry $A$ of $G$ we can find arbitrarily large $b$
and integral symmetric matrices $M$ such that
$\|G/A-M/b\|\lesssim b^{-L}$. Take $N$ dyadic with $N\asymp b^\kappa$.
For $|n|\le N$ and $0\le t\le N^g$ we then have
\[
 \left|tQ(n)-\frac{tA}{b}n^{\mathsf T}Mn\right|
 \lesssim_G N^{2+g}b^{-L}=o(1).
\]
Let the Fourier coefficients be constant on $[0,N/4]^4\cap\mathbb Z^4$
and zero elsewhere, normalized to have $\ell^2$ norm one. At
$t_j=2\pi jb/|A|$ all the approximating phases are integral multiples
of $2\pi$. Thus, for $|t-t_j|\le c_G N^{-2}$ and $|x|\le c_G/N$,
the real part of the solution is bounded below by a constant times $N^2$,
provided $c_G$ is sufficiently small. There are $\gtrsim_G N^g/b$
disjoint such boxes inside the time interval. Consequently
\[
 \int_0^{N^g}\!\int_{\mathbb T^4}|U_Q(t)f|^q\,dx\,dt
 \gtrsim_G \frac{N^g}{b}N^{2q-6}.
\]
Since $N^g/b\to\infty$, this contradicts \eqref{window}.
\end{proof}

\subsection{From a unit interval to a long interval}

The following proposition allows us to use a unit-time estimate with
an arbitrarily small loss. The strict inequality between the two
exponents is important.

\begin{proposition}\label{transfer}
Assume that $p_s\le p<\infty$ and for every $\epsilon>0$,
\begin{equation}\label{eq:unit}
 \|U_Q(t)f\|_{L^p([0,1]\times\mathbb T^4)}
 \lesssim_{\epsilon,G,p}N^{2-6/p+\epsilon}\|f\|_2 .
\end{equation}
Then for any $p<q<\infty$, $\mathcal W_q(G)$ holds if and only if
$\omega(G)<\infty$.
\end{proposition}

\begin{proof}
By Proposition~\ref{returns} we only need to prove sufficiency.
Fix $\mu\ge2$ for which \eqref{eq:type} holds. Let $\chi$ be a
smooth compactly supported function with $0\le\chi\le1$,
equal to one on $B(0,2)$, and put
\[
 K(t,x)=\sum_{n\in\mathbb Z^4}\chi(n/N)^2e^{i(n\cdot x-tQ(n))},
 \qquad \sigma=\frac{1}{10000\mu},\qquad h=\frac1{8\mu}.
\]
We first claim that
\begin{align}
 \|K(t,\cdot)\|_\infty&\lesssim_G N^{4-s}|t|^{-s/2}
                 &&(0<|t|\le c_G/N),\label{eq:smalltime}\\
 \|K(t,\cdot)\|_\infty&\lesssim_G N^{4-\sigma}
                 &&(c_G/N\le |t|\le 2N^h).\label{eq:moderate}
\end{align}
For \eqref{eq:smalltime}, Poisson summation gives integrals of the form
\[
 N^4\int_{\mathbb R^4}\chi(\xi)^2
 e^{i[N(x-2\pi j)\cdot\xi-tN^2Q(\xi)]}\,d\xi,\quad j\in\mathbb Z^4.
\]
Take $x\in[-\pi,\pi]^4$. For $|j|$ sufficiently large the phase
gradient has size $\gtrsim N|j|$, and repeated integration by parts
gives a summable bound $C_B N^4(N|j|)^{-B}$. For the remaining terms
we diagonalize $G$ in the integral by a rotation, with nonzero
eigenvalues $\lambda_1,\dots,\lambda_s$, and integrate the rotated
amplitude $\chi^2$ against the linear phase in the $4-s$ degenerate
variables. This leaves the integral over $\mathbb R^s$ of a function
$\phi$ against the chirp $e^{-itN^2\sum_{i\le s}\lambda_i\xi_i^2}$.
The Fourier transform of $\phi$ is a translate of the restriction of the
Schwartz function $\widehat{\chi^2}$ to an affine $s$-plane, so its
$L^1$ norm is bounded uniformly in $x$ and $j$, while the Fourier
transform of the chirp has sup norm $\lesssim_G(N^2|t|)^{-s/2}$.
By Parseval's identity and the trivial bound, the resulting bound is
$C_G N^4(1+N^2|t|)^{-s/2}$, as required.

To prove \eqref{eq:moderate}, suppose $|K(t,x)|>N^{4-\sigma}$.
Fix $v\in\mathcal V$. There are $O(N^3)$ lattice lines parallel to $v$
meeting the support. By partial summation along one of them, since
the cutoff has bounded variation, and after a complex conjugation if necessary, we obtain an interval
$J_v$ of length $O(N)$ and a real $\beta_v$ such that
\[
 \left|\sum_{m\in J_v\cap\mathbb Z}e^{2\pi i(\xi_v m^2+\beta_v m)}\right|
 \gtrsim N^{1-\sigma},\qquad \xi_v=\frac{tQ(v)}{2\pi}.
\]
By Dirichlet's
theorem choose coprime $a_v,b_v$ with
\[
 1\le b_v\le R=\lfloor N^{2-10\sigma}\rfloor,\qquad
 |\xi_v-a_v/b_v|\le (b_v R)^{-1}.
\]
Squaring the sum and first summing with the difference $j$ fixed gives
\begin{align*}
 N^{2-2\sigma}
 &\lesssim N+\sum_{1\le j\lesssim N}
       \min\{N,\|2j\xi_v\|_{\mathbb R/\mathbb Z}^{-1}\}\\
 &\lesssim (N^2/b_v+N+b_v)\log(2N).
\end{align*}
Indeed, when $b_v\ge8$, in each block of $\lfloor b_v/4\rfloor$
successive integers the points $2j\xi_v$ are separated modulo one by
at least $1/(2b_v)$, since for $0<d<b_v/4$ we have
$\|2da_v/b_v\|_{\mathbb R/\mathbb Z}\ge1/b_v$, as $b_v$ does not divide
$2d$, while $|2d(\xi_v-a_v/b_v)|\le1/(2b_v)$. The contribution per block is at most
$C(N+b_v\log(2b_v))$. Smaller denominators are immediate.
It follows that $b_v\le N^{4\sigma}$ for all large $N$.

Now let $D=\prod_{v\in\mathcal V}b_v$ and choose $v_0$ with
$Q(v_0)\ne0$. Since $R^{-1}=o(|t|)$, the integer $d_0=Da_{v_0}/b_{v_0}$
is nonzero. Dividing the approximations by the one for $v_0$ gives
\[
 |d_0|\asymp_G D|t|\lesssim_G N^{40\sigma+h},\qquad
 \max_v\left|\frac{Q(v)}{Q(v_0)}-\frac{Da_v/b_v}{d_0}\right|
 \lesssim_G N^{-2+10\sigma}|t|^{-1}\lesssim_G N^{-1+10\sigma}.
\]
By Lemma~\ref{invariance} this contradicts \eqref{eq:type}, since
$\mu(40\sigma+h)<1-10\sigma$. This proves \eqref{eq:moderate}.

We next take $\|f\|_2=1$ and choose
\[
 0<g<\min\{h,\sigma(q-p)/4\},\qquad \lambda_0=N^{2-\sigma/4}.
\]
On an interval $I$ of length $N^g$ put $E_\lambda=\{|U_Q(t)f|>\lambda\}$
and let $F$ be its indicator times the phase of the solution. By
Cauchy--Schwarz applied to the Fourier coefficients,
\[
 \lambda^2|E_\lambda|^2\le \langle K*F,F\rangle
 \lesssim L |E_\lambda|+
 (N^{4-s}L^{-s/2}+N^{4-\sigma})|E_\lambda|^2
\]
for $0<L<c_G/N$. Indeed, on time differences of size at most $L$
use the spatial $L^2$ multiplier bound and Young's inequality in time.
For the rest use \eqref{eq:smalltime} and \eqref{eq:moderate}.
For $\lambda\ge\lambda_0$ take
$L=C_G N^{2(4-s)/s}\lambda^{-4/s}\lesssim_G N^{-2+\sigma/s}$.
Choosing $C_G$ large, then $N$ large, we may absorb the second term
and obtain
\[
 |E_\lambda|\lesssim_G N^{2(4-s)/s}\lambda^{-p_s}.
\]
Since $q>p_s$ and $|U_Q(t)f|\lesssim N^2$, the contribution of these
levels to the $q$-th moment is at most
\[
 C N^{2(4-s)/s}\left(\lambda_0^{q-p_s}
 +\int_{\lambda_0}^{C N^2}\lambda^{q-p_s-1}\,d\lambda\right)
 \lesssim N^{2q-6}.
\]
On the remaining set we use \eqref{eq:unit} on $O(N^g)$ translates of
the unit interval. The group property and unitarity make the bound
uniform on these intervals. We obtain
\[
 \int_{|U_Q(t)f|\le\lambda_0}|U_Q(t)f|^q
 \lesssim_\epsilon \lambda_0^{q-p}N^{g+2p-6+p\epsilon}
 =N^{2q-6+g+p\epsilon-\sigma(q-p)/4}.
\]
Taking $\epsilon$ sufficiently small completes the proof. The argument
shows that every $0<g<\min\{1/(8\mu),(q-p)/(40000\mu)\}$ is admissible.
\end{proof}

\subsection{Proof of Theorem~\ref{thm:general}}

Part (1) follows from Proposition~\ref{returns}. For part (2), by
openness of definiteness, a basis of a definite $a$-dimensional
subspace can be approximated by rational vectors with the same
property. Completing such a rational basis to a rational basis of
$\mathbb Q^4$, and replacing $G$ by $-G$ if this subspace is negative
definite, we obtain $\widetilde G=\lambda P^{\mathsf T}GP$ with
$P\in{\rm GL}_4(\mathbb Q)$ and $\lambda=\pm1$. Lemma~\ref{invariance}
allows $\lambda=-1$. Equivalently, $U_{-Q}(t)f=U_Q(-t)f$, and this
reflection of time maps intervals to intervals of the same length. The
form $\widetilde G$ has the same rank $s$ and the same $a$ as $G$, and
by Lemma~\ref{invariance} the same admissible powers and the same
$\omega$. It therefore suffices to prove part (2) for $\widetilde G$.
Dropping the tilde, we can write
\[
 Q(u,v)=u^{\mathsf T}Au+2u^{\mathsf T}Bv+v^{\mathsf T}Cv,
 \qquad (u,v)\in\mathbb Z^a\times\mathbb Z^{4-a},
\]
with $A$ positive definite. Write $x=(x',x'')$ and
$\widehat{f_v}(u)=\widehat f(u,v)$. For fixed $v$ the mixed term
amounts to a translation by $-2tBv$ in $x'$. Taking $p=p_a$,
Bernstein's inequality in $x''$ and the triangle inequality in
$L^{p/2}_{t,x'}$ yield
\begin{align*}
 \|U_Q(t)f\|_{L^p([0,1]\times\mathbb T^4)}
 &\lesssim N^{(4-a)(1/2-1/p)}
 \left(\sum_v\|U_A(t)f_v\|_{L^p([0,1]\times\mathbb T^a)}^2\right)^{1/2}\\
 &\lesssim_{\epsilon,A}N^{2-6/p+\epsilon}\|f\|_2.
\end{align*}
In the last step we used Bourgain and Demeter
\cite[Theorem~2.4 and Remark~2.5]{BD} on the definite block at
$p=2+4/a$, and Plancherel's identity. Here $U_A$ denotes the evolution
with symbol $u^{\mathsf T}Au$. The case of a general positive
definite form in that remark follows from the decoupling theorem
\cite[Theorem~1.1]{BD} by a linear change of variables. The displayed
estimate is \eqref{eq:unit} at $p=p_a$ for the new form. Since $p_a\ge p_s$, Proposition~\ref{transfer} applies
to the new form and proves part (2) for it, and hence, by
Lemma~\ref{invariance}, for the original $G$.

We include the lower bounds for part (3). Let $W=\operatorname{im}G$,
and let $P_W$ denote orthogonal projection. Take
\[
 K=\{x\in\mathbb R^4: |x|\le N,\ |P_W x|\le 1\},\qquad
 \mathcal A=K\cap\mathbb Z^4.
\]
Averaging the number of lattice points in translates of $K/2$ and
subtracting one of these points gives $|\mathcal A|\gtrsim N^{4-s}$.
To see that $|\mathcal A+\mathcal A|\lesssim |\mathcal A|$ uniformly in $N$, take a maximal
family of disjoint translates of $K/4$ with centers in $2K$.
They lie in $9K/4$, so comparison of volumes gives at most $9^4$
centers, and by maximality the translates of $K/2$ about the same
centers cover $2K$. Subtracting a lattice point from each nonempty
part shows that each part contains at most $|\mathcal A|$ lattice points.
Since $\mathcal A+\mathcal A\subset 2K\cap\mathbb Z^4$, this gives the assertion.
Let $\widehat f=|\mathcal A|^{-1/2}{\bf1}_{\mathcal A}$. Since $|Q(n)|\lesssim_G 1$ on
$\mathcal A$, for $0\le t\le c_G$ all terms with the same spatial frequency in
$(U_Q(t)f)^2$ have small arguments. By Plancherel and Cauchy--Schwarz,
\[
 \|U_Q(t)f\|_4^4\gtrsim
 \frac{1}{|\mathcal A|^2}\sum_m({\bf1}_{\mathcal A}*{\bf1}_{\mathcal A})(m)^2
 \ge\frac{|\mathcal A|^2}{|\mathcal A+\mathcal A|}\gtrsim |\mathcal A|.
\]
Interpolation with the trivial $L^\infty$ bound for $2<q<4$ and with
the $L^2$ norm for $q\ge4$ gives
$\|U_Q(t)f\|_q\gtrsim |\mathcal A|^{1/2-1/q}$. Comparing powers of $N$ shows
that $q\ge p_s$ is necessary. More precisely, the norm in $L^q([0,c_G]\times\mathbb T^4)$
is $\gtrsim_G N^{(4-s)(1/2-1/q)}$, and $(4-s)(1/2-1/q)>2-6/q$ for
$2<q<p_s$. Hence for these $q$ the scale-invariant bound $N^{2-6/q}$
fails on $[0,c_G]$, and it fails there even with a loss $N^\varepsilon$
for $0\le\varepsilon<(4-s)(1/2-1/q)-(2-6/q)$. If a rational null space of dimension
$4-a$ exists, take instead a box of sidelength $cN$ in a fixed integer
basis of that space. This time the phases are zero for all $t$, and
we must have
\[
 g/q+(4-a)(1/2-1/q)\le 2-6/q .
\]
Equivalently $g\le\frac a2\,(q-p_a)$. For $g>0$ this forces $q>p_a$,
as desired. \qed

\subsection{Small values of indefinite forms}\label{sec:small-values}

On functions of $e\cdot x$, $e\in\mathbb Z^4\setminus\{0\}$, the flow
$U_Q$ is a one-dimensional Schr\"odinger flow with dispersion
coefficient $Q(e)$, so small values of an indefinite form give a
further obstruction. If $h\ge0$ is Borel on
$\mathbb T=\mathbb R/2\pi\mathbb Z$, then, with normalized measures,
\begin{equation}\label{eq:pushforward}
 \int_{\mathbb T^4}h(e\cdot x)\,dx=\int_{\mathbb T}h(z)\,dz,
\end{equation}
since for $h(z)=e^{ikz}$ both sides vanish unless $k=0$ ($ke\ne0$ for
$k\ne0$), and the identity extends to continuous functions by uniform
approximation and then to nonnegative Borel functions by monotone
classes.
For $0<\kappa<\infty$ and $2\le q<\infty$ put
\[
 q_*(\kappa)=\frac{2(12+5\kappa)}{8+3\kappa},\qquad
 \varepsilon_\kappa(q)=\frac{\kappa}{2+\kappa}\Big(\frac12-\frac1q\Big)
 -\Big(2-\frac6q\Big).
\]
Then $q_*$ increases from $3$ (as $\kappa\to0$) to $10/3$ (as
$\kappa\to\infty$), $q_*(2)=22/7$, and $\varepsilon_\kappa(q)$
is continuous and nondecreasing in $\kappa$, strictly increasing
for $q>2$.

\begin{proposition}[Small values of the form]\label{prop:small}
Let $G$ be a real symmetric matrix of order four, $0<\kappa<\infty$ and
$C_0\ge1$, and suppose that the inequality
\begin{equation}\label{eq:small-values}
 |Q(e)|\le C_0|e|^{-\kappa}
\end{equation}
has infinitely many solutions $e\in\mathbb Z^4\setminus\{0\}$.
\begin{enumerate}
\item Let $2<q<\infty$, and let $g>0$ be admissible at $q$. Then for
every $0\le g'\le g$ with $g'<\kappa$,
\begin{equation}\label{eq:small-nec}
 \frac{g'}q+\frac{\kappa-g'}{2+\kappa}\Big(\frac12-\frac1q\Big)
 \le2-\frac6q.
\end{equation}
Equivalently, $g'(6+2\kappa-q)\le(8+3\kappa)(q-q_*(\kappa))$. In
particular $q\ge q_*(\kappa)$, and if $q<6+2\kappa$, then
\[
 \min\{g,\kappa\}\le\frac{(8+3\kappa)(q-q_*(\kappa))}{6+2\kappa-q}.
\]
\item Let $2<q<q_*(\kappa)$. Then $\varepsilon_\kappa(q)>0$, and for
$0\le\varepsilon<\varepsilon_\kappa(q)$ there is no constant $C$ such
that
\begin{equation}\label{eq:unit-loss}
 \|U_Q(t)f\|_{L^q([0,1]\times\mathbb T^4)}\le
 CN^{2-6/q+\varepsilon}\|f\|_{L^2(\mathbb T^4)}
\end{equation}
for all dyadic $N$ and all $f$ with
$\operatorname{supp}\widehat f\subset B(0,2N)$. In particular
$\mathcal W_q(G)$ fails.
\end{enumerate}
\end{proposition}

\begin{proof}
Let $e$ solve \eqref{eq:small-values}, $R=|e|$ and
$\varepsilon_e=|Q(e)|\le C_0R^{-\kappa}$. For a dyadic $N\ge2R$ let
$K=\lfloor N/R\rfloor\in[N/(2R),N/R]$ and let $\widehat f$ be the
indicator function of $\{ke:1\le k\le K\}$. Then
$\operatorname{supp}\widehat f\subset B(0,2N)$, $\|f\|_{L^2}^2=K$, and
$U_Q(t)f(x)=w(t,e\cdot x)$ with
$w(t,z)=\sum_{k=1}^Ke^{i(kz-tk^2Q(e))}$. For $k=1+j$, $0\le j<K$,
\[
 kz-tk^2Q(e)=\big(z-tQ(e)\big)+j\big(z-2tQ(e)\big)-tj^2Q(e).
\]
If $|t|K^2\varepsilon_e\le\frac12$ and $z-2tQ(e)$ lies within
$1/(2K)$ of $2\pi\mathbb Z$, the last two terms are at most $\frac12$
each modulo $2\pi$, so $|w(t,z)|\ge K\cos1\ge K/2$. These $z$ have
normalized measure $1/(2\pi K)$, so by \eqref{eq:pushforward}, if
$T_0K^2\varepsilon_e\le\frac12$,
\[
 \|U_Q(t)f\|_{L^q([0,T_0]\times\mathbb T^4)}^q
 \ge\frac{T_0}{2\pi K}\Big(\frac K2\Big)^q .
\]
If moreover $T_0\le N^g$ with $g$ admissible at $q$, then
\eqref{window} gives
\begin{equation}\label{eq:small-ratio}
 T_0^{1/q}K^{1/2-1/q}\le C_1N^{2-6/q},
\end{equation}
with $C_1$ independent of $e$, $N$ and $T_0$.

(1) Let $0\le g'\le g$, $g'<\kappa$. For $R^{2+\kappa}\ge2C_0$ let
$N=N(e)$ be the largest dyadic integer with $2C_0N^{2+g'}\le
R^{2+\kappa}$, and $T_0=N^{g'}\le N^g$. Then
$T_0K^2\varepsilon_e\le N^{g'}(N/R)^2C_0R^{-\kappa}\le\frac12$, and
$N\ge cR^{(2+\kappa)/(2+g')}$ by maximality, with $c$ independent of
$e$. As $g'<\kappa$ this exponent exceeds one, so for large $R$ we have
$N\ge2R$ and $K\ge N/(2R)\ge c'N^{(\kappa-g')/(2+\kappa)}$. Since $q>2$,
\eqref{eq:small-ratio} gives
$N^{g'/q}N^{\frac{\kappa-g'}{2+\kappa}(\frac12-\frac1q)}\lesssim N^{2-6/q}$
for $N=N(e)$, which is unbounded along the solutions of
\eqref{eq:small-values}. This proves \eqref{eq:small-nec}.
Multiplying it by $2q(2+\kappa)$ and collecting the terms containing $g'$ gives
$g'(6+2\kappa-q)+\kappa(q-2)\le(2+\kappa)(4q-12)$, and
$(2+\kappa)(4q-12)-\kappa(q-2)=(8+3\kappa)q-2(12+5\kappa)$ gives
the second form. Then $g'=0$ gives $q\ge q_*(\kappa)$, and for
$q<6+2\kappa$ we take $g'=g$ if $g<\kappa$ and let $g'$ increase to $\kappa$
otherwise.

(2) By this computation with $g'=0$, $\varepsilon_\kappa(q)\le0$
if and only if $q\ge q_*(\kappa)$, so $\varepsilon_\kappa(q)>0$.
If \eqref{eq:unit-loss} held, $N=N(e)$ as in (1) with $g'=0$ and
$T_0=1$ would give \eqref{eq:small-ratio} with an extra factor
$N^\varepsilon$ and $K\ge c'N^{\kappa/(2+\kappa)}$, hence
$\frac{\kappa}{2+\kappa}(\frac12-\frac1q)\le2-\frac6q+\varepsilon$,
that is $\varepsilon\ge\varepsilon_\kappa(q)$, a contradiction. Finally
$\mathcal W_q(G)$ implies \eqref{eq:unit-loss} with $\varepsilon=0$.
\end{proof}

By Athreya and Margulis \cite[Theorem~1.1]{AM18}, a quantitative form
of the Oppenheim conjecture, for every $\delta>0$ and almost every
indefinite quadratic form $Q$ in $n\ge3$ variables there are
$c_Q,\varepsilon_0>0$ such that for every $0<\varepsilon<\varepsilon_0$
some $x\in\mathbb Z^n\setminus\{0\}$ has
$|x|\le c_Q\,\varepsilon^{-(\frac1{n-2}+\delta)}$ and $|Q(x)|<\varepsilon$.

\begin{corollary}[Generic indefinite forms]\label{cor:generic}
For almost every real symmetric matrix $G$ of order four of signature
$(2,2)$, $(3,1)$ or $(1,3)$ the following holds.
\begin{enumerate}
\item If $2<q<22/7$ and $0\le\varepsilon<\varepsilon_2(q)$, then
there is no constant $C$ such that \eqref{eq:unit-loss} holds for all
dyadic $N$ and all $f$ with $\operatorname{supp}\widehat f\subset
B(0,2N)$. In particular $\mathcal W_q(G)$ fails.
\item If $22/7\le q<4$, then
\[
 \Gamma_q(Q)\le\frac{14q-44}{10-q}.
\]
In particular $\Gamma_{22/7}(Q)=0$, that is, $\mathcal W_{22/7}(G)$
fails.
\end{enumerate}
\end{corollary}

Almost every such $G$ is nonsingular, and then Theorem~\ref{thm:general}(3)
already excludes $q<3$; the new range in (1) is $3\le q<22/7$. Since
$2q-6-\frac{14q-44}{10-q}=\frac{2(q-2)(4-q)}{10-q}$, the bound in (2)
improves the bound $2q-6$ of Theorem~\ref{thm:general}(1) for
$22/7\le q<4$; they agree at $q=4$.

\begin{proof}
Let $\delta>0$ and $\beta=\frac12+\delta$. By \cite{AM18} with $n=4$,
applied in each of the three open sets of matrices of the given
signatures, for almost every such $G$ there are $c_Q,\eta_0>0$ such
that for every $0<\eta<\eta_0$ some $e\in\mathbb Z^4\setminus\{0\}$ has
$|e|\le c_Q\eta^{-\beta}$ and $|Q(e)|<\eta\le(c_Q/|e|)^{1/\beta}$. If
$Q$ has a nontrivial integer zero, so do all its multiples; otherwise
the $e$ cannot stay in a finite set as $\eta\to0$. Either way
\eqref{eq:small-values} has infinitely many solutions with
$\kappa=1/\beta$ and $C_0=\max\{1,c_Q^{1/\beta}\}$. Taking
$\delta=1/j$, $j\in\mathbb N$, for almost every such $G$ this holds for
every $\kappa<2$, with $C_0=C_0(G,\kappa)$.

(1) By continuity in $\kappa$ there is $\kappa<2$ with
$\varepsilon<\varepsilon_\kappa(q)$. Then $\varepsilon_\kappa(q)>0$, hence $q<q_*(\kappa)$, and
Proposition~\ref{prop:small}(2) applies.

(2) Let $g>0$ be admissible at $q$. For $0<\kappa<2$ we have
$q<6+2\kappa$, and Proposition~\ref{prop:small}(1) gives
$\min\{g,\kappa\}\le(8+3\kappa)(q-q_*(\kappa))/(6+2\kappa-q)$.
Letting $\kappa\to2$, $\min\{g,2\}\le(14q-44)/(10-q)$, and the
right-hand side is smaller than $2$ for $q<4$. Hence
$g\le(14q-44)/(10-q)$; taking the supremum over $g$ proves (2). At
$q=22/7$ the right-hand side vanishes, so no $g>0$ is admissible.
\end{proof}

\subsection{The rank-one endpoint}

The condition involving a rational subspace in Theorem~\ref{thm:general}
cannot simply be dropped. We give a case where the lower endpoint
is attained.

\begin{proposition}\label{range-plane}
Let $G$ have rank one with image $W$. Suppose that, for some $0<\tau<1$,
\[
 \operatorname{dist}(z,W)\ge c |z|^{-\tau}
 \qquad(0\ne z\in\mathbb Z^4).
\]
Then \eqref{window} holds at $q=6$ for $0<g\le 1/\tau-1$.
In particular, for almost every line $W$ with respect to rotation
invariant measure, every rank-one form with this image admits all
$0<g<2$ at $q=6$.
\end{proposition}
\begin{proof}
Insert the multiplier $\exp(-|n|^2/(2N^2))$ in the extension operator,
which suffices since it is bounded below on the frequency ball.
In the $TT^*$ kernel let
$L=N^{-1}(1+N^4t^2)^{1/2}$ and $D_t=L^{-1}P_W+N P_{W^\perp}$.
Poisson summation and the Gaussian integral give
\[
 |K(t,x)|\lesssim_G N^4(1+N^4t^2)^{-1/4}
 \sum_{j\in\mathbb Z^4}\exp(-c_G|D_t(x-2\pi j)|^2),
\]
since the real part of $(N^{-2}+it\lambda)^{-1}$ is comparable
to $L^{-2}$ for the nonzero eigenvalue $\lambda$, and equals $N^2$
for a zero eigenvalue. For $|t|\le N^g$ the transformed lattice has
uniform separation. Indeed, if $|D_t z|<1$ for some $0\ne z\in\mathbb Z^4$,
then $|P_Wz|<L$ and $|P_{W^\perp}z|<1/N\le L$, so
$|z|<2L\lesssim N^{1+g}$ and
$|D_t z|\ge N\operatorname{dist}(z,W)\ge c'N^{1-(1+g)\tau}\ge c'$,
since $g\le1/\tau-1$, with $c'>0$ depending only on $G$ and $c$. Hence
$|D_tz|\ge\min\{1,c'\}$ for all $0\ne z\in\mathbb Z^4$, and the points
of $D_t(2\pi\mathbb Z^4)$ are $2\pi\min\{1,c'\}$-separated, uniformly
in $|t|\le N^g$.
Counting disjoint balls in successive annuli bounds the Gaussian sum
uniformly, so $\|K(t)\|_\infty\lesssim_G N^3|t|^{-1/2}$. Interpolating
with the spatial multiplier bound on $L^2$ gives an $L^{6/5}_x$ to
$L^6_x$ bound of $C_G N^2|t|^{-1/3}$. The one-dimensional
Hardy--Littlewood--Sobolev inequality in time and taking the square
root prove the assertion.

For fixed $z\ne0$, the probability of
$\operatorname{dist}(z,W)<|z|^{-\tau}$ is at most
$C|z|^{-3(1+\tau)}$, by the measure of two spherical caps on the
unit sphere in $\mathbb R^4$; the sum converges if $\tau>1/3$.
Borel--Cantelli and exclusion of the countably many exact incidences
give the lower bound for every rational $\tau\in(1/3,1)$
simultaneously, with constants depending on $\tau$ and $W$.
\end{proof}
\section{Fourth moment estimates for sums of binary forms}\label{sec:binary-four}

In this section we prove Theorems~\ref{thm:binary-four}
and~\ref{thm:cone-good}.

\subsection{Reduction to a counting problem}

We first give a sufficient condition which will be used in both proofs.

\begin{lemma}\label{lem:binary-schur}
Let $g>0$, $T=N^g$ and $\delta=1/(8T)$. Suppose that for every sufficiently
large dyadic integer $N$ we have
\begin{equation}\label{eq:binary-strip}
 \sup_{\tau\in\mathbb R}
 \#\{n\in\mathbb Z^4: |n|\le 4N,\ |Q(n)-\tau|\le\delta\}
 \lesssim N^2/T,
\end{equation}
with an implied constant independent of $N$.
Then $g$ is admissible for the fourth moment.
\end{lemma}

\begin{proof}
Let $I$ be an interval of length at most $T$. By time translation and
unitarity, we may suppose that $I$ is centered at zero. For a fixed
spatial frequency $m$, the Fourier coefficient of $(U_Q(t)f)^2$ is
\[
 \sum_n a_{m,n}e^{-it\lambda_n},\qquad
 a_{m,n}=\widehat f(n)\widehat f(m-n),\qquad
 \lambda_n=\frac{Q(m)+Q(2n-m)}{2}.
\]
Whenever $a_{m,n}\ne0$, we have $|2n-m|\le4N$, and for fixed
$m$ the vectors $2n-m$ are distinct. By \eqref{eq:binary-strip}
each interval of length $\delta$ contains at most $O(N^2/T)$
frequencies $\lambda_n$, counted with multiplicity.

With a nonnegative Schwartz function $\psi\ge1$ on $[-1,1]$,
\[
 \int_I\Big|\sum_n a_{m,n}e^{-it\lambda_n}\Big|^2\,dt
 \le \int_{\mathbb R}\psi(t/T)
        \Big|\sum_n a_{m,n}e^{-it\lambda_n}\Big|^2\,dt
 \lesssim\sum_{n,n'}\frac{T|a_{m,n}a_{m,n'}|}
                   {(1+T|\lambda_n-\lambda_{n'}|)^2}.
\]
Dividing the real line into intervals of length $\delta$ starting
at $\lambda_n$, we bound each row sum of the kernel by
$CT(N^2/T)\sum_{j\in\mathbb Z}(1+\max(|j|-1,0)/8)^{-2}\lesssim N^2$,
and likewise the column sums. Schur's test and Plancherel's
identity in space give
$\|U_Q(t)f\|_{L^4(I\times\mathbb T^4)}^4
\lesssim N^2\sum_{m,n}|\widehat f(n)\widehat f(m-n)|^2=N^2\|f\|_2^4$.
For the finitely many remaining $N$ use Cauchy--Schwarz.
\end{proof}

By Lemma~\ref{invariance}, we can make an invertible rational change
of variables in either binary form and multiply the whole phase
by a nonzero constant. Taking a rational vector on which a
nonsingular rational binary form is nonzero and a rational vector
orthogonal to it with respect to the form, we write the form as
$a(x_1^2-dx_2^2)$ with $a,d\in\mathbb Q\setminus\{0\}$.
Writing $d=Dr^2$ with $D$ a squarefree integer and
$r\in\mathbb Q\setminus\{0\}$, we arrive at $H_D(x)=x_1^2-Dx_2^2$.
When $D=1$ we use $k=x_1+x_2$, $l=x_1-x_2$, so that the form
becomes $kl$. Otherwise $H_D$ vanishes only at zero on $\mathbb Q^2$.
The scalar factors removed from the individual forms are rational
and will be included in the coefficients of the phase.

\subsection{The number of representations by a nonsplit form}

Let $D\ne0,1$ be squarefree. Define a multiplicative function $F_D$
by $F_D(1)=1$ and, for a prime $p$ and $a\ge1$, by
\[
 F_D(p^a)=
 \begin{cases}
 a+1,& p\mid 2D\ \text{or } D\text{ is a nonzero square modulo }p,\\
 1,& p\nmid2D,\ (D/p)=-1,\ a\text{ even},\\
 0,& p\nmid2D,\ (D/p)=-1,\ a\text{ odd}.
 \end{cases}
\]
Here $(D/p)$ denotes the Legendre symbol when $p$ is odd.

\begin{lemma}\label{lem:binary-weight}
Let $X=CN^2$ with $C$ sufficiently large in terms of $D$ and $C_0$.
For either choice of the sign and any integer $1\le v\le X$,
\begin{equation}\label{eq:binary-weight}
 \#\{x\in\mathbb Z^2:|x|_\infty\le C_0N,\ H_D(x)=\pm v\}
 \lesssim_{D,C_0} F_D(v)(1+\log(X/v)).
\end{equation}
Moreover, denoting by $d(v)$ the number of positive divisors of $v$,
we have
\begin{equation}\label{eq:binary-average}
 F_D(v)\le d(v),\qquad \sum_{v\le Y}F_D(v)\lesssim_D Y\quad(Y\ge1).
\end{equation}
\end{lemma}

\begin{proof}
For a solution $x=(x_1,x_2)$ put $q=\gcd(x_1,x_2)$ and $m=v/q^2$. For the primitive solution $x'=x/q$, $x_2'$ is invertible modulo $m$
and $x_1'/x_2'$ is a square root of $D$ there (for $m=1$ there is one class, and the solutions with $x_2=0$ are included). Two such solutions $x',y'$ for the same sign and class
give elements $x_1'+x_2'\sqrt D$ and $y_1'+y_2'\sqrt D$ whose quotient lies in
$\mathbb Z[\sqrt D]$ and has norm one. Indeed, if
$x_1'\equiv r x_2'$ and $y_1'\equiv r y_2'\pmod m$ with $r^2\equiv D\pmod m$,
then both $x_1'y_1'-Dx_2'y_2'$ and $x_2'y_1'-x_1'y_2'$ are
divisible by $m$. In the imaginary case there are
only finitely many such units. In the real case the absolute value
in one embedding lies between $v/(C_1 N q)$ and $C_1N/q$ by the
other embedding and the norm, successive distinct magnitudes in
the class grow by a factor bounded away from one (the units
of norm one with magnitude in $[1,2]$ form a finite set), and there
are at most two elements per magnitude. So a fixed class has
$O_D(1+\log(C_1^2N^2/v))$ elements, giving the logarithmic factor in
\eqref{eq:binary-weight} if $C\ge C_1^2$.

By the Chinese remainder theorem the number of classes summed over
$q^2\mid v$ factors locally. Let $p^a\Vert v$. For odd $p\nmid D$ there
are two roots at each positive power in the square case, by
simple-root lifting, and none in the nonsquare case; summing over
moduli $p^{a-2l}$, $0\le l\le\lfloor a/2\rfloor$ (one root for modulus
one), gives $a+1$, resp.\ $\mathbf{1}_{2\mid a}$. For odd $p\mid D$
there is one root modulo $p$ and none at higher powers. At $p=2$ there
are at most four roots at each positive power: for odd $D$ compare
two odd roots via the product of their sum and difference, one of
which has 2-adic valuation exactly one for powers at least three; for
even $D$ no root lifts modulo four. This costs at most a fixed factor
and proves \eqref{eq:binary-weight}.

Clearly $F_D(v)\le d(v)\ll_\epsilon v^\epsilon$. For the average, by quadratic
reciprocity the Legendre values $(D/P)$ for odd primes away from
$D$ agree with a nonprincipal real character $\chi$ modulo $4|D|$,
extended by zero on the primes dividing $2D$ (vary the residue at
an odd prime dividing $D$, fixing the residues modulo eight and at
the other odd prime factors, or use the characters of $-1,2,-2$ when
there is no odd prime). Since $\chi$ has bounded partial sums,
$\sum_{v\le Y}(1*\chi)(v)=\sum_{n\le Y}\chi(n)\lfloor Y/n\rfloor
=Y\sum_{n\le Y}\chi(n)/n+O(Y)=O_D(Y)$. Convolution once more with the indicator of integers supported
on the prime factors of $2D$ gives $F_D$ and preserves this
bound by a convergent finite Euler product.
\end{proof}

\subsection{An upper bound for weighted sums}

The bounded average in \eqref{eq:binary-average} alone does not
allow us to restrict the sum to a thin region. In the following
lemma, we assume a distribution estimate for small divisors, with
the error measured in terms of $R$ for the later summation over
dyadic ranges of $v$. Lemma~\ref{lem:binary-sieve} is a two-variable
bound of the type proved by Nair and Tenenbaum \cite{NT98}. We
include a proof in the form needed here, in which the main term $V$
and the error $R$ enter explicitly, so that the uniformity required
in the applications below is visible.

\begin{lemma}\label{lem:binary-sieve}
Let $j\in\{1,2\}$, $R>0$, $X=CN^2$ with $C$ fixed, and let $w$ be a
nonnegative function on $[1,X]^j\cap\mathbb Z^j$. Suppose that for
some $0<c\le1$ and $V\ge0$ we have
\begin{equation}\label{eq:binary-sieve-hyp}
 \sum_{d_i\mid v_i\ (1\le i\le j)} w(v)
 =\frac{V}{d_1\cdots d_j}+O(RN^{-c})
\end{equation}
for all integers $1\le d_i\le N^c$, with an implied constant
independent of the $d_i$.
Then for $F_i=F_{D_i}$ as in Lemma~\ref{lem:binary-weight},
\begin{equation}\label{eq:binary-sieve}
 \sum_v w(v)\prod_i F_i(v_i)\lesssim V+RN^{-c/2}.
\end{equation}
The implied constant may depend on $c$, $C$, $D_i$ and the constant
in \eqref{eq:binary-sieve-hyp}, and the conclusion is uniform over
any family of $(w,V,R)$ satisfying the hypothesis with a common
constant.
\end{lemma}

\begin{proof}
First we treat tuples from which small prime factors have been
removed. Put $\theta=c/100$, $\zeta=\theta/100$, $U=N^\theta$, $z=N^\zeta$.
For bounded $N$ take all $d_i=1$ in \eqref{eq:binary-sieve-hyp}
and use boundedness of the $F_i$ on that finite range. We may assume
$z\ge2$ and $X^2\le N^5$.
For $d=\prod d_i\le U$ and $2\le y\le z$, the mass of
the multiples in \eqref{eq:binary-sieve-hyp} for which
$\prod_i(v_i/d_i)$ has no prime factor below $y$ is
\begin{equation}\label{eq:binary-rough}
 \lesssim V/(d(\log y)^j)+U^8 RN^{-c}.
\end{equation}
To prove this, put $n=\prod_i(v_i/d_i)$. For squarefree $m$
supported on primes below $y$, divisibility of $n$ by $m$ has main
density $g_0(m)$, multiplicative with $g_0(P)=1-(1-1/P)^j$. At a
prime $P$ we impose divisibility on the first coordinate, the second
or both (also if $P$ divides some $d_i$, the new condition being
$Pd_i\mid v_i$), so inclusion-exclusion costs at most
$3^{\nu(m)}\le m^2$ errors, $\nu(m)$ being the number of distinct
prime divisors. Thus for $m\le U^2$ the mass with $m\mid n$ is
$(V/d)g_0(m)+O(m^2RN^{-c})$.
Let $\mathcal D$ be the set of these $m$ with $m\le U$, $h(P)=g_0(P)/(1-g_0(P))$
extended multiplicatively to squarefree numbers, and $\Lambda=\sum_{\mathcal D}h(m)$.
Selberg's upper bound sieve (see \cite[Section~4]{Ford} and \cite{HR74}) uses
\[
 \mathbf 1_{\{P\nmid n\text{ for all primes }P<y\}}
 \le\Big(\sum_{l\in\mathcal D,\ l\mid n}\lambda_l\Big)^2,\qquad
 \lambda_l g_0(l)=\Lambda^{-1}
 \sum_{m\in\mathcal D:\ l\mid m}\mu(m/l)\mu(m)h(m),
\]
with $\mu$ the M\"obius function, $\lambda_1=1$ and
$|\lambda_l|\le1/g_0(l)\le l$, since
$\sum_{m\in\mathcal D:\ l\mid m}h(m)\le \Lambda$ and $g_0(P)\ge1/P$. By M\"obius inversion the main coefficient is
\[
 \sum_{l,k\in\mathcal D}\lambda_l\lambda_k g_0([l,k])
 =\sum_{m\in\mathcal D}h(m)^{-1}
 \left(\sum_{l\in\mathcal D:\ m\mid l}\lambda_lg_0(l)\right)^2=\Lambda^{-1},
\]
using $1/g_0(\gcd(l,k))=\sum_{m\mid\gcd(l,k)}h(m)^{-1}$ for the first equality; for the last,
the inner sum is $\mu(m)h(m)/\Lambda$. Each least common multiple is at most $U^2$, so all
enlarged divisors are at most $U^3\le N^c$ and the total error costs
$U^2U^2U^4 RN^{-c}$. In the full Euler product
$\sum_m h(m)=\prod_{P<y}(1+h(P))=\prod_{P<y}(1-1/P)^{-j}$, over
squarefree $m$ supported on primes below $y$, the mean of $\log m$
under weights $h$ is $\sum_{P<y}g_0(P)\log P\le4\log y$, using
$\sum_{P\le y}(\log P)/P\le2\log y$ (count prime multiples in
$\log(\lfloor y\rfloor!)$). Thus, by Markov's inequality, at least
half the mass lies at $m\le y^8$, and $y^8\le z^8\le U$, giving
$\Lambda\gtrsim\prod_{P<y}(1-1/P)^{-j}\gtrsim(\log y)^j$
by retaining integers below $y$ in the harmonic sum.
This proves \eqref{eq:binary-rough}.

We next sum over the small prime factors. For fixed $L>0$,
$Y\ge\max(2,e^{4L})$ and $t=L/\log Y$ we have
$\sum_{P^+(m)\le Y} F_i(m)m^{t-1}\lesssim_{L,D_i}\log(2Y)$,
where $P^+$ denotes the largest prime factor, $P^+(1)=1$.
Indeed, for $\sigma=1+1/\log Y$, partial summation and
\eqref{eq:binary-average} bound the Euler product
$\prod_{P\le Y}(1+\sum_{a\ge1}F_i(P^a)P^{-a\sigma})
\le\sum_{m}F_i(m)m^{-\sigma}$ by $O_{D_i}(1+1/(\sigma-1))$.
Moving it to exponent $1-t$ changes its logarithm by $O_L(1)$,
because each log derivative is bounded by $C_L(\log P)/P$ using
$P^t\le e^L$, $P^{t-1}\le2^{-3/4}$ and the local divisor bound,
and we integrate over an interval of length $(L+1)/\log Y$ using
$\sum_{P\le Y}(\log P)/P\le 2\log Y$.
This also gives $t=0$, for all $Y\ge2$ after
enlarging the constant on a bounded interval.

We now decompose the tuples for which $\prod_i F_i(v_i)>0$. List the
prime factors $\le z$ of $v_1,\dots,v_j$ with multiplicity in
increasing order, for each prime first the copies from $v_1$, then
those from $v_2$. Take the longest initial segment with product at
most $U$, and let $d_i$ be the product of its copies from $v_i$.
Every selected prime except possibly the last one is taken with full
multiplicity in each coordinate; of the last one, $P$, a full block
of copies may be taken in $v_1$ and a partial block in at most one
coordinate. If $P$ is inert, that is $P\nmid2D_i$ and $(D_i/P)=-1$,
and its selected exponent in $v_i$ is odd, we remove one copy of $P$ from
$d_i$. Since $\prod_iF_i(v_i)>0$, fully taken inert primes occur
to even powers, so $\prod_iF_i(d_i)\ge1$. Moreover
$F_i(v_i)/F_i(d_i)$ is at most two to the number of copies of primes
in $v_i$ not in $d_i$: at a prime with $P^a\Vert v_i$ and
$P^{a'}\Vert d_i$ the local ratio is $(a+1)/(a'+1)\le2^{a-a'}$ when
$F_i(P^a)=a+1$, and it is one at an inert prime, where $a$ and $a'$
are even after the adjustment. If all primes up to $z$ were
taken, the number of remaining factors is $O_\zeta(1)$, and
the ratio $\prod_i (F_i(v_i)/F_i(d_i))$ is at most two to that
power. Applying \eqref{eq:binary-rough}
at $z$ and the $j$ smooth sums at $t=0$, the main term is at most
$CV(\log z)^{-j}\prod_{i}\sum_{P^+(d_i)\le z}F_i(d_i)/d_i\lesssim V$.

Otherwise the first omitted prime $P$ before adjustment satisfies
$d>U/P^2\ge N^{\theta-2\zeta}$. Selected factors are at most $P$
and remainders at least $P$. Put $L=10/\theta$, $Y_0=e^{4L}$.
For $P\le Y_0$, bound the ratio by $O(N^{\theta/10})$ via the
divisor bound and use \eqref{eq:binary-sieve-hyp} directly;
the main sum costs $O(VN^{\theta/10-(\theta-2\zeta)/4})$ by
summing $\prod F_i(d_i)d_i^{-3/4}$ over the fixed finite prime
set. For $P>Y_0$ group by $z_{b+1}<P\le z_b=N^{\zeta/b}$,
$b\ge1$, so that $z_{b+1}\ge\sqrt{z_b}>e^{2L}>2$.
The ratio is at most $2^{5(b+1)/\zeta}$ because
$\prod v_i\le X^2\le N^5$ for large $N$.
Apply \eqref{eq:binary-rough} at $z_{b+1}$ and the smooth sums at
$Y=z_b$ with the factor $d^{-t}\le\exp(-L(\theta-2\zeta)b/\zeta)$.
The main term for this group is at most
$CV(\log z_b/\log z_{b+1})^j2^{5(b+1)/\zeta}\exp(-L(\theta-2\zeta)b/\zeta)$.
Since $\log z_b/\log z_{b+1}\le2$ and $L(\theta-2\zeta)>5\log2$,
the main terms sum geometrically to $O(V)$. In all groups the
divisor bound also gives the ratio $O(N^{\theta/10})$; there are $O(\log N)$
groups and at most $U^2$ tuples of selected factors per group,
since each $d_i\le U$ and $j\le2$,
with $\prod F_i(d_i)\le U$. The total error
$O(N^{\theta/10}U^{11}RN^{-c}\log N)$ proves \eqref{eq:binary-sieve}.
\end{proof}

\subsection{Proof of Theorem~\ref{thm:binary-four}}

By the reduction in the first subsection, the two forms are now
$H_D$ or $kl$, up to nonzero rational multiples. We may interchange
the two pairs of variables. Dividing by the coefficient of the first
form, we write the second coefficient as $\pm\beta$, where $\beta>0$
is a rational multiple of $\alpha$ or $1/\alpha$. Hence
$\omega(\beta)=\omega(\alpha)$, since for approximants sufficiently
close to a nonzero number, taking the reciprocal changes the
denominator and the error by bounded factors in both directions,
and for rational multiples we just clear denominators.

\smallskip
\noindent\textit{Step 1. Necessary conditions.}
Normalizing by a nonzero coefficient of the first form leaves
rational entries and rational multiples of $\beta$, at least one
of the latter being nonzero. Thus $\omega(G)=\omega(\beta)$ by
clearing a fixed denominator, and Proposition~\ref{returns} gives
the upper bound $2/(\omega(\alpha)-1)$ in \eqref{eq:two-block-power}.

Each split block supplies a stationary line. Two such lines give a
stationary plane, and constant Fourier coefficients of $\ell^2$ norm
one on a square of side comparable to $N$ in it give fourth moment
$\gtrsim TN^2$ on a time interval of length $T$, by restricting both
phase variables to size $c/N$. This excludes every $g>0$
when $s_0=2$. One line gives fourth moment $\gtrsim N$ in space alone.

A nonsplit integral binary block has normalized data of fourth moment
$\gtrsim\log N$ per period. Take coefficients $1/L$ on
$[1,L]^2\cap\mathbb Z^2$, $L\asymp N$ small enough for the support.
Here the data are built in the coordinates of the reduction above;
by Lemma~\ref{invariance}, returning to the original coordinates
changes $N$ by a fixed factor only.
For each dyadic integer $M\le c_D L$ take $h=s(a_1,a_2)$ and
$k'=s'(Da_2,a_1)$ with $1\le s,s'\le c_D L/M$, where $(a_1,a_2)$ runs
over the $\gtrsim M^2$ primitive positive pairs with
$M/2<\max(a_1,a_2)\le M$ (the excluded proportion is at most
$1/4+\sum_{j\ge2}j^{-2}<1$). Since
$H_D(z+h+k')+H_D(z)-H_D(z+h)-H_D(z+k')=2(h_1k'_1-Dh_2k'_2)=0$,
for every $z$ in the middle third of the square the corners
$z,z+h,z+k',z+h+k'$ give resonant quadruples in the square for small
$c_D$, distinct since $h$ recovers its primitive direction and $s$,
and $k'$ then recovers $s'$. By Parseval's identity in space and
time, the fourth moment over one period is a fixed positive multiple
of the sum of
$\widehat f(n_1)\widehat f(n_2)\overline{\widehat f(n_3)\widehat f(n_4)}$
over all resonant quadruples. For nonnegative coefficients every
term is nonnegative, so this sum dominates the contribution of the
quadruples above, and each $M$ contributes
at least $c L^{-4}L^2 M^2(L/M)^2\gtrsim1$, and there are
$\gtrsim\log N$ such $M$. A fixed nonzero coefficient in front of
$H_D$ changes the period by a constant. Thus for $s_0=0$ use one
block alone, and for $s_0=1$ tensor its data with the stationary
line. The fourth moment is at least $cT N^{s_0}\log N$ for large $T$,
excluding $g\ge2-s_0$.

\smallskip
\noindent\textit{Step 2. Choice of the parameters.}
For sufficiency suppose $s_0\le1$ and take $g>0$ strictly below
both bounds. Fix $\omega(\beta)-1<\kappa<2/g$, so that
$\|h\beta\|_{\mathbb R/\mathbb Z}\ge c_\beta h^{-\kappa}$ for $h\ge1$,
where here and below $\|\cdot\|$ denotes distance to the nearest
integer. We have $\kappa>1$ by Dirichlet approximation and the uniform lower
bound follows from the definition, absorbing the finitely many
exceptions. In the rest of the proof let $X=C_Q N^2$, $T=N^g$,
$\delta=1/(8T)$ and $R=N^{2-g}$, where $C_Q$ is large enough to bound the absolute values of both
integral forms by $X$ in the frequency box $|n|_\infty\le4N$, which
contains the ball in \eqref{eq:binary-strip}, and to apply
Lemma~\ref{lem:binary-weight}. By Lemma~\ref{lem:binary-schur},
it suffices to prove \eqref{eq:binary-strip} uniformly in $\tau$.

\smallskip
\noindent\textit{Step 3. Both binary forms are nonsplit.}
After fixing signs and excluding zero values, the binary absolute
values $u,v$ satisfy $|u\pm\beta v-\tau'|\le\delta$ for a real
translate. Divide each range into dyadic intervals
$(X2^{-i-1},X2^{-i}]$, $i\ge0$, and for a pair of intervals with
indices $i,j$ let $w$ be the indicator of this strip and rectangle.
For $d_1\mid u$, $d_2\mid v$ its mass is
$V/(d_1d_2)+O_{\beta,\kappa}(d_1d_2 X^{1-1/\kappa}\log(2X))$ with
$V\lesssim R\,2^{-\max(i,j)}$. Indeed $V$ is $2\delta$ times the length of the interval of $v$
on which the central value of $u$ lies in the indicated range,
and this length is at most $C_\beta X\min(2^{-i},2^{-j})$. The two
endpoints may be moved by $O_\beta(\delta)$ at a cost of
$O_\beta(1)$ pairs, since for each $v$ at most one $u$ is possible;
these pairs are included in the error term.
Writing $v=d_2m$, we count the rotation $\beta d_2/d_1$ in a translated
arc of radius $\delta/d_1$, treating the indices $m$ in increasing
order. Let $M'$ be the number of indices $m$ not yet treated.
Dirichlet gives a reduced $A/b$ within $1/(bM')$, $1\le b\le M'$.
Since $\|h\beta d_2/d_1\|\ge\|hd_2\beta\|/d_1\gtrsim d_1^{-1}(d_2h)^{-\kappa}$, we have
$b\gtrsim (M'/d_1)^{1/\kappa}/d_2$; when the right side is less
than one, there are at most $M'\le d_2d_1^{1/\kappa}{M'}^{1-1/\kappa}$
steps in any case. The next $b$ points are within
$1/M'$ of a translated complete $b$-grid, so each step contributes
discrepancy $O(1)$ to the count, and while $M'$ stays in a dyadic range
there are $O(d_2d_1^{1/\kappa} {M'}^{1-1/\kappa})$ such steps, which proves the formula by summing over the
dyadic ranges. For
$d_1,d_2\le N^c$ the ratio of the error to $R$ is at most
$C N^{2c+g-2/\kappa}\log(2N)$, so $g<2/\kappa$ gives
\eqref{eq:binary-sieve-hyp} for some small $c>0$. Applying
\eqref{eq:binary-sieve} with the factor $O((1+i)(1+j))$ from
\eqref{eq:binary-weight}, the geometric main sum and the
power-saving error over $O(\log^2 N)$ rectangles are $O(R)$.
A zero binary value has only the origin as preimage, and then the
other value has $O_\beta(1)$ choices of multiplicity
$O_\epsilon(N^\epsilon)$.

\smallskip
\noindent\textit{Step 4. Exactly one binary form is split.}
The remaining case has $g<1$. Write the strip as
$|kl-\beta v-\tau'|\le\delta$ after taking signs, with $k,l$
of size $O(N)$ and $v=|H_D|$. The contributions from $k=0$ (boundedly
many $v$ and $O(N)$ choices of $l$) or $v=0$ (at most one $l$ per
nonzero $k$) are $O_\epsilon(N^{1+\epsilon})$. Take $k>0$ by symmetry and fix the
dyadic block $Y/2<v\le Y=X2^{-i}$. For each $k\asymp K$ in a
dyadic partition of $[1,CN]$, restrict $v$ to the interval $J_k$
given by this block and $|\beta v+\tau'|\le CN k+\delta$, of
length $O_\beta(\min(Y,NK))$. For any such $v$, at most one
$l$ occurs, and it requires $\|(\beta v+\tau')/k\|\le\delta/k$.

For $K\le k<2K$ put $H_K=\lfloor K/(4\delta)\rfloor\asymp K N^g$.
The nonnegative polynomial
$\Phi_K(x)=4H_K^{-2}|\sum_{r=0}^{H_K-1}e^{2\pi i r x}|^2$
is at least one for $\|x\|\le1/(4H_K)$ by the sine quotient, and
has constant coefficient $4/H_K$ and all coefficients at
most $4/H_K$ in modulus. Majorize the count at $v$ by
\[
 w(v)=\sum_{K}\sum_{K\le k<2K,\ k\le CN}
          \mathbf{1}_{J_k}(v)\Phi_K((\beta v+\tau')/k).
\]
For each $d_1\le N^c$ the constant coefficients contribute
$V/d_1+O(\delta\log(2N))$ on the multiples of $d_1$, where
$V=\sum_K(4/H_K)\sum_{k\asymp K}|J_k|
\lesssim\delta\sum_{K\lesssim N}\min(Y,NK)\lesssim\delta N\sqrt Y
\lesssim R\,2^{-i/2}$ by $\min(Y,NK)\le\sqrt{YNK}$.

For the distribution of these weights, expanding $\Phi_K$ we need to bound sums of
$\exp(2\pi i h\beta d_1 r/k)$ over intervals of integers $r$
with $d_1r\in J_k$; the translates only contribute unimodular factors.
For a fixed frequency $1\le h\le H_K$, summing the geometric-series
bounds over the $k$ in the block gives
\[
 \sum_{k\asymp K}\min(C'NK,\|h\beta d_1/k\|^{-1})
 \lesssim_\epsilon N^\epsilon K
       \big(\min(N,\|h\beta d_1\|^{-1})+\log(2N)\big)
       +\frac{K^2}{hd_1}.
\]
Indeed let $j$ be the nearest integer to $h\beta d_1/k$ and group
by $m=kj$. For $m\ne0$ each $m$ has $O_\epsilon(N^\epsilon)$
possible divisors $k$, since $|m|\lesssim H_K d_1+K$ is polynomially
bounded. Sum the reciprocal distances over integers $m$ within
$K$ of $h\beta d_1$, separating the nearest one. For $j=0$ use
$k/(h\beta d_1)$ directly, uniformly in $J_k$ and the translate.

To sum in $h$, fix a small $\varrho>0$ with $(2-\varrho)/\kappa>g$.
Dirichlet approximation of $\beta d_1$ with parameter
$B=\lfloor N^{2-\varrho}\rfloor$ gives a reduced $A/b$ with
$c_\beta B^{1/\kappa}/d_1\le b\le B$ and $|\beta d_1-A/b|\le 1/(bB)$.
If $0<|h-h'|\le b/2$ then
$\|(h-h')\beta d_1\|\ge\|(h-h')A/b\|-|h-h'|/(bB)\ge1/b-1/(2B)\ge1/(2b)$.
For small $c>0$ the denominator tends to infinity uniformly in
$d_1\le N^c$. Divide $[1,H_K]$ into blocks of length $\lfloor b/2\rfloor$,
the last one possibly shorter. In each block the nearest point
to zero modulo one contributes at most $N$ and the remaining
points contribute $O(\sum_{r=1}^b b/r)$. Hence
$\sum_{h\le H_K}\min(N,\|h\beta d_1\|^{-1})\lesssim(1+H_K/b)(N+b\log(2b))$.
Multiplying the geometric-series sum by $O(1/H_K)$
and summing in $h$ yields an error per $K$ bounded by
$C_\epsilon N^{2\epsilon}(\delta N+KN/b+\delta b+K)$,
since $K/H_K\asymp\delta$ and $K^2\log(2H_K)/H_K\lesssim K\log(2N)$.
Dividing by $R$ leaves, apart from this factor,
$O(N^{-1}+N^{g+c-(2-\varrho)/\kappa}+N^{-\varrho}+N^{g-1})$.
Choosing $c,\epsilon$ small in terms of the strict margins, the
sum over $K$ is $O(RN^{-c})$, which is
\eqref{eq:binary-sieve-hyp} with one variable. Now apply
\eqref{eq:binary-sieve} with the factor $O(1+i)$ from
\eqref{eq:binary-weight} and sum over the $O(\log N)$ blocks.
This proves \eqref{eq:binary-strip} and Theorem~\ref{thm:binary-four}.
\hfill$\square$

\subsection{Proof of Theorem~\ref{thm:cone-good}}\label{sec:cone-examples}

The necessity of \eqref{eq:cone-type} follows from Proposition~\ref{returns}.
Indeed, after normalization by a nonzero entry of the matrix of
$A$, the three entries of $H$ are multiplied by a fixed nonzero
rational number and the remaining entries are rational, so clearing
denominators shows that \eqref{eq:cone-type} with $\mu$ left free
is equivalent to $\omega(G)<\infty$.

We turn to the converse. By the reduction at the beginning of this
section, we can take $A=H_D$, keeping the notation $H$ for the new
second block; multiplication by a nonzero rational number preserves
\eqref{eq:cone-type} with the same $\mu$, after modifying $c$.
Since a single rotation as in the proof of
Theorem~\ref{thm:binary-four} is not available in general, we obtain
the distribution estimate required by Lemma~\ref{lem:binary-sieve}
from quadratic exponential sums.

\smallskip
\noindent\textit{Step 1. A bound for the restricted exponential sum.}
Put $\rho=1/(128\mu)$ and $e(t)=\exp(2\pi it)$.
For an integer $M\ge2$, let $\mathcal B=[-M,M]^2\cap\mathbb Z^2$.
For $\tau\in\mathbb R$ and $Y\ge1$ let
$\mathcal B_Y=\{y\in\mathcal B: |\tau-H[y]|\le2Y\}$. Uniformly in both parameters, for integers $1\le h,b\le M^\rho$,
\begin{equation}\label{eq:cone-weyl}
 \left|\sum_{y\in\mathcal B_Y}e(hH[y]/b)\right|
                  \lesssim_{H,c,\mu} M^{2-\rho}.
\end{equation}
For $M$ below a threshold depending on $H$, $c$ and $\mu$ the trivial
bound $(2M+1)^2$ suffices, so let $M$ be large.
Suppose the sum exceeds $M^{2-\rho}$ in magnitude. For each of the
three primitive vectors $v=e_1,e_2,e_1+e_2$, decompose
the restricted set into $O(M)$ lines parallel to $v$ (complete $v$
to an integer basis), each meeting the box in $O(M)$ consecutive
lattice points. The quadratic inequality retains at most two
intervals of lattice points on each line, including the cases of
linear and constant restrictions. Some such interval therefore has
a quadratic sum of magnitude $\gtrsim M^{1-\rho}$ with quadratic
coefficient $\xi=hH[v]/b$.

Dirichlet approximation with parameter $\lfloor M^{2-10\rho}\rfloor$
gives a reduced $a_v/b_v$ with $b_v\le M^{2-10\rho}$ and
$|\xi-a_v/b_v|\le \min\{b_v^{-2},2M^{-2+10\rho}/b_v\}$. The square of the modulus on the selected interval is
$O((M^2/b_v+M+b_v)\log(2M))$. Indeed, differencing bounds this
square by $O(M)$ plus a constant times the sum of
$\min(CM,\|2l\xi\|_{\mathbb R/\mathbb Z}^{-1})$
over $1\le l\le CM$. For $b_v\ge8$, divide this range into blocks
of length $\lfloor b_v/4\rfloor$; in each block the points $2l\xi$
are separated modulo one by at least $1/(2b_v)$, by comparison with
$2l a_v/b_v$, so a block contributes $O(M+b_v\log(2b_v))$.
Bounded denominators follow by the trivial estimate. If $b_v>M^{4\rho}$,
this bound would be $O(M^{2-4\rho}\log(2M))$, contradicting the lower bound
$\gtrsim M^{2-2\rho}$ for large $M$. Thus $b_v\le M^{4\rho}$ and
$|H[v]-b a_v/(h b_v)|\le 2 M^{-2+11\rho}$. Since $2H_{12}=H[e_1+e_2]-H[e_1]-H[e_2]$, multiplying by $b/h$ and
polarizing gives approximations to all entries of $H$ with common
denominator $2h\prod_v b_v\le2M^{13\rho}$ and errors
$O(M^{-2+11\rho})$. This contradicts \eqref{eq:cone-type} since
$13\mu\rho<2-11\rho$, and proves \eqref{eq:cone-weyl}.

\smallskip
\noindent\textit{Step 2. Distribution in residue classes.}
Take $M^{-\rho/4}\le\delta\le1/4$; the lower bound on $\delta$ is not
needed for \eqref{eq:cone-count} and is used only in Step~3.
For $1\le b\le M^\rho$ the number $S(b)$ of pairs
$(y,j)\in\mathcal B_Y\times\mathbb Z$ with
$|j+H[y]-\tau|\le\delta$ and $b\mid j$ obeys
\begin{equation}\label{eq:cone-count}
 S(b)=\frac{V}{b}+O_{H,c,\mu}(M^{2-\rho/2}),
 \qquad V=2\delta\,\#\mathcal B_Y.
\end{equation}
In fact, each $y$ allows at most one such integer, and the condition
selects an arc of radius $\delta/b$ for $H[y]/b$ modulo one.
Enlarge and shrink the arc at each end by $w=M^{-\rho/2}$, using the
empty arc if necessary, then convolve the two indicators with the
periodized nonnegative tent of integral one supported in $[-w,w]$.
For large $M$ these give upper and lower bounds, with integral errors
$O(w)$ and nonzero Fourier coefficients bounded by
$C |h|^{-1}\min(1,(w|h|)^{-2})$ by the squared sinc formula.
Using \eqref{eq:cone-weyl} up to $M^\rho$ and the trivial bound
above it, the error is
$O_{H,c,\mu}(M^2 w+M^{2-\rho}\log(2M)+M^2 w^{-2}M^{-2\rho})$.

\smallskip
\noindent\textit{Step 3. Summation over positive and negative values.}
Set $X=C_D M^2$ with $C_D$ large enough for \eqref{eq:binary-weight}
and to bound $|H_D(x)|$ for $|x|_\infty\le M$. We prove
\begin{equation}\label{eq:cone-strip}
 \#\{(x,y)\in\mathbb Z^2\times\mathcal B:
 |x|_\infty\le M,\ |H_D(x)+H[y]-\tau|\le\delta\}
 \lesssim_{D,H,c,\mu} R,\qquad R=\delta M^2.
\end{equation}
By \eqref{eq:cone-type}, $H$ is nonzero, so by polarization one of
the primitive directions $v$ above has $H[v]\ne0$. On a line in
this direction the real preimage of $[\tau-2Y,\tau+2Y]$ under $H$
has total length $O_H(\sqrt Y)$, by completing the square and
$\sqrt{a+b}-\sqrt a\le\sqrt b$. Consequently
$\#\mathcal B_Y\lesssim_H M(1+\sqrt Y)$. The case $H_D(x)=0$ requires $x=0$ and so costs $O_H(M)$
by this estimate with $Y=1$.

For all nonzero values use dyadic ranges $Y/2<|H_D(x)|\le Y$,
where $Y=X2^{-i}\ge1$, $i\ge0$, whose contributing $y$ belong
to $\mathcal B_Y$. It is important here to sum both signs before applying the
distribution estimate. On the positive integers define
$w_Y(u)=\sum_{\varepsilon=\pm1}
\#\{y\in\mathcal B_Y: |\varepsilon u+H[y]-\tau|\le\delta\}$,
which is supported on $u\le 2Y+\delta\le3X$. Its mass on multiples of $b$
is exactly $S(b)$ minus the contribution of $j=0$, which
is $O_H(M)$ uniformly in $b$ and $Y$. By \eqref{eq:cone-count}
and $\delta\ge M^{-\rho/4}$ this gives, with $c_*=\rho/4$,
\[
 \sum_{b\mid u}w_Y(u)=\frac{V_Y}{b}+O_{H,c,\mu}(R M^{-c_*}),
 \qquad b\le M^{c_*},\qquad
 V_Y=2\delta\,\#\mathcal B_Y\lesssim_{D,H} R\,2^{-i/2}.
\]
Apply the one-variable version of \eqref{eq:binary-sieve-hyp}--%
\eqref{eq:binary-sieve} with scale $M$, support bound $3X$ and
weight $F_D$. By \eqref{eq:binary-weight} the contribution of this
range to \eqref{eq:cone-strip} is at most
$C_D(1+i)\sum_{u\le3X} w_Y(u)F_D(u)
\lesssim_{D,H,c,\mu} (1+i)R(2^{-i/2}+M^{-c_*/2})$. The sum over $O_D(\log(2M))$ ranges is $O_{D,H,c,\mu}(R)$.

Finally, set $M=4N$ and $\delta=1/(8N^g)$. Since
$0<g<\rho/4=1/(512\mu)$, we have $M^{-\rho/4}\le\delta\le1/4$
for all sufficiently large $N$. Consequently \eqref{eq:cone-strip}
implies \eqref{eq:binary-strip}, and the assertion follows from
Lemma~\ref{lem:binary-schur}.\hfill$\square$

\subsection{A criterion in the original coordinates}

We write $G(v,w)=v^{\mathsf T}Gw$ and $G[v]=G(v,v)$.

\begin{corollary}\label{cor:cone-rational-plane}
Let $G$ be a real symmetric matrix of order four. For
$c\in\mathbb R\setminus\{0\}$ put
\[
 W_c=\{v\in\mathbb Q^4:G(v,w)\in c\mathbb Q
                         \text{ for all }w\in\mathbb Q^4\}.
\]
Suppose that for some $c$ the rational form $(G/c)|_{W_c}$
contains a nonsplit binary subspace, that is, a rational plane
on which it has no nonzero rational zero. This holds in particular
if the restriction has rank at least three. Then $\mathcal W_4(G)$ holds if and only if $\omega(G)<\infty$.
If \eqref{eq:type} holds for $\mu$, then every $0<g<1/(512\mu)$
is admissible.

More explicitly, write $G=\sum_{i=1}^r\alpha_i G_i$, with rational
matrices $G_i$ and $\alpha_i$ a rational basis of the coefficient
span. It suffices to test $c=\sum_i t_i\alpha_i$ for nonzero
$t\in\mathbb Q^r$. For any $j$ with $t_j\ne0$ one has
\[
 W_c=\bigcap_{i=1}^r \ker_{\mathbb Q}(t_jG_i-t_iG_j),\qquad
 (G/c)|_{W_c}=(G_j/t_j)|_{W_c}.
\]
\end{corollary}

\begin{proof}
If $W_c$ contains the required plane, then $G[v]/c$ is rational
and nonzero at any nonzero rational $v$ in the plane, so
$c$ belongs to the coefficient span. For such $c$, equating
coefficients of $\alpha_i$ in $Gv=cw$, $w\in\mathbb Q^4$, gives
$G_i v=t_i w$ for all $i$; taking $w=G_jv/t_j$ proves both formulas.
The restriction to $W_c$ is rational, so at rank at least three
rational diagonalization supplies two nonzero entries of the same
sign and hence a definite rational plane. In general let $V$ be
the plane in the hypothesis. Its restriction is nonsingular, as a
singular rational matrix has a nonzero rational kernel vector, and
the equations of $V^{\perp_G}$ are rational after division by $c$
by the definition of $W_c$. Hence $\mathbb Q^4=V\oplus V^{\perp_G}$
rationally, even if $G$ is singular, and in a basis respecting this
sum $G/c$ becomes $A\oplus H$ with $A$ nonsplit rational binary.
Conversely such a rational change of basis puts the first plane
inside $W_c$. By Lemma~\ref{invariance} these changes preserve the
estimate and the exponent in \eqref{eq:type}. Normalize by a nonzero
rational entry of $A$. Clearing fixed denominators shows that
\eqref{eq:type} for the whole list is equivalent to
\eqref{eq:cone-type} for $H$ with the same $\mu$: an approximation
to $H$ extends to the normalized list after multiplying the common
denominator by a fixed integer, and conversely one retains the
entries of the second block and undoes the rational scaling. The
conclusion now follows from Theorem~\ref{thm:cone-good}.
\end{proof}

\section{Approximation of the null cone by rational subspaces}\label{geom}

\subsection{The number of frequencies}

Let $P_Q(N,T)$ denote the largest cardinality of a set satisfying
\eqref{pair}. Let $V$ be a rational subspace of dimension $k$.
In an orthonormal basis of $V$ the restriction of $Q$ is represented
by a real symmetric matrix. Denote the absolute values of its eigenvalues,
in decreasing order, by $\sigma_1(V),\ldots,\sigma_k(V)$.
In particular $\sigma_1(V)=D(V)$ for $k\ge1$. Put
\[
 R=N\sqrt T,\qquad
 B_V(R)=H(V)\prod_{i=1}^k\max\{1,R\sqrt{\sigma_i(V)}\}
\]
and $B_{\{0\}}(R)=1$. We first give a counting lemma which is valid
for every real symmetric $G$ of order four.

\begin{lemma}\label{lem:volume}
For all $T\ge1$ we have
\begin{equation}\label{volume}
 P_Q(N,T)\asymp \max_{0\le k\le4}
 \sup_{\substack{V\ {\rm rational}\\ \dim V=k}}\frac{N^k}{B_V(R)}.
\end{equation}
\end{lemma}

\begin{proof}
For the lower bound let $K\subset V$ be a box centered at zero with
axes along the eigenvectors of the restriction and half-lengths
\[
 c\min\{N,(T\sigma_i(V))^{-1/2}\},\qquad 1\le i\le k,
\]
where the second quantity is infinite for a zero eigenvalue.
Choosing $c$ sufficiently small, the points of $K\cap\mathbb Z^4$
satisfy \eqref{pair}. Some translate of $K/2$ contains at least
$2^{-k}\operatorname{vol}_k(K)/H(V)$ lattice points by averaging over
a fundamental domain in $V$. Subtracting one of them puts all the
differences in $K$, even when the shortest side of $K$ is very small.

Conversely, fix a nonempty $S$ as in \eqref{pair} and translate one
of its elements to the origin. Write $S'$ for the translated set
and $V$ for its linear span. We may assume $k=\dim V\ge1$.
Among all $k$-tuples in $S'$ choose $v_1,\ldots,v_k$ with maximal
parallelotope volume $J$, and let $F:\mathbb R^k\to V$ have these
columns. By Cramer's rule and the maximality of $J$, $S'\subset F[-1,1]^k$. The lattice
$F\mathbb Z^k$ has index $J/H(V)$ in $V\cap\mathbb Z^4$ and each
coset has at most $3^k$ representatives in this box. Hence
\begin{equation}\label{eq:index}
 |S|\le 3^k J/H(V).
\end{equation}
On the other hand $|v_i|\le4N$, and polarization gives
\[
 2v_i^{\mathsf T}Gv_j=Q(v_i)+Q(v_j)-Q(v_i-v_j).
\]
All three terms are controlled by \eqref{pair}. Consequently
\[
 \|F\|\lesssim N,\qquad \|F^{\mathsf T}GF\|\lesssim T^{-1}.
\]
Let $j$ be the number of $\sigma_i(V)>R^{-2}$ and $W$ the span of
the corresponding eigenvectors. For $j>0$ take an orthonormal basis
of $F^{-1}W$ and let $F_1$ be the restriction of $F$ to this basis.
If $J_1$ is its $j$-dimensional Jacobian, then
\[
 J_1^2\prod_{i=1}^j\sigma_i(V)
   =|\det(F_1^{\mathsf T}G F_1)|\lesssim T^{-j}.
\]
This identity follows by expressing the columns of $F_1$ in the
orthonormal eigenbasis of $W$. Completing the basis of $F^{-1}W$ to
an orthonormal basis of $\mathbb R^k$ gives
\[
 J\le J_1\|F\|^{k-j}\lesssim
 N^{k-j}\prod_{i=1}^j(T\sigma_i(V))^{-1/2}.
\]
For $j=0$ the same bound follows directly from $\|F\|\lesssim N$.
Combining this with \eqref{eq:index} proves \eqref{volume}.
\end{proof}

\begin{lemma}\label{lem:moment}
Let $M_Q(N,T)$ denote the supremum of the fourth moment
$\int_I\int_{\mathbb T^4}|U_Q(t)f|^4\,dx\,dt$ over $\|f\|_2=1$,
$|I|\le T$ and data supported in frequency on one set as in
\eqref{pair}. Then
\[
 M_Q(N,T)\asymp T P_Q(N,T).
\]
\end{lemma}

\begin{proof}
For the upper bound, Cauchy--Schwarz gives
$\|U_Q(t)f\|_\infty\le |S|^{1/2}$, and the spatial $L^2$ norm is one.
This bound uses \eqref{pair} only through $|S|\le P_Q(N,T)$, so the
content of the lemma lies in the lower bound.
For the lower bound take a subspace for which the right hand side
of \eqref{volume} is attained within a factor two, and take the box
$K$ in the proof of Lemma~\ref{lem:volume}. Write $A=K\cap\mathbb Z^4$.
Then $|A|\gtrsim P_Q(N,T)$ by the averaging in that proof, since
$\operatorname{vol}_k(K)/H(V)\asymp N^k/B_V(R)$. Also $|A+A|\lesssim |A|$:
decompose $2K$ into a bounded number of translates of $K/2$, and subtract a
lattice point from each nonempty piece. The zero space gives $A=\{0\}$.

Set $\widehat f=|A|^{-1/2}{\bf1}_A$. Since $0\in A$, we have
$|Q(n)|\le 1/T$ for $n\in A$. Therefore for $0\le t\le T/10$,
\begin{align*}
 \|U_Q(t)f\|_{L^4_x}^4
 &=\frac{1}{|A|^2}\sum_m
 \left|\sum_{\substack{n,n'\in A\\n+n'=m}}
 e^{-it(Q(n)+Q(n'))}\right|^2\\
 &\gtrsim |A|^{-2}\sum_m({\bf1}_A*{\bf1}_A)(m)^2
 \ge\frac{|A|^2}{|A+A|}\gtrsim |A|.
\end{align*}
Integrating in time finishes the proof.
\end{proof}

\subsection{Proof of Theorem~\ref{four-geom}}

Take $T=N^g$. By Lemma~\ref{lem:moment} the desired estimate amounts to
\begin{equation}\label{eq:P-target}
 P_Q(N,N^g)\lesssim N^{2-g}.
\end{equation}
The zero space forces $g\le2$. The full space in \eqref{volume}
contributes $O_G(T^{-2})$. Any three-dimensional subspace $V$ meets
both the positive and the negative spectral planes of $G$ nontrivially.
By the min--max principle the restriction of $Q$ to $V$ has an eigenvalue
at least the smallest positive eigenvalue of $G$ and one at most the
largest negative eigenvalue of $G$. Since $H(V)\ge1$, this gives
$B_V(R)\gtrsim_G R^2$, so the contribution is at most
$C_G N^3/R^2=C_G N/T\le C_G N^{2-g}$, which is acceptable.

It remains to consider $k=1,2$. Let
\[
 \lambda_k=k-2+g .
\]
For $\lambda_k\le0$ there is nothing to prove since $H(V)\ge1$ by
the Gram determinant. For $\lambda_k>0$, we claim that
\[
 B_V(N^{1+g/2})\gtrsim N^{\lambda_k}\quad\text{for every }N,V
 \quad\Longleftrightarrow\quad
 D(V)\gtrsim H(V)^{-(2+g)/\lambda_k}\quad\text{for every }V
\]
in the given dimension. Indeed, if $D(V)=0$, the left hand side is
impossible as $N\to\infty$. If $0<D(V)<1$, take $N$ dyadic with
$N\le D(V)^{-1/(2+g)}<2N$. Then every factor in the product defining
$B_V$ equals one, so
\[
 H(V)\gtrsim N^{\lambda_k}\gtrsim D(V)^{-\lambda_k/(2+g)} .
\]
The remaining case $D(V)\ge1$ is immediate. Conversely we need only
consider $H(V)<N^{\lambda_k}$. Retaining just the largest absolute
eigenvalue, we find
\begin{align*}
 B_V(R)&\ge H(V)R\sqrt{D(V)}
 \gtrsim N^{1+g/2}H(V)^{1-(2+g)/(2\lambda_k)}\\
 &\ge N^{1+g/2+\lambda_k-(2+g)/2}=N^{\lambda_k}.
\end{align*}
Here we used $2\lambda_k\le2+g$, which follows from $g\le2$.
This proves the equivalence, hence \eqref{eq:P-target} under exactly
the stated conditions. For planes the required exponent is $1+2/g$,
and for lines it is $1+3/(g-1)$ when $g>1$.
If $u$ is admissible in the definition of $\eta_k$, so is every $u'>u$,
since $H(V)\ge1$. Hence \eqref{height-bound} holds if $1+2/g>\eta_2$
and fails if $1+2/g<\eta_2$, that is, it holds for $g<2/(\eta_2-1)$ and
fails for $g>2/(\eta_2-1)$, with the conventions following
\eqref{eq:sharp-power}. Likewise \eqref{line-bound} holds for
$1<g<1+3/(\eta_1-1)$ and fails for $g>1+3/(\eta_1-1)$. Together with
$g\le2$ this proves \eqref{eq:sharp-power}. Finally, if $\eta_2<\infty$,
the restricted estimate holds at every $g\le1$ with $1+2/g>\eta_2$,
since \eqref{line-bound} is then void, while the estimate at some $g>0$
gives $\eta_2\le1+2/g$. This is the last assertion of the theorem. \qed

\subsection{The coefficient span and rational null planes}

Recall that $r$ is the dimension over
$\mathbb Q$ of the span of the entries of $G$. When $r=2$ there is a useful relation
between the exponents in Theorems~\ref{thm:general} and~\ref{four-geom}.
The quantities $H(V)$, $D(V)$ and $\eta_k(G)$ make sense for every real
symmetric $G$, and the next proposition uses no hypothesis on the signature.

\begin{proposition}\label{prop:rank-two-cone}
Suppose that the entries of $G$ span a
two-dimensional rational vector space. Suppose that the simultaneous
exponent $\omega$, defined as above after division by a fixed nonzero
entry, is finite. If there is no rational totally isotropic plane,
then
\[
 \eta_2(G)\le 2\omega.
\]
\end{proposition}
\begin{proof}
Divide by the chosen entry, writing $G/c=A+\alpha B$ with $A,B$
rational symmetric and $\alpha$ an irrational entry of $G/c$.
The irrationality exponent of $\alpha$ is $\omega$. Indeed,
simultaneous approximation implies approximation of this entry,
and conversely a rational approximation $p/b$ to $\alpha$ gives
simultaneous approximations of denominator $Cb$ and errors at most
$C|\alpha-p/b|$, with $C$ a fixed positive integer clearing all
denominators and bounding all entries of $B$ in modulus.
Fixed factors disappear on taking the supremum of exponents.

Let $u,v$ be a lattice basis of $V\cap\mathbb Z^4$.
The minors $p_{ij}=u_i v_j-u_j v_i$ satisfy
$\sum_{i<j}p_{ij}^2=H(V)^2$ by the Gram determinant identity.
Pick $i,j$ with $p_{ij}\ne0$. The integral vectors
$z_i=u_i v-v_i u$ and $z_j=u_j v-v_j u$ span $V$, by their
$i,j$ coordinates, and each has norm at most $H(V)$.
Some pairing $z_a^{\mathsf T}Gz_b$ of these vectors is nonzero
since the plane is not totally isotropic. Multiplication by $C/c$
gives a nonzero number $m+n\alpha$ with integral coefficients of
size $O_G(H(V)^2)$. For every $\nu>\omega$ its modulus is
$\gtrsim_{G,\nu} H(V)^{-2(\nu-1)}$. When $n\ne0$ this follows
by applying $|\alpha-p/q|\gtrsim_{G,\nu}q^{-\nu}$ with $q=|n|$,
and when $n=0$ it follows from integrality. But the pairing has
modulus at most $D(V)H(V)^2$, by the operator norm of the symmetric
compression to $V$. Hence $D(V)\gtrsim_{G,\nu}H(V)^{-2\nu}$.
Taking the infimum proves the proposition.
\end{proof}

We next show what changes when $r=3$.

\begin{corollary}\label{cor:cone-pairs}
For each of the pairs of integers $(r,w_{\mathbb Q})=(3,0)$ and $(3,1)$ there
exist two nonsingular four-dimensional forms with signature $(2,2)$,
rational coefficient-span dimension $r$, simultaneous approximation
exponent two and maximal dimension $w_{\mathbb Q}$ of a rational totally isotropic
subspace, of which just one admits a positive time power at $q=4$.
Their rational coefficient spans agree within each pair.
\end{corollary}
\begin{proof}
Fix a positive Liouville number $t_0<1/10$, so that for arbitrarily
large integers $j$ there are $b_j\to\infty$ and integers $p_j$ with
$0<|t_0-p_j/b_j|<b_j^{-j}$. Such a number is transcendental by
Liouville's theorem.

In the pair with $w_{\mathbb Q}=0$, resp.\ $w_{\mathbb Q}=1$, the first form is
$|x|^2-y^{\mathsf T}M^{(0)} y$, resp.\ $|x|^2-y^{\mathsf T}M^{(1)} y$, for
$x,y\in\mathbb Z^2$, where
\[
 M^{(0)}=\begin{pmatrix}\sqrt2&0\\0&t_0^2\end{pmatrix},
 \qquad
 M^{(1)}=\begin{pmatrix}\sqrt2&t_0\\t_0&1\end{pmatrix}.
\]
Both matrices are positive definite. The entry $-\sqrt2$ gives
\eqref{eq:cone-type} with $\mu=2$ by the difference of squares, so
both first forms admit \eqref{eq:cone-window}. Take as the respective
second forms
\begin{align*}
 R^{(0)}(x,y)&=|x|^2-t_0^2|y|^2+\sqrt2(x_1y_2-x_2y_1),\\
 R^{(1)}(x,y)&=(x-t_0y)\cdot(x+\operatorname{diag}(1,2)y)
                               +\sqrt2(x_1y_2-x_2y_1).
\end{align*}
Each is positive definite on $\{y=0\}$ and negative definite on
$\{x=0\}$, which forces the claimed inertia. Their coefficient spans
equal those of their partners, with respective bases
$(1,\sqrt2,t_0^2)$ and $(1,\sqrt2,t_0)$, independent by transcendence.
In the case $w_{\mathbb Q}=0$ comparison of rational coefficients in either zero
equation forces $x=y=0$. In the first form with $w_{\mathbb Q}=1$ any rational zero
has $y_1=0$ and $|x|^2=y_2^2$. There is a rational zero line, and
projection to $y_2$ is injective on any rational totally isotropic
subspace. For $R^{(1)}$, any nonzero rational zero has $y\ne0$ and
$x_1y_2-x_2y_1=0$, so $x=\lambda y$ with
\[
 \lambda=-\frac{y_1^2+2y_2^2}{y_1^2+y_2^2}
\]
by setting the coefficient of $t_0$ equal to zero, and these choices
also suffice. A rational zero plane would project isomorphically onto the $y$
plane and define a linear map $y\mapsto x$ carrying every rational
vector to a parallel vector. Such a map is scalar, by testing the two
coordinate vectors and their sum, while the displayed ratio is
nonconstant.

For the simultaneous exponent normalize by the unit entry. The
presence of $\sqrt2$ or $\sqrt2/2$ up to sign bounds it above by two.
Conversely choose convergents $a_j/h_j$ of $\sqrt2$ with
$h_j\asymp b_j^{\sqrt j}$, possible because consecutive denominators
of $[1;2,2,\ldots]$ have ratios at most three, and substitute them and
$p_j/b_j$ for $\sqrt2$ and $t_0$. The common denominator $2b_j^2h_j$
gives errors $O(b_j^{-j}+h_j^{-2})$, smaller than
$(2b_j^2h_j)^{-\nu}$ for every fixed $\nu<2$ and all large $j$.

Finally both second forms vanish on the real plane $x=t_0y$, so the
rational planes $x=(p_j/b_j)y$, of height at most $p_j^2+b_j^2$ and
restriction norm $O(b_j^{-j})$, give $\eta_2=\infty$. By
Theorem~\ref{four-geom} neither second form admits a positive time
power. We give the data explicitly to illustrate the obstruction.

Fix any proposed $g>0$, choose $\beta>\max\{1,2/g\}$ and dyadic
$N\asymp b_j^\beta$, and write $b=b_j$, $p=p_j$,
$L=\lfloor N/(4b)\rfloor\asymp N/b$, since $N/b\to\infty$. Give the $L^2$ modes $(p z,b z)$,
$z\in\{1,\ldots,L\}^2$, equal coefficients $1/L$. They belong to
the frequency ball, and their temporal phases up to $N^g$
are $O(N^{2+g}b^{-j})=o(1)$ by evaluating the quadratic
forms on $x=(p/b)y$. In spatial coordinates $(X,Y)$ restrict the
two components of $pX+bY$ modulo $2\pi$ to $[-1/(10L),1/(10L)]$.
The measure is comparable to $L^{-2}$ by integration in each $Y_i$
since $b$ is a nonzero integer. The spatial phases then have magnitude
at most $1/5$ modulo $2\pi$, so the wave has magnitude at least
$L/2$ for large $j$. The fourth moment is at least a constant times
$N^g L^2$, exceeding any fixed multiple of $N^2$ since
$N^g/b^2\to\infty$. This rules out every positive power.
\end{proof}

\subsection{Two matrices with the same eigenvalues}

One may ask whether keeping the four eigenvalues fixed could
distinguish the two behaviors. Here we compare the spectra of the real
matrices themselves, not those of the operators on the torus.

\begin{corollary}\label{cor:cone-iso}
There are two real symmetric four by four matrices with identical
eigenvalues counted with multiplicity, signature $(2,2)$, coefficient-span dimension
four, simultaneous approximation exponent two and no nonzero
rational null vectors. Their entries generate the same field over
$\mathbb Q$. One admits \eqref{eq:cone-window} for every
$0<g<1/1024$, while the other admits no positive power.
\end{corollary}
\begin{proof}
Choose an irrational number $t=[0;10,1,c_3,c_4,\ldots]$ with
convergents $p_j/b_j$, taking $c_{j+1}$ for $j\ge2$ to be a
positive multiple of three larger than $b_j^j$. The convergent
error is less than $1/(c_{j+1}b_j^2)$, so $t$ is Liouville.
The first two convergents after zero are $1/10,1/11$, and the
recursion modulo three shows that neither $p_j$ nor $b_j$
is divisible by three for $j\ge1$. Hence $p_j^2+b_j^2$ is never
a square for these indices.

Set
\[
 \rho=t^2,\qquad h=\sqrt{1+\rho},\qquad \tau=th,\qquad \varpi_l=lt+h
 \quad(l=1,2).
\]
Take the two matrices
\[
 G_1=I_2\oplus(-M),\qquad
 M=(2+3\rho+2\tau)I_2+2
   \begin{pmatrix} \varpi_1&\rho+\tau\\\rho+\tau&-\varpi_1\end{pmatrix},
\]
\[
 G_2=\begin{pmatrix}1&0\\0&-\rho\end{pmatrix}
       \oplus\begin{pmatrix}-3&2\varpi_2\\2\varpi_2&-5\rho-4\tau\end{pmatrix}.
\]
Since $\rho+\tau=t\varpi_1$ and $h\varpi_1=1+\rho+\tau$, the eigenvalues of $M$ are
$\rho$ and $4+5\rho+4\tau$. The second block of $G_2$ has trace
$-3-5\rho-4\tau$ and determinant $-4-5\rho-4\tau$, since $\varpi_2^2=1+5\rho+4\tau$,
which proves the spectral and signature assertions.

The coefficient spans of $G_1,G_2$ have bases $(1,\rho,\tau,\varpi_l)$ for $l=1,2$
respectively. For $G_1$ one recovers $\rho$ by subtracting $2+M_{12}$
from half the trace of $M$, and the rest is immediate. A rational
dependence $A+B\rho+E\tau+C\varpi_l=0$ gives $P_1(t)+hP_2(t)=0$ for the polynomials
$P_1(X)=A+BX^2+lCX$, $P_2(X)=C+EX$. Transcendence of $t$ gives
$P_1(X)^2=(1+X^2)P_2(X)^2$, which forces both polynomials to vanish by
parity of the multiplicity of $X^2+1$. Unlike in
Corollary~\ref{cor:cone-pairs}, the two spans differ: $\varpi_2-\varpi_1=t$,
and a relation $t=A+B\rho+E\tau+C\varpi_1$ gives in the same way
$C=E=0$ and then $A+Bt^2=t$, which is impossible. Both generated fields equal
$\mathbb Q(t,h)$ since $t=(l\rho+\tau)/\varpi_l$. In the equation for a rational null vector
of $G_1$, the coefficient of $\rho$ on the last two coordinates is
negative definite, with eigenvalues $-1,-5$, so those coordinates
vanish, and then so do the other two. For $G_2$ the coefficient of $\rho$
forces the second and fourth coordinates to vanish, leaving
$z_1^2=3z_3^2$, impossible for a nonzero rational vector.

We verify the exponent including the uniform lower bound at two.
The argument is written once for both matrices, with the parameter $l$.
If the ten upper triangular entries of $G_1$ (case $l=1$), resp.\ of
$G_2$ (case $l=2$), normalized by the unit entry in position $(1,1)$,
admit common-denominator approximations with
denominator $b$ and errors at most $\epsilon b^{-2}$, the fixed
rational linear recovery formulas give approximants $\rho',\tau',\varpi'$ of
common denominator $Cb$, with $C$ a fixed positive integer, and errors
$O(\epsilon b^{-2})$. For sufficiently small fixed $\epsilon$ the
identities
\[
 (\tau')^2=\rho'(1+\rho'),\qquad
 (\varpi')^2=1+(1+l^2)\rho'+2l\tau'
\]
hold exactly, since the residuals are $O(\epsilon b^{-2})$
and belong to $(Cb)^{-2}\mathbb Z$. Put
$t'=(l\rho'+\tau')/\varpi'$ and $h'=\varpi'-lt'$, so that
$(t')^2=\rho'$ and $(h')^2=1+\rho'$. The denominator $q$ of $t'$ in
lowest terms satisfies $q\lesssim b$, and
$|t'-t|\lesssim\epsilon b^{-2}<1/(2q^2)$ on decreasing
$\epsilon$, with $t'>0$. Legendre's continued fraction theorem
makes $t'$ a convergent $p_j/b_j$ with $j\ge1$. This is impossible
since $(b_jh')^2=b_j^2+p_j^2$ would be a rational square and
hence an integer square.

For the reverse bound put $t_j=p_j/b_j$ and $h_j=\sqrt{1+t_j^2}$.
Dirichlet approximation with parameter $B_j=\lfloor b_j^{\sqrt j}\rfloor$
gives $m_j/n_j$ with $1\le n_j\le B_j$ and error at most
$1/(n_jB_j)$ from $h_j$. Since $h_j$ is irrational, the difference
of squares bounds this error below by $c/(b_j^2 n_j^2)$, so
$n_j\gtrsim B_j/b_j^2$. Substituting $t_j$ and $m_j/n_j$ for $t,h$
gives common denominator $b_j^2 n_j$ and errors
$O(b_j^{-j}+b_j^2/B_j^2)$, less than $(b_j^2 n_j)^{-\nu}$ for every
$\nu<2$ and large $j$. The simultaneous exponent is therefore exactly
two.

For $G_1$ the uniform lower bound is exactly \eqref{eq:cone-type} for $-M$
with $\mu=2$, since the remaining normalized entries of $G_1$ are $0$
and $1$. So Theorem~\ref{thm:cone-good} gives the asserted
positive time range. Both blocks of $G_2$ vanish on $(t,1)$, so in
coordinate order $(x_1,y_1,x_2,y_2)$ the form vanishes on $x=ty$.
As in Corollary~\ref{cor:cone-pairs}, the rational planes
$x=(p_j/b_j)y$ give $\eta_2=\infty$, and Theorem~\ref{four-geom}
excludes every positive power.
\end{proof}

\section{Indefinite forms of rank two}\label{sec:rank-two}

In this section we prove Theorem~\ref{thm:allbinary},
Corollary~\ref{cor:rank-two-window} and
Proposition~\ref{pr:rank-two-four}, following the broad--narrow
argument of \cite[Section~2]{GMO}. We retain the two remaining integer
coordinates throughout, and for a narrow contribution we iterate in
the area of the rectangle and use approximation of its normal to
estimate the number of frequencies at the last step.

\subsection{A lattice point estimate}

Fix $4\le p\le6$. By reversing time we may work with the phase
$n\cdot x+tQ(n)$. Write
\[
        u=\ell_1\cdot n,\qquad v=\ell_2\cdot n,\qquad Q(n)=uv.
\]
Choose two of the original integer coordinates $m=(m_1,m_2)$ so
that $n\mapsto(u,v,m)$ is invertible. Throughout the proof the
implicit constants may depend on this choice. Put
\[
 \Delta(z)=|z|\min_{i=1,2}\operatorname{dist}(z,\mathbb R\ell_i).
\]
For $w<\infty$ the definition of $\mu_{\rm n}$ gives
$\Delta(z)\gtrsim_\epsilon|z|^{2-\mu_{\rm n}-\epsilon}$, hence
\begin{equation}\label{eq:Dnormal}
 \Delta(z)\gtrsim_{\epsilon}|z|^{-w-\epsilon},
 \qquad 0\ne z\in\mathbb Z^4.
\end{equation}
Here $\Delta(z)>0$, since by our convention neither normal direction is
rational when $w<\infty$.

Consider boxes $R$ in the $(u,v,m)$ coordinates, with sides parallel
to the axes and of lengths at most $N$. Denote by $H(R)$ the product
of the first two side lengths. We use half-open intervals when
partitioning a box and include the last endpoint when necessary.

\begin{lemma}\label{lem:rank-flat}
For any $0<\alpha<1$, if $H(R)\le N^\alpha$, then
\[
 \#\{n\in\mathbb Z^4:(u,v,m)\in R\}
       \lesssim_{\epsilon}N^{2+\theta+\alpha+\epsilon}.
\]
\end{lemma}

\begin{proof}
Interchanging the two factors if necessary, we may assume that the
first side is the longer one. Enlarge it to length $a$ if necessary so
that $1\le a\le N$. We take $a=1$ if both sides are smaller than one.
Dividing the second side into intervals of length at most $1/a$, we
obtain $O(N^\alpha)$ boxes which, after enlargement, have side lengths
$a,a^{-1},N,N$.

We work in the original $n$ coordinates. If the lattice points in
one such box span an affine space of dimension at most two, their
number is $O(N^2)$ by separation. In dimension four, triangulate
their convex hull with all the points as vertices. There are at least
$|\mathcal P|-4\ge|\mathcal P|/5$ simplices, where $\mathcal P$ is the set of
points and $|\mathcal P|\ge5$. Each simplex has volume at
least $1/4!$ by the determinant formula. Since the volume of the box
is $O(N^2)$, this gives the same bound.

It remains to consider the case of affine dimension three. Write
the hyperplane as $z\cdot n=k$, with $z$ a primitive integer
normal. The direction lattice has covolume $|z|$. In fact, a basis
of this lattice is completed to a unimodular basis by adjoining a
vector pairing to one with $z$, whose height above $z^\perp$ is
$1/|z|$. Let $e_{m_j}$ be the coordinate vector corresponding to
$m_j$. Write
\[
 z=c_1\ell_1+c_2\ell_2+b_1 e_{m_1}+b_2 e_{m_2},\qquad
 R_z=\max\{ a|c_1|, |c_2|/a,N|b|\}.
\]
The width of the box in the unit normal direction is comparable to
$R_z/|z|$. Take the convex hull of its hyperplane section and a
vertex at distance at least half this width from the hyperplane.
The volume of the resulting pyramid is bounded by the volume of
the box. Hence the three-dimensional measure of the section is
$O(N^2|z|/R_z)$. Triangulating now in the direction lattice gives
at most $C N^2/R_z$ lattice points.

We may assume that $R_z$ is smaller than a sufficiently small fixed
constant. Since $|z|\ge1$, we have $|c_2|\sim |z|$ and hence
\[
 |z|\lesssim a R_z\le N R_z,\qquad
 \Delta(z)\lesssim |z|\left(\frac{R_z}{a}+\frac{R_z}{N}\right)
             \lesssim R_z^2 .
\]
For finite $w$, \eqref{eq:Dnormal} gives
\[
 (N R_z)^{-w-\epsilon}\lesssim_{\epsilon}R_z^2,
 \qquad R_z^{-1}\lesssim_\epsilon
        N^{(w+\epsilon)/(w+\epsilon+2)}.
\]
For $w=\infty$, we simply use $R_z^{-1}\lesssim N$. Summing over
the $O(N^\alpha)$ boxes proves the lemma.
\end{proof}

\subsection{Reduction to a transverse estimate}

Let $\mathcal L(N)$ be the supremum of the unit interval operator
norm over all the boxes $R$ just defined. Spatial measures are
normalized. Translating the support by an integer vector $h$ only
introduces a modulation and the spatial translation $2tGh$, by
the identity
\[
 Q(n+h)=Q(n)+2n\cdot Gh+Q(h).
\]
Consequently $\mathcal L(N)$ and $S_p(N)$ dominate one another
after dilating $N$ by a fixed factor. Indeed, we can translate any
nonempty support so as to contain the origin. Write $\Gamma_*$ for
their common upper exponent, so that
\[
 \mathcal L(N)\lesssim_\epsilon N^{\Gamma_*+\epsilon}
 \quad\text{for every }\epsilon>0.
\]
This exponent is finite by Cauchy--Schwarz. We shall prove the
upper bound in \eqref{allrankpower} by contradiction. Assume that
\begin{equation}\label{contra-binary}
 \Gamma_*>\max\{2-6/p,(2+\theta)s_p\},\qquad
 \Gamma_*'=\Gamma_*-2s_p>1-4/p.
\end{equation}
Choose $0<\alpha<1$ so small that $(2+\theta+\alpha)s_p<\Gamma_*$.
When $H(R)\le N^\alpha$, Lemma~\ref{lem:rank-flat} and interpolation
between the spatial $L^2$ and $L^\infty$ bounds give
\begin{equation}\label{eq:rank-flat-norm}
 \|U_Q(t)f\|_{L^p([0,1]\times\mathbb T^4)}
 \lesssim_\epsilon N^{(2+\theta+\alpha)s_p+\epsilon}\|f\|_2
\end{equation}
for data supported in $R$.

Suppose that $H=H(R)=a_1a_2>N^\alpha$, where $a_1,a_2$ are the first two
side lengths. Set $u=u_0+a_1\xi$ and
$v=v_0+a_2\eta$, with $0\le\xi,\eta\le1$. Since
\[
 t u v=t u_0 v_0+t a_1 v_0\xi+t a_2 u_0\eta+tH\xi\eta,
\]
a linear change of spatial coordinates followed by a translation
depending on $t$ reduces the sum, up to a unimodular factor, to
\begin{equation}\label{eq:F-normal}
 F(X,Y,Z,W)=\sum_n c_n e^{i(X\xi_n+Y\eta_n+Z\xi_n\eta_n+W\cdot m_n)},
 \qquad Z=Ht .
\end{equation}
We use normalized Haar measure on the transformed spatial torus in
$(X,Y,W)$ and normalized Lebesgue measure on an interval of length
$H$ in $Z$. Denote the $L^p$ norm with these measures, followed by
the supremum over such intervals, by $\|\cdot\|_{p,H}$. The
absolute values of the sums are periodic in the full spatial lattice.
A translation of any of the variables only modulates the coefficients.
In particular the supremum over time intervals has no effect on
the operator norm.

For fixed $W$, let $x=(X,Y,Z)$ and put
\[
 [f]_{r,L;M}(x)=\left(\int_{\mathbb R^3}
       |f(x+y,W)|^r \left(1+\frac{|y|}{L}\right)^{-M}
                      \frac{dy}{L^3}\right)^{1/r},
 \qquad [f]_{r,L}=[f]_{r,L;100}.
\]
For $L\le H$, integrating local averages in the centers recovers
the global norm up to a constant. For the upper bound, Fubini and
translation invariance give
$\|[f]_{p,L;M}\|_{p,H}\lesssim_M\|f\|_{p,H}$ for $M>3$.
Conversely, integrate the centers over the full spatial torus and
the time interval enlarged by $L$ at each end, which is covered by
three intervals of length $H$, and restrict the shifts to $|y|\le L$,
which gives a lower bound by a constant times the original integral.
The same holds for averages over balls. We use these facts at fixed
$W$ followed by integration over the full spatial torus.

\begin{lemma}\label{lem:transverse-binary}
Suppose \eqref{contra-binary} holds. Let $F_i$, $1\le i\le3$, be
three sums of the form \eqref{eq:F-normal}, attached to subsets of one
box $R$ with $H(R)>N^\alpha$, with coefficient vectors
of $\ell^2$ norm one. Assume that for every choice of a point
$(\xi_i,\eta_i)$ in each of the three supports we have
\[
 \left|\det\big((-\eta_i,-\xi_i,1)_{i=1}^3\big)\right|\ge\nu>0.
\]
There is $\kappa>0$ independent of $\nu$ such that
\begin{equation}\label{trans-gain}
 \left\|\prod_{i=1}^3 |F_i|^{1/3}\right\|_{p,H}
       \lesssim_\nu N^{\Gamma_*-\kappa}.
\end{equation}
\end{lemma}

\begin{proof}
For dyadic $K$ sufficiently large depending on $\nu$, subdivide the unit square into squares $J$
of side $1/K$ and denote the corresponding subsums by $F_{i,J}$.
In this proof set $r_0=2p/3$ and write
\begin{align*}
 B_i(K;r,L,M)&=\left(\sum_J [F_{i,J}]_{r,L;M}^2\right)^{1/2},\\
 A(K)&=\sup_{h_1,h_2,h_3\in\mathbb R^3}
 \left\|\prod_{i=1}^3 B_i(K;r_0,K,100)(\,\cdot+h_i,W)^{1/3}
 \right\|_{p,H}.
\end{align*}
The translations are taken in $(X,Y,Z)$ independently for the
three inputs.

For each $K\le N$, $L>0$ and $M>3$, we claim that
\begin{equation}\label{eq:rank-B}
 \|B_i(K;p,L,M)\|_{p,H}
 \lesssim_M\mathcal B(K)=K^{2s_p}\mathcal L(N/K)
       \lesssim_\epsilon N^{\Gamma_*+\epsilon}K^{-\Gamma_*'} .
\end{equation}
Indeed Minkowski and Fubini give the square sum of the subsum norms.
Each subsum has first two sides at most $N/K$. Partition the remaining
$m$ coordinates into $O(K^2)$ disjoint blocks of side $N/K$.
The sum of the block functions maps $\ell^2(L^p)$ to $L^p$ with
norm $O(K^{2s_p})$ on these supports. To see this, insert smooth
multipliers in $m$ which equal one on the respective blocks and
vanish off their doubled blocks, with kernels of uniformly bounded
$L^1$ norm by periodization. The resulting summation operator is
bounded from $\ell^2(L^2)$ to $L^2$ by bounded overlap and costs
$O(K)$ at infinity by Cauchy--Schwarz, so interpolation gives
the claim. Now every smaller box is bounded by $\mathcal L(N/K)$,
and the coefficient norms sum in squares. This also bounds $A(K)$
by H\"older.

For $K^2\le H$ and $K^2\le N$ we shall prove
\begin{align}
 \left\|\prod_i |F_i|^{1/3}\right\|_{p,H}
   &\lesssim_{\nu,\epsilon}K^{1-3/p+\epsilon} A(K),\label{setup-bin}\\
 A(K)&\lesssim_{\nu,\epsilon}K^\epsilon
 A(K^2)^\lambda\mathcal B(K)^{1-\lambda},
 \qquad \lambda=1/(p-2).\label{inflate-bin}
\end{align}

\smallskip
\noindent\emph{The initial scale.}
For \eqref{setup-bin} multiply each input by a common Schwartz cutoff
equal in modulus to at least one on a ball of radius $K$ with Fourier
support of radius $c_\nu/K$. Plancherel and bounded overlap in the
base bound the resulting Fourier $L^2$ norm by
$C_\nu K^{3/2}(\sum_J[F_{i,J}]_{2,K}^2)^{1/2}$ at the ball center.
The support is within vertical thickness $O(c_\nu/K)$ of the graph.
Denote the localized function by $G_i$ and slice its Fourier
transform by writing
\[
 g_{i,\rho}(\xi,\eta)=\widehat G_i(\xi,\eta,\xi\eta+\rho).
\]
For $c_\nu$ sufficiently small the enlarged supports are still
transverse. The multilinear restriction estimate of Bennett, Carbery
and Tao \cite[Theorem~1.16]{BCTbin} gives, on a ball $B_K$ of radius
$K$ in $\mathbb R^3$,
\begin{align*}
 \int_{B_K}\prod_{i=1}^3|F_i|
 &\lesssim_{\nu,\epsilon}K^\epsilon
      \prod_{i=1}^3\int_{|\rho|\lesssim c_\nu/K}\|g_{i,\rho}\|_2\,d\rho\\
 &\lesssim_{\nu,\epsilon}K^\epsilon\prod_{i=1}^3
                 K^{-1/2}\|\widehat G_i\|_2.
\end{align*}
Indeed, Fourier inversion in the last variable contributes only a
factor $e^{iZ\rho}$ to each extension operator. Inserting the
Plancherel bound and dividing by $|B_K|$ cancels all the powers of
$K$ except $K^\epsilon$. On the other hand, Fourier inversion gives
\[
 \|F_i\|_{L^\infty(B_K)}\lesssim_\nu K^{-1/2}\|\widehat G_i\|_2
        \lesssim_\nu K B_i(K;2,K,100)
\]
at the ball center. Interpolation of the normalized $L^3$ and
$L^\infty$ bounds for the geometric mean yields $K^{1-3/p+\epsilon}$.
Increasing the inner exponent to $r_0$ and integrating in the centers
proves \eqref{setup-bin}.

\smallskip
\noindent\emph{Ball inflation.}
For \eqref{inflate-bin} we first show that, on every ball $B$ of
radius $K^2$ and center $x_0$,
\begin{equation}\label{eq:bin-inflation}
 \left(\frac1{|B|}\int_B\prod_i B_i(K;r_0,K,100)^{p/3}\right)^{1/p}
 \lesssim_{\nu,\epsilon}K^\epsilon\prod_i
 B_i(K;r_0,K^2,40)(x_0)^{1/3}.
\end{equation}
For each $J$ tile $\mathbb R^3$ by tubes of dimensions $K,K,K^2$
with long axis normal to the graph at the center of $J$. Retain
the tubes $T$ meeting $B$ and put
\[
 b_{i,J,T}=\sup_{x\in T}[F_{i,J}]_{r_0,K}^{r_0}(x),\qquad
 a_{i,J}=[F_{i,J}]_{r_0,K^2;40}(x_0).
\]
We have
\begin{equation}\label{eq:bin-tube}
             \frac1{|B|}\sum_T b_{i,J,T}|T|\lesssim a_{i,J}^{r_0}.
\end{equation}
Indeed, after modulation the Fourier support is in a dual box of
sides $O(K^{-1}),O(K^{-1}),O(K^{-2})$ in these axes. Reproducing
with a Schwartz kernel on the tube scale and applying Jensen bounds
the majorant by convolution of $|F_{i,J}|^{r_0}$ against the normalized
tube kernel with decay exponent $60$, uniformly under shifts inside
one tube. The averaging at radius $K$ preserves this bound
since $K$ is the shortest side and the weight has exponent $100$.
In the axes of the tube the kernel may be taken to be a constant times
\[
 P_J(y)=K^{-4}(1+|y_1|/K+|y_2|/K+|y_3|/K^2)^{-60}.
\]
It has bounded integral, and its integral over $|y|\ge R K^2$
is $O(R^{-40})$ for $R\ge1$. Integrating the convolution over
the union of the full tubes, contained in a fixed enlargement of
$B$, gives \eqref{eq:bin-tube} by Fubini.

Group the caps in each family by dyadic size of $a_{i,J}$.
The caps with $a_{i,J}<K^{-20}\max_{J'}a_{i,J'}$ contribute an
acceptable error. In fact on $B$ the ratio of the two weights gives
$[F_{i,J}]_{r_0,K}\lesssim K^{3/r_0}a_{i,J}$. As there are at most
$K^2$ caps, the discarded square function costs at most
$C K^{-19+3/r_0}(\sum_J a_{i,J}^2)^{1/2}$. This absorbs the factors
$K^{3/r_0}$ for the other two inputs.

For one remaining class $\mathcal J_i$ of $m_i$ caps in each
family, put
\[
 T_i(x)=\sum_{J\in\mathcal J_i}\sum_T b_{i,J,T}\mathbf{1}_T(x).
\]
By H\"older, the corresponding square function is bounded by
$m_i^{1/2-1/r_0}T_i(x)^{1/r_0}$ on $B$. As $p/(3r_0)=1/2$, we
apply the multilinear Kakeya estimate \cite[Theorem~1.15]{BCTbin}
and \eqref{eq:bin-tube} to obtain
\begin{align*}
 \frac1{|B|}\int_B\prod_i T_i^{1/2}
 &\lesssim_{\nu,\epsilon} K^\epsilon
 \prod_i\left(\frac1{|B|}\sum_{J\in\mathcal J_i}\sum_T
                                     b_{i,J,T}|T|\right)^{1/2}\\
 &\lesssim_{\nu,\epsilon} K^\epsilon
       \prod_i\left(\sum_{J\in\mathcal J_i}a_{i,J}^{r_0}\right)^{1/2}.
\end{align*}
Here dilating by $K^{-2}$ gives tubes of length one and width
$1/K$, whose directions are transverse for $K$ sufficiently large
depending on $\nu$. To use the formulation in \cite{BCTbin},
partition each set of directions into $O_\nu(1)$ small spherical caps.
For each triple of caps a linear map whose norm and inverse norm are
$O_\nu(1)$ sends their central directions to the coordinate vectors,
and the new tubes are covered by $O_\nu(1)$ tubes of comparable
dimensions. Summing over these triples costs a constant depending only on $\nu$.
Positive weights follow by multiplicities and
approximation. Since
\[
 m_i^{1/2-1/r_0}
 \left(\sum_{J\in\mathcal J_i} a_{i,J}^{r_0}\right)^{1/r_0}
 \lesssim \left(\sum_{J\in\mathcal J_i}a_{i,J}^2\right)^{1/2},
\]
taking the $p$th root and summing the $O((1+\log K)^3)$ choices of
classes proves \eqref{eq:bin-inflation}, after decreasing $\epsilon$.

\smallskip
\noindent\emph{Passage to the finer scale.}
Since $1/r_0=\lambda/2+(1-\lambda)/p$, the right hand square
functions in \eqref{eq:bin-inflation} are bounded by
\[
 B_i(K;2,K^2,40)^\lambda B_i(K;p,K^2,40)^{1-\lambda}.
\]
For the $p$ factor we use \eqref{eq:rank-B}. For the other one we
claim that
\begin{equation}\label{eq:bin-ortho}
 B_i(K;2,K^2,40)(x)^2
 \lesssim \sum_{j\in\mathbb Z^3}(1+|j|)^{-40}
      B_i(K^2;r_0,K^2,100)(x+K^2 j)^2.
\end{equation}
To see this, cover $\mathbb R^3$ by balls of radius $2K^2$ centered
at $x+K^2j$. In each ball multiply $F_{i,J}$ by a Schwartz cutoff
majorizing one there and supported in Fourier space in a ball of
radius $O(K^{-2})$. Subdivide $J$ into squares of side $K^{-2}$.
The Fourier supports of the localized subsums have bounded overlap
in their first two coordinates. Plancherel therefore gives the
sum of their squared $L^2$ norms with rapid decay away from this
ball. Summing over $J$ and increasing the inner exponent to $r_0$
proves \eqref{eq:bin-ortho}.

Take the sixth root in \eqref{eq:bin-ortho} and bound the root
of the sum by the sum of the roots. The resulting weights
$(1+|j|)^{-40/6}$ are summable in dimension three. Thus the outer
$L^p$ norm of the geometric mean of these three square functions
is bounded by $C A(K^2)$, using independent translates in the
definition of $A(K^2)$. Integrating \eqref{eq:bin-inflation} in the
centers, applying H\"older and taking the supremum over the initial
translations proves \eqref{inflate-bin}.

\smallskip
\noindent\emph{Iteration.}
Choose a fixed integer $k$ so large that
\[
 (1-\lambda)\Gamma_*'\sum_{j=0}^{k-1}(2\lambda)^j>1-3/p.
\]
At $p=4$ the sum tends to infinity. For $p>4$ we have
$(1-\lambda)/(1-2\lambda)=(p-3)/(p-4)$, and the limiting
inequality follows from $\Gamma_*'>1-4/p$. Take dyadic $K\asymp N^b$ with
$0<2^k b< \alpha/2$. Apply \eqref{inflate-bin} successively through
$K^{2^{k-1}}$, bounding the last $A(K^{2^k})$ by $C N^{\Gamma_*+\epsilon}$.
Together with \eqref{setup-bin} the resulting estimate is
\[
 C_{\epsilon,\nu,k}N^{\Gamma_*+O_k(\epsilon)}
 K^{1-3/p-(1-\lambda)\Gamma_*'\sum_{j=0}^{k-1}(2\lambda)^j}.
\]
Choosing $\epsilon$ sufficiently small proves \eqref{trans-gain}.

\end{proof}

\subsection{The narrow contribution and the upper bound}

Fix a large dyadic integer $D$, independent of $N$. Divide the unit
square into fine squares $\tau$ of side $D^{-5}$, aligned with the
coarse grid of side $1/D$. Work with the local norm
$[\cdot]_{p,L}$, $L=D^{10}$, at an arbitrary center. Call a fine
square significant if the norm of its subsum is at least $D^{-100}[F]_{p,L}$.
The sum over all insignificant squares has norm at most
$D^{-90}[F]_{p,L}$, also for any subcollection.

If all significant centers lie within distance $3/D$ of one of
them, a bounded number of whole coarse squares suffice, up to the
insignificant error. Otherwise choose two centers separated by
$3/D$ or more. If a third has distance more than $D^{-3}$ from
the line through the pair, the three fine squares are transverse
with $\nu\gtrsim D^{-4}$ for large $D$, by the formula for
the graph normals. In this case the local norm is bounded by
$D^{100}$ times the geometric mean of their three local norms.
Its global contribution is at most $C_D N^{\Gamma_*-\kappa}\|c\|_2$.
Here is the averaging detail. Each subsum is band limited to a fixed
ball in the three variables $(X,Y,Z)$. Reproduction with a Schwartz kernel and H\"older give
\[
 [F_\tau]_{p,L}(x)\le C_L [F_\tau]_{p/3,L;20}(x).
\]
Indeed the pointwise bound at $y$ by the right side costs at most the
additional factor $(1+|y-x|/L)^{60/p}$, which is integrable in the
$p$th power against the radius-$L$ weight of exponent $100$.
Expand the three averages after raising their geometric mean to $p$,
integrate over the centers, and use \eqref{trans-gain} for the three
independently translated sums. The choices depend on the center. We may sum over all possible
triples before integration since there are only $O_D(1)$ of them.

In the remaining case interchange axes if necessary to enclose all
significant fine squares in
$|\eta-c-d\xi|\le C D^{-3}$ with $|d|\le1$. If $|d|\le1/D$,
take a bounded number of whole horizontal strips of width $1/D$.
Otherwise fix $Y$ and project the sum of significant squares onto
the $(X,Z)$ variables. Its frequencies $(\xi,\xi\eta)$ satisfy
\[
 |(\xi\eta-c\xi)/d-\xi^2|\le C D^{-2}.
\]
Writing $P$ for the sum of significant pieces and $P_I$ for
its restriction to the coarse intervals $I$ in $\xi$, we claim
\begin{equation}\label{eq:bin-parabola}
 [P]_{p,L}\lesssim_\epsilon D^\epsilon
          \left(\sum_{|I|=D^{-1}}[P_I]_{p,L}^2\right)^{1/2}.
\end{equation}
The implicit constant is uniform in $c,d$ and the choice of the
significant pieces.

Indeed, in the coordinates $(X+cZ,dZ)$, the projected frequencies
belong to a $C D^{-2}$ neighborhood of the parabola. On a square
$S$ of side $D^2$ in these coordinates multiply $P$ by a rescaled
Schwartz cutoff $\phi_S$ of modulus at least one on $S$ with Fourier
support of radius $D^{-2}$. By the parabola decoupling theorem
\cite[Theorem~1.1 and (3)]{BD} for $2\le p\le6$,
\[
 \|P\|_{L^p(S)}\lesssim_\epsilon D^\epsilon
       \left(\sum_I\|\phi_S P_I\|_{L^p(\mathbb R^2)}^2\right)^{1/2}.
\]
Use thickness $\delta=C_0 D^{-2}$ with $C_0$ large
enough to contain the localized Fourier supports in
$|\zeta-\xi^2|<\delta$. The parabola is taken on a fixed enlarged
interval, which is harmless by an affine change of variables.
Separate the intervals $I$ into a fixed number of residue classes,
so that each decoupling cap meets at most one localized interval
within a class. Each interval meets a bounded number of caps.
On these supports a cap restriction is just an interval projection
in the first variable, which is bounded on $L^p$ uniformly by
the Hilbert transform theorem. Summing over the classes proves the
display for the original half-open cuts.

Tile the transformed plane by the squares $S$. Each inverse image
has diameter $O(D^3)$ since $|d|>D^{-1}$ and $|c|\lesssim1$. The
weight defining $[\,\cdot\,]_{p,L}$ at fixed $Y$ is comparable to
a constant on each such set, and its ratio between squares at grid
distance $j$ is bounded by $C(1+j)^{100}$. This is absorbed by the
Schwartz decay $O((1+j)^{-400})$ of $|\phi_S|^p$. The Jacobian
factor $|d|^{-1}$ occurs on both sides. Summing over the squares
and integrating in $Y$, moving the square sum outside the $L^p$ norm
by Minkowski, proves \eqref{eq:bin-parabola}.

Each such interval meets the significant set in a bounded number
of coarse squares. Complete the partial sums to whole coarse squares,
at cost at most $C_\epsilon D^\epsilon D^{-90}[F]_{p,L}$ in total
from the insignificant pieces. This is absorbed. Thus the narrow
contribution, in every case, is dominated by $C_\epsilon D^\epsilon$
times the square sum of the norms of the whole children from the three
fixed partitions into squares, horizontal strips and vertical strips.
In particular there is no cost for counting the possible lines.

Take $N$ sufficiently large that $L\le N^\alpha$. Let
$\mathcal L(N,h)$ denote the norm defining $\mathcal L(N)$ with
the extra restriction $H(R)\le h$. Boxes with $H(R)\le N^\alpha$ are
bounded by \eqref{eq:rank-flat-norm}; for the others we use the
decomposition above. Integrating in the centers,
we obtain for $h>N^\alpha$
\begin{equation}\label{eq:bin-recur}
 \mathcal L(N,h)\le C_D N^{\Gamma_*-\kappa}
           +C_\epsilon\sqrt3 D^\epsilon\mathcal L(N,h/D).
\end{equation}
For each child, Fubini and translation give the unit interval norm of
its subsum as an upper bound up to a fixed factor, and Minkowski
moves the square sum outside the integral. The area of a child
is at most $H/D$ in the original coordinates. In each of the
three partitions the squared coefficient norms sum to $\|c\|_2^2$.
This proves \eqref{eq:bin-recur} with $C_\epsilon$ independent of
$D$. Starting from $h=N^2$ and stopping at $h\le N^\alpha$, where
\eqref{eq:rank-flat-norm} gives $\mathcal L(N,h)\lesssim N^{\Gamma_*-\kappa}$
after decreasing $\kappa$, we obtain
\[
 \mathcal L(N)\lesssim_D N^{\Gamma_*-\kappa}
 (1+2\log_D N)(C_\epsilon\sqrt3 D^\epsilon)^{1+2\log_D N}.
\]
Choose $\epsilon<\kappa/8$ and then $D$ so large that
$\log_D(C_\epsilon\sqrt3)<\kappa/8$.
This contradicts the definition of $\Gamma_*$ and proves the upper bound.

\subsection{Lower bounds and time windows}

\begin{proof}[Completion of the proof of Theorem~\ref{thm:allbinary}]
Take equal normalized coefficients on a cube of side $N$ centered
at the origin. On $|x|\le c/N$ and $0\le t\le c/N^2$, with $c$
small, the real part of each exponential is at least $1/2$, so the
sum has size at least $c_0N^2$ on a set of measure $\asymp N^{-6}$.
This gives $S_p(N)\gtrsim N^{2-6/p}$.
For $w>0$ without an exact rational normal, take primitive vectors
$z$ with $|z|\to\infty$ and $w_z=\log(1/\Delta(z))/\log|z|$ tending
to $w$. Dividing by the greatest common divisor improves a positive
exponent, and bounded primitive vectors cannot give $\Delta(z)\to0$.
Choose $N\asymp|z|^{1+w_z/2}$. On the lattice hyperplane
$z^\perp$ in a ball of radius $cN$, the factor whose normal is
closest in angle to $z$ is bounded by
$C_Q cN \Delta(z)/|z|^2$, while the other is $O_Q(cN)$. Thus $|Q(n)|$
is uniformly small for fixed small $c$. An exact rational normal
works for every $N$ with $z$ fixed. Let $E$ be the set of
lattice points in the hyperplane ball. As in the proofs of
Lemmas~\ref{lem:volume} and~\ref{lem:moment}, averaging translates of
the half-radius ball over a lattice fundamental cell and subtracting
one point gives $|E|\ge c_0(cN)^3/|z|$, and covering the doubled ball by
boundedly many balls of half the radius gives $|E+E|\le C|E|$.
Since the phases have uniformly positive real part, the computation
in the proof of Lemma~\ref{lem:moment} shows that normalized equal
coefficients on $E$ give $\|U_Q(t)f\|_4^4\gtrsim|E|$ at each
$0\le t\le1$. For $p\ge4$, writing $1/4=\beta/2+(1-\beta)/p$, one obtains
\[
 |E|^{1/4}\lesssim\|U_Q(t)f\|_4
      \le\|U_Q(t)f\|_2^\beta\|U_Q(t)f\|_p^{1-\beta},
 \qquad (1-\beta)s_p=1/4 .
\]
For the sequence above, $\log|z|/\log N\to 2/(2+w)$, with
limit zero in the infinite case. Hence the lower exponent is at least
$(3-2/(2+w))s_p=(2+\theta)s_p$.
If $w=0$ the other lower bound is already sufficient for $p\ge4$.

Equating the two powers in \eqref{allrankpower} gives
\[
 p=\frac{8-2\theta}{2-\theta}=6-\frac8{w+4}=q_c.
\] At exponents below four
the rank obstruction rules out the scaling estimate. In
$|n|\le cN$, pigeonhole the first two coordinates $(u,v)$ into $O(N^2)$
boxes of fixed small size, and subtract one point from a fullest
box. This gives $\gtrsim N^2$ modes with both coordinates
small. The normalized sum is coherent on the unit time interval
in a spatial box of fixed small sides in the two normal directions
and sides $c/N$ along their common kernel. Its norm is
$\gtrsim N^{2s_p}$, exceeding the scaling power for $p<4$.
Above six interpolate with the trivial supremum bound. Since
$(2+\theta)s_6\le1$, this gives the exponent $2-6/p$ for $p>6$, which
matches the scaling example, so \eqref{allrankpower} also holds for
$6<p<\infty$. Together with \eqref{allrankpower} for $4\le p\le6$,
these observations characterize the range $p\ge q_c$ for all
$2\le p<\infty$, since $4\le q_c\le6$ and $1-2/p>2-6/p$ for $p<4$.
\end{proof}

\begin{proof}[Proof of Corollary~\ref{cor:rank-two-window}]
Theorem~\ref{thm:allbinary} gives the unit estimate up to arbitrary
loss at $q_c$. Proposition~\ref{transfer} then gives all larger
exponents, together with the necessity of finite type. Every smaller
one is excluded already at unit time. For $w>0$, shrink any proposed
window exponent $g$ so that $0<g<w$. This is harmless, since an
estimate on a time window persists on shorter windows, and it keeps
$N\ge|z|$ for large $|z|$, as in the proof of Theorem~\ref{thm:allbinary}. For the nearly rational normals
in the preceding proof take instead
\[
 N\asymp |z|^{(2+w_z)/(2+g)} .
\]
The same hyperplane ball satisfies $N^g |Q(n)|\lesssim_Q c^2$.
Its normalized sum has norm at least
$c_Q N^{g/q}(N^3/|z|)^{1/2-1/q}$ over this time window for $q\ge4$.
An exact rational normal permits $z$ to be fixed throughout.
Comparison with the desired estimate gives
\[
 g+\left(\frac q2-1\right)\left(3-\frac{\log|z|}{\log N}\right)
 \le 2q-6+o(1).
\]
As $\log|z|/\log N\to(2+g)/(2+w)$, this yields
\[
 g+\left(\frac q2-1\right)\frac{w-g}{w+2}\le q-4 ,
\]
where the fraction is one for infinite $w$. At $q=q_c$ the two sides
agree at $g=0$, while the left side has positive slope $1-2/(w+4)$.
Finally, when $w=0$ the critical exponent is four. A rational
totally isotropic subspace of dimension $2$ contains independent
integer vectors $v_1,v_2$. Take $J=\lfloor c_G N\rfloor$
with $c_G$ so small that $J\sum_i |v_i|\le 2N$. Use equal
$\ell^2$-normalized coefficients on $\sum_i j_i v_i$, $1\le j_i\le J$.
All phases are stationary. The angles $(v_i\cdot x)_i$ have joint
Haar distribution on the smaller torus, since by independence each
nontrivial character pulls back to a nontrivial character. When every angle has size at most $1/(10J)$ modulo
$2\pi$, the product of normalized Dirichlet sums has magnitude at
least $c J$ on a set of measure comparable to $J^{-2}$.
The spacetime fourth norm is therefore $\gtrsim N^{1/2+g/4}$,
which exceeds the required power. 
\end{proof}

\begin{proof}[Proof of Proposition~\ref{pr:rank-two-four}]
Take integer normals $z$ with $|z|\to\infty$ such that
$\Delta(z)=|z|^{2-\mu_z}$ and $\mu_z\to\mu_{\rm n}$. Their primitive reductions
have length at most $|z|$ and define the same hyperplanes. Set
$N\asymp|z|^{\mu_z/(2+g)}$, rounding dyadically. Even when $N<|z|$,
the ball of radius $cN$ on $z^\perp$ contains at least
$c_0(cN)^3/|z|$ lattice points, by the averaging in the proof of
Theorem~\ref{thm:allbinary}. On these points the smaller factor has modulus
$O_Q(cN \Delta(z)/|z|^2)$, so $N^g|Q(n)|\lesssim_Q c^2$. The lattice points
of the ball have bounded doubling by the covering argument there, hence normalized equal coefficients on
them yield fourth power at least $c_Q N^g N^3/|z|$ on the window.
The fourth power of the proposed bound is $O(N^2)$, so
$g+1\le(2+g)/\mu_{\rm n}$ in the limit. Rearranging proves the claim.
\end{proof}

\begin{remark}\label{rem:normal-dirichlet}
Every pair of normals has $\mu_{\rm n}\ge4/3$. Indeed, let $\ell$ be an
irrational normal direction, scaled so that its largest coordinate in
modulus is one. Dirichlet's theorem on simultaneous approximation of
the other three coordinates gives infinitely many $b\in\mathbb N$ and
$z\in\mathbb Z^4$ with $|z|\asymp b$ and
$\operatorname{dist}(z,\mathbb R\ell)\le|z-b\ell|\le\sqrt3\,b^{-1/3}$,
so that $|z|/\operatorname{dist}(z,\mathbb R\ell)\gtrsim|z|^{4/3}$.
Conversely, there are $O(2^{4k})$ integer vectors of length between
$2^{k-1}$ and $2^k$, and the unit vectors within angle $O(2^{-k\mu})$
of the direction of one of them have measure $O(2^{-3k\mu})$. Since
$\sum_k2^{k(4-3\mu)}<\infty$ for $\mu>4/3$, the Borel--Cantelli lemma
gives $\mu_{\rm n}=4/3$ for almost every pair of normals. At
$\mu_{\rm n}=4/3$ Proposition~\ref{pr:rank-two-four} gives $g\le2$,
which already follows from Theorem~\ref{thm:general}(1) at $q=4$.
Thus the proposition improves on the first entry $2q-6=2$ of the
minimum in \eqref{eq:univupper} at $q=4$ exactly when
$\mu_{\rm n}>4/3$. We do not compare it here with the second entry
$2/(\omega(G)-1)$.
\end{remark}

\section{Tools for the nonlinear part}\label{sec:tools}

In this section and in Sections~\ref{sec:bilinear}--\ref{sec:nonlinear} we apply the linear estimates of Theorem~\ref{thm:general} to the cubic Schr\"odinger equation on $\T^4$. In these sections the matrix $G$ is positive definite, except in Lemma~\ref{lem:bridge} and Corollary~\ref{cor:bridge}, which are stated for general real symmetric $G$. This section collects the consequences of the linear estimates, and the auxiliary results, which are used in the nonlinear part: the passage from the window estimate \eqref{window} to long-time and unit-time estimates, its frequency-localized form, the function spaces, and the multiplier which defines the modified energies.

\emph{Conventions.} In Sections~\ref{sec:tools}--\ref{sec:nonlinear} we equip $\T^4=\R^4/(2\pi\Z)^4$ with Lebesgue measure $dx$ instead of normalized Haar measure. Thus every $L^p$ norm differs from the one used in Sections~\ref{sec:intro}--\ref{sec:rank-two} by the factor $(2\pi)^{4/p}$, which only changes the implicit constants in \eqref{window} and in its consequences. The Fourier coefficients are the same as in Section~\ref{sec:intro}, where they are taken with respect to normalized Haar measure,
\begin{equation}\label{eq:fourier}
\wh f(n)=(2\pi)^{-4}\int_{\T^4}e^{-in\cdot x}f(x)\,dx,\qquad f(x)=\sum_{n\in\Z^4}\wh f(n)e^{in\cdot x},
\end{equation}
so that $\|f\|_{L^2}^2=(2\pi)^4\sum_n|\wh f(n)|^2$. For a real symmetric matrix $G$ of order four we write $Q_G(\xi)=\xi^{\mathsf T}G\xi$ for the form $Q$ of Section~\ref{sec:intro}, and, as in Section~\ref{sec:intro-nonlinear}, $U_G(t)=U_Q(t)=e^{it\Delta_G}$, where $\Delta_G=\nabla\cdot G\nabla$ is the Fourier multiplier with symbol $-Q_G(n)$. The operators $U_G(t)$ form a unitary group on $L^2(\T^4)$ and on every Sobolev space, they commute with every Fourier multiplier, and $U_{-G}(t)f=\overline{U_G(t)\bar f}$. We write $\jb n=(1+|n|^2)^{1/2}$ and $\|f\|_{H^s}^2=\sum_n\jb n^{2s}|\wh f(n)|^2$. For positive definite $G$ we also write $\jb n_G=(1+Q_G(n))^{1/2}$ and $\|f\|_{H^s_G}^2=\sum_n\jb n_G^{2s}|\wh f(n)|^2$. This norm is equivalent to the norm of $H^s$, with constants depending on $G$ and $s$, and we write $H^s$ when the constants are irrelevant. Fix a radial nonincreasing cutoff $\psi_0\in C_c^\infty(\R^4)$ equal to one on the unit ball and supported in the closed ball of radius two, and write $\psi(\xi)=\psi_0(\xi)-\psi_0(2\xi)$. The symbols $\psi_0(n)$ and $\psi(n/N)$ define $P_1$ and $P_N$ for dyadic $N\ge2$, respectively. Throughout, $N\ge1$ is dyadic, and
\begin{equation}\label{eq:LP}
\psi_0(\xi)+\sum_{j\ge1}\psi(2^{-j}\xi)=1.
\end{equation}
In particular $\supp\wh{P_Nf}\subset B(0,2N)$, so that \eqref{window} applies to $P_Nf$. The mass and the energy of a function $u$ on $\T^4$ are
\[
M(u)=\int_{\T^4}|u|^2\,dx,\qquad E_G(u)=\frac12\int_{\T^4}(G\nabla u)\cdot\overline{\nabla u}\,dx+\frac14\int_{\T^4}|u|^4\,dx.
\]
In Sections~\ref{sec:tools}--\ref{sec:nonlinear} the letter $s$ denotes a Sobolev exponent; the rank of $G$, denoted by $s$ in Theorem~\ref{thm:general}, plays no role there. The letters $p,q,r,\rho$ denote Lebesgue exponents, and $\gamma,\gamma_0$ denote time powers which play the role of $g$ in \eqref{window}. Symbols such as $\eps_0$, $\eps_s$ and $\eta$ denote fixed small thresholds, and not the $\epsilon$ of the Notation subsection. Write
\[
B_L=\{\xi:|\xi|\le L\},\qquad A_1=B_2,\qquad A_K=\{\xi:K/2\le|\xi|\le2K\}\quad(K\ge2).
\]
The scales are dyadic. For a subset $S$ of the lattice, $P_S$ denotes the Fourier projection with symbol $\mathbf 1_S$.

\subsection{From the window estimate to long-time estimates}\label{sec:LT}

\begin{definition}\label{def:LT}
For $3<q<6$ we write $\LT_{q,\gamma_0}$ if
\begin{equation}\label{eq:LT}
\|U_G(t)P_Nf\|_{L^q([0,T]\times\T^4)}\lesssim N^{2-6/q}\big[1+(TN^{-\gamma_0})^{1/q}\big]\|P_Nf\|_2
\end{equation}
for all dyadic $N\ge1$ and $T>0$.
\end{definition}

Time translation follows by applying the estimate to $U_G(t_0)f$, which has the same Fourier support and the same $L^2$ norm as $f$. The following lemma derives \eqref{eq:LT}, and a lossless estimate on unit time intervals, from the window estimate \eqref{window}.

\begin{lemma}\label{lem:bridge}
Let $G$ be a nonzero real symmetric matrix of order four and $2<q<\infty$.
\begin{enumerate}[label=(\roman*)]
\item If $0<g'<\Gamma_q(Q)$, then $g'$ is admissible at $q$. If moreover $q\ge3$, then $g'<2q-6$.
\item Let $g>0$ be admissible at $q$. For every bounded interval $J$, every dyadic $N\ge1$ and every $f$ with $\supp\wh f\subset B(0,2N)$,
\begin{equation}\label{eq:bridge}
\|U_G(t)f\|_{L^q(J\times\T^4)}\lesssim_{G,q,g}N^{2-6/q}\big[1+(|J|N^{-g})^{1/q}\big]\|f\|_{L^2}.
\end{equation}
In particular, if $3<q<6$, then $\LT_{q,g'}$ holds for every $0<g'\le g$.
\item Let $g>0$ be admissible at $q$. For every interval $J$ with $|J|\le1$, every $R\ge1$ and every $f$ with $\supp\wh f\subset B(0,R)$,
\[
\|U_G(t)f\|_{L^q(J\times\T^4)}\lesssim_{G,q,g}R^{2-6/q}\|f\|_{L^2}.
\]
\end{enumerate}
\end{lemma}

\begin{proof}
(i) By the definition of $\Gamma_q(Q)$ as a supremum there is an admissible $g''>g'$. Every interval with $|I|\le N^{g'}$ satisfies $|I|\le N^{g''}$, since $N\ge1$. Hence $g'$ is admissible. If $q\ge3$, then $g'<\Gamma_q(Q)\le2q-6$ by Theorem~\ref{thm:general}(1).

(ii) By the Conventions, \eqref{window} holds with Lebesgue measure and another constant. Let $k=\lceil|J|N^{-g}\rceil$ if $|J|>0$. Then $J$ is the union of $k$ intervals $J_1,\dots,J_k$ of length at most $N^g$, and $k\le1+|J|N^{-g}$. Summing the $q$-th powers of \eqref{window} on these intervals gives
\[
\|U_G(t)f\|^q_{L^q(J\times\T^4)}=\sum_{i=1}^k\|U_G(t)f\|^q_{L^q(J_i\times\T^4)}\lesssim\big(1+|J|N^{-g}\big)N^{q(2-6/q)}\|f\|_{L^2}^q.
\]
Since $(1+x)^{1/q}\le1+x^{1/q}$ for $x\ge0$, this proves \eqref{eq:bridge}. For $0<g'\le g$ and $N\ge1$ the bracket in \eqref{eq:bridge} is at most the one with $g'$ in place of $g$. Applying \eqref{eq:bridge} to $P_Nf$, whose Fourier support lies in $B(0,2N)$, with $J=[0,T]$ gives $\LT_{q,g'}$.

(iii) Let $N$ be the largest dyadic number with $N\le R$. Then $B(0,R)\subset B(0,2N)$ and $|J|\le1\le N^g$, so \eqref{eq:bridge} bounds the left side by a constant times $N^{2-6/q}\|f\|_{L^2}$. Since $R/2<N\le R$, we have $N^{2-6/q}\le2^{|2-6/q|}R^{2-6/q}$.
\end{proof}

\begin{corollary}\label{cor:bridge}
Let $G$ be a real symmetric matrix of order four of finite projective type, and put $a=\max\{n_+(G),n_-(G)\}$.
\begin{enumerate}[label=(\roman*)]
\item For every $p_a<q<\infty$ one has $\Gamma_q(Q)>0$, and the lossless unit-time estimate of Lemma~\ref{lem:bridge}(iii) holds at $q$.
\item If $G$ is positive definite, then $p_a=p_4=3$. For every $3<q<6$ and every $0<\gamma_0<\Gamma_q(Q)$, the estimate $\LT_{q,\gamma_0}$ holds and $\gamma_0<2(q-3)$.
\end{enumerate}
\end{corollary}

\begin{proof}
By Theorem~\ref{thm:general}(2), $\mathcal W_q(G)$ holds for $p_a<q<\infty$, that is, some $g>0$ is admissible at $q$, and $\Gamma_q(Q)\ge g>0$. Part (i) now follows from Lemma~\ref{lem:bridge}(iii). For part (ii), Lemma~\ref{lem:bridge}(i) shows that $\gamma_0$ is admissible and $\gamma_0<2(q-3)$, and Lemma~\ref{lem:bridge}(ii) with $g=g'=\gamma_0$ gives $\LT_{q,\gamma_0}$.
\end{proof}

\begin{lemma}\label{lem:loc}
Suppose $\LT_{q,\gamma_0}$ holds with $0<\gamma_0<2(q-3)$. If $\wh f$ is supported in a cube of side $L\ge1$ or a ball of radius $L$, then for every interval $J$,
\begin{equation}\label{eq:loc}
\|U_G(t)f\|_{L^q(J\times\T^4)}\lesssim L^{2-6/q}\big[1+(|J|L^{-\gamma_0})^{1/q}\big]\|f\|_2.
\end{equation}
\end{lemma}

\begin{proof}
Take a lattice point $n_0$ nearest the center of the support set, and put $f_0=e^{-in_0\cdot x}f$. Expanding $Q_G(m+n_0)$ gives
\begin{equation}\label{eq:galilean}
U_G(t)f(x)=e^{i(n_0\cdot x-tQ_G(n_0))}(U_G(t)f_0)(x-2tGn_0).
\end{equation}
The time-dependent translation preserves the spatial norm at each time, and the Fourier support of $f_0$ is contained in $B_{2L}$, so only blocks of size $M\le4L$ enter its dyadic decomposition. Applying \eqref{eq:LT} to these blocks gives
\[
\|U_G(t)f_0\|_{L^q(J\times\T^4)}\lesssim\|f_0\|_2\sum_{M\le4L}\Big(M^{2-6/q}+|J|^{1/q}M^{2-(6+\gamma_0)/q}\Big).
\]
The strict inequality on $\gamma_0$ makes both sums geometric with positive exponents, proving \eqref{eq:loc}.
\end{proof}

\begin{lemma}\label{lem:L4}
Suppose $\wh f$ is supported in a set $S$ contained in a cube of side $L\ge1$. The following estimates hold.
\begin{enumerate}[label=(\roman*)]
\item $\|U_G(t)f\|_\infty\le(2\pi)^{-2}(\#S)^{1/2}\|f\|_2$.
\item If $\LT_{p,\gamma_0}$ holds with $3<p<4$ and $0<\gamma_0<2(p-3)$, then with $\delta_1=(4-p)/8$,
\begin{equation}\label{eq:L4}
\|U_G(t)f\|_{L^4(J\times\T^4)}\lesssim L^{1/2}(\#S/L^4)^{\delta_1}\big[1+(|J|L^{-\gamma_0})^{1/4}\big]\|f\|_2.
\end{equation}
\item Under the same hypotheses, $\|U_G(t)f\|_{L^r(J\times\T^4)}\lesssim L^{2-6/r}\|f\|_2$ for every interval $J$ with $|J|\le1$ and every $4\le r\le\infty$.
\end{enumerate}
\end{lemma}

\begin{proof}
The first estimate follows from Cauchy--Schwarz on $S$ and Plancherel. To retain the size of the support, set $\theta=p/r$. For $p\le r<\infty$, H\"older gives $\|U_Gf\|_r\le\|U_Gf\|_p^\theta\|U_Gf\|_\infty^{1-\theta}$, and $(L^{2-6/p})^\theta(\#S)^{(1-\theta)/2}=L^{2-6/r}(\#S/L^4)^{(1-\theta)/2}$. Using \eqref{eq:loc} for the first factor, we obtain
\[
\|U_G(t)f\|_{L^r(J\times\T^4)}\lesssim L^{2-6/r}(\#S/L^4)^{(1-p/r)/2}\big[1+(|J|L^{-\gamma_0})^{1/r}\big]\|f\|_2.
\]
Now take $r=4$, or use $\#S\lesssim L^4$ and $|J|\le1$.
\end{proof}

\begin{lemma}\label{lem:slab}
A slab of width $M\ge1$ contains at most $101ML^3$ lattice points in an axis-parallel cube of side $L\ge1$ in $\R^4$.
\end{lemma}

\begin{proof}
The disjoint unit cubes centered at these points lie in a slab of width $M+2$ and a cube of side $L+1$. Every slice perpendicular to the slab normal fits inside a three-dimensional ball of radius $L+1$. The volume of their intersection is at most $(M+2)(4\pi/3)(L+1)^3$.
\end{proof}

\subsection{Function spaces and transfer}\label{sec:transfer}
We use the atomic spaces $U^p(I;H)$ and the spaces $V^p(I;H)$ of right-continuous functions of bounded $p$-variation of \cite[Def.~2.1 and~2.2]{HTT11} (see also \cite{HHK09,KV}) on bounded intervals $I=[t_1,t_2)$, with the convention $v(t_2)=0$. Extension by zero and restriction identify these norms, up to absolute factors, with the usual interval norms. We put a subscript $G$ on either space when the norm is taken after applying $U_G(-t)$. For any positive weight $\varpi$ on $\Z^4$ set
\begin{align*}
\|u\|^2_{X^\varpi(I)}&=\sum_n\varpi(n)^2\|e^{itQ_G(n)}\wh u(t,n)\|^2_{U^2(I;\C)},\\
\|u\|^2_{Y^\varpi(I)}&=\sum_n\varpi(n)^2\|e^{itQ_G(n)}\wh u(t,n)\|^2_{V^2(I;\C)}.
\end{align*}
We use the same weight in $H^\varpi$, and write $X^\sigma,Y^\sigma$ for the choice $\varpi(n)=\jb n_G^\sigma$. Here and below $Y^0$ uses the constant weight one. For an interval $J$ we write $u\in X^\varpi_{\loc}(J)$ if $u\in X^\varpi(I)$ for every bounded interval $I=[t_1,t_2)\subset J$, and $X^\varpi_{\loc}=X^\varpi_{\loc}(\R)$. We shall use the following properties. They are proved in \cite[Sections~2 and~3]{HTT11} (see also \cite{HHK09,KV}) for $e^{it\Delta}$; the proofs use only that $U_G(t)$ is a group of Fourier multipliers of modulus one.
\begin{enumerate}[label=\textbf{(F\arabic*)},leftmargin=*]
\item\label{F1} $U^2_GH^\varpi\hookrightarrow X^\varpi\hookrightarrow Y^\varpi\hookrightarrow V^2_GH^\varpi\hookrightarrow U^r_GH^\varpi$ for $r>2$, and $\sup_{t\in I}\|u(t)\|_{H^\varpi}\le\|u\|_{X^\varpi(I)}$; see \cite[Prop.~2.3 and Prop.~2.8]{HTT11} for the embeddings. The last bound follows modewise from $\|v\|_{L^\infty(I;H)}\le\|v\|_{U^p(I;H)}$, cf.\ \cite[after Def.~2.1]{HTT11} and \cite[Section~2]{HHK09}.
\item\label{F2} $\|U_G(t-t_0)f\|_{X^\varpi(I)}\le\|f\|_{H^\varpi}$, by the one-step atomic norm in each mode; see \cite[Prop.~2.10]{HTT11}. For the norm on $I$ the reverse bound follows from \ref{F1}, so that equality holds.
\item\label{F3} For $\Il_{t_1}F(t)=\int_{t_1}^tU_G(t-t')F(t')\,dt'$,
\[
\|\Il_{t_1}F\|_{X^\varpi(I)}\lesssim\sup_{\|v\|_{Y^{1/\varpi}(I)}=1}\Big|\int_{I\times\T^4}F\bar v\,dx\,dt\Big|.
\]
This is the modewise duality estimate \cite[Prop.~2.11]{HTT11}, initially for $F\in L^1(I;H^\varpi)$.
\item\label{F4} The squares of the $X^\varpi$ and $Y^\varpi$ norms add over disjoint Fourier sets. On a set where $\varpi\asymp c$, either norm is comparable to $c$ times the corresponding norm at regularity zero.
\item\label{F5} Let $\rho>2$, let $S\subset\Z^4$, and suppose that $\|U_G(t)\varphi\|_{L^\rho(I'\times\T^4)}\le B\|\varphi\|_{L^2}$ for all subintervals $I'\subset I$ and all $\varphi$ with Fourier support in $S$. Then
\[
\|u\|_{L^\rho(I\times\T^4)}\le B\|u\|_{U^\rho_G(I;L^2)}\lesssim_\rho B\|u\|_{Y^0(I)}
\]
for every $u$ with Fourier support in $S$ at all times; the first bound holds for $u\in U^\rho_G(I;L^2)$, and the chain for $u\in Y^0(I)$. This is the transfer argument of \cite[Cor.~3.2]{HTT11}: for an atom $a=\sum_k\mathbf 1_{I_k}U_G(t)\varphi_k$ of $U^\rho_G(I;L^2)$ one has $\|P_Sa\|^\rho_{L^\rho(I\times\T^4)}=\sum_k\|U_G(t)P_S\varphi_k\|^\rho_{L^\rho(I_k\times\T^4)}\le B^\rho$, which gives the first bound, and \ref{F1} passes to $Y^0$. Here $L^2$ carries Lebesgue measure, and the factor $(2\pi)^2$ between its norm and the $\ell^2$ norm of the Fourier coefficients enters only the second bound.
\item\label{F6} If a bilinear operator has norm at most $A_j$ from $U^j\times U^j$ into a Banach space for $j=2,4$ and $0<A_2\le A_4$, its norm from $V^2\times V^2$ is bounded by $CA_2(1+\log(A_4/A_2))^2$. Here $V^2$ is the space of right-continuous functions above, with $v(t_2)=0$; extended by zero outside $I$ they lie in the space $V^2_{rc}$ required there. This is the two-factor case, with the exponent $4>2$, of the trilinear interpolation lemma \cite[Lemma~2.4]{HTT11}, which is deduced there from an interpolation result in \cite[Section~2]{HHK09}; the same proof applies.
\end{enumerate}

\subsection{Unit-time estimates}\label{sec:unit}
For the local Cauchy problems the interval has length at most one. We can therefore use a weaker assumption on the metric, which holds also for every positive diagonal matrix.

\begin{definition}\label{def:good}
Write $G\in\Ggood$ if $G$ is a positive definite real symmetric matrix of order four and for every $3<q<6$ the unit-time estimate
\[
\|U_G(t)P_Nf\|_{L^q([0,1]\times\T^4)}\lesssim_{G,q}N^{2-6/q}\|P_Nf\|_2
\]
holds for all dyadic $N$.
\end{definition}

\begin{lemma}\label{lem:good}
The class $\Ggood$ contains every positive definite matrix of finite projective type and every positive diagonal matrix.
\end{lemma}

\begin{proof}
Let $G$ be positive definite of finite projective type and $3<q<6$. By Corollary~\ref{cor:bridge}(i), the estimate of Lemma~\ref{lem:bridge}(iii) holds at $q$. Applied to $P_Nf$ with $R=2N$ and $J=[0,1]$, it gives the unit-time estimate, since $(2N)^{2-6/q}\le4N^{2-6/q}$. For a positive diagonal matrix $G=\diag(\beta_1,\dots,\beta_4)$, apply \cite[Thm.~1.1]{KV} on the unit rectangular torus with parameters $\beta_j/\max_i\beta_i$. The change of variables $x=2\pi y$ and a rescaling of time by a constant depending on $\max_i\beta_i$ give our evolution. The resulting bounded time interval is covered by finitely many unit intervals, and the frequency cutoff in that theorem can be taken equal to one on $A_N$.
\end{proof}

\begin{lemma}\label{lem:Lr}
Let $G\in\Ggood$, $|I|\le1$ and $3<r<\infty$. If the Fourier support of $u$ lies in a cube of side $L\ge1$ or a ball of radius $L$, then $\|u\|_{L^r(I\times\T^4)}\lesssim_{G,r}L^{2-6/r}\|u\|_{Y^0(I)}$.
\end{lemma}

\begin{proof}
For $3<r<6$ the frequency translation \eqref{eq:galilean} and the sum of $M^{2-6/r}$ over $M\le4L$ give the free estimate. For $r\ge6$ interpolate the free $L^4$ estimate with Lemma~\ref{lem:L4}(i), which applies since a ball of radius $L$ lies in a cube of side $2L$, then use \ref{F5} in both ranges; compare \cite[(1.8)]{KV}.
\end{proof}

\subsection{The multiplier}\label{sec:mult}
The increasing multiplier below is the upside-down $I$-multiplier used in higher-norm estimates \cite{CKO12,Den19}. The choice of its transition function makes all differentiated symbols uniform in $N$.

\begin{definition}\label{def:mult}
Fix $s>1$. For $h(v)=e^{-1/v}$ if $v>0$ and $h(v)=0$ otherwise, set
\[
\varphi(y)=\frac{h(y-1)}{h(y-1)+h(2-y)},\qquad m_s(y)=1+\varphi(y)(y^{s-1}-1).
\]
For a dyadic $N\ge2$, put $r_n=\jb n_G$ and define
\begin{equation}\label{eq:symbols}
\dd(n)=m_s(r_n/N),\qquad W(n)=r_n^2\dd(n)^2,\qquad R(n)=W(n)-r_n^2.
\end{equation}
We write $\D=\D_{N,s}$ for the Fourier multiplier with symbol $\dd$.
\end{definition}

The profile $m_s$ is positive, smooth and nondecreasing. It equals one below one and $y^{s-1}$ above two. In particular,
\begin{equation}\label{eq:mu-bounds}
2^{-(s-1)}\max(1,y)^{s-1}\le m_s(y)\le2^{s-1}\max(1,y)^{s-1}.
\end{equation}
Since $m_s$ is nondecreasing and equals one below one, $m_s\ge1$ on $[0,\infty)$; hence $R\ge0$, and $R(n)=0$ if $r_n\le N$. We write $\dd(\xi)=m_s(\jb\xi_G/N)$ for $\xi\in\R^4$, with $\jb\xi_G=(1+Q_G(\xi))^{1/2}$, and $W(\xi)$, $R(\xi)$ for the corresponding extensions of the symbols in \eqref{eq:symbols}. For dyadic $M$ we put $\dd_M=m_s(M/N)$ and $u_M=P_Mu$.

\begin{lemma}\label{lem:mult}
For $\mathfrak m=\dd$ or $\mathfrak m=1/\dd$ and every multi-index $\alpha$,
\[
|\partial^\alpha\mathfrak m(\xi)|\lesssim_\alpha\mathfrak m(\xi)\jb\xi_G^{-|\alpha|},\qquad|\partial^\alpha R(\xi)|\lesssim_\alpha W(\xi)\jb\xi_G^{-|\alpha|}.
\]
On the support of $P_M$ we have $\dd\asymp\dd_M$.
\end{lemma}

\begin{proof}
We have $m_s\equiv1$ on $[0,1]$, $m_s$ is a fixed smooth function with $m_s\ge1$ on $[1,2]$, and $y^jm_s^{(j)}(y)=c_{j,s}y^{s-1}=c_{j,s}m_s(y)$ on $[2,\infty)$. Hence $|y^j m_s^{(j)}(y)|\lesssim_{j,s}m_s(y)$, and the same bound holds for the reciprocal. Differentiate $\jb\xi_G/N$ and apply the chain rule. The assertion for $R$ follows by differentiating $R=\jb\xi_G^2(\dd^2-1)$. Ellipticity and doubling give the shell comparison, including $M=1$.
\end{proof}

\begin{lemma}\label{lem:translations}
On every time interval and for $1\le p\le\infty$,
\[
\|u_M\|_p\lesssim\dd_M^{-1}\|P_M\D u\|_p,\qquad\|R(D)u_M\|_p\lesssim M^2\dd_M\|P_M\D u\|_p.
\]
Suppose also that a smooth symbol $\sigma$ in three frequency variables satisfies, on $\prod_{j=1}^3B_{4H_j}$,
\[
|\partial_{\xi_1}^{\alpha_1}\partial_{\xi_2}^{\alpha_2}\partial_{\xi_3}^{\alpha_3}\sigma|\le A\prod_{j=1}^3H_j^{-|\alpha_j|}\qquad(|\alpha_j|\le6).
\]
On $\prod_{j=1}^3B_{2H_j}$ it is a sum of products of spatial translation multipliers with absolutely summable coefficients of total size $O(A)$.
\end{lemma}

\begin{proof}
Localize $1/\dd$ and $R/\dd$ by a smooth cutoff equal to one on the shell. After rescaling to unit size, their first five derivatives are bounded by Lemma~\ref{lem:mult}. Integration by parts gives an integrable majorant $C(1+|x|)^{-5}$ for the rescaled inverse transforms, and periodization gives the same $L^1$ kernel bounds on $\T^4$. For the second assertion, rescale each variable to unit size, multiply by smooth cutoffs and extend periodically from a sufficiently large cube. Applying $(1-\Delta)^3$ in each block of four variables bounds the Fourier coefficients by $CA\prod_j(1+|k_j|^2)^{-3}$, which are summable. Each exponential in the expansion translates one of the three factors in physical space.
\end{proof}

\section{Bilinear estimates and the small-energy Cauchy problem}\label{sec:bilinear}

In this section and in Sections~\ref{sec:energy} and \ref{sec:nonlinear} the matrix $G$ is positive definite, the nonlinearity is cubic, and $p$, $p_0$ denote Lebesgue exponents. The nonlinear argument uses the linear estimate in two different ways. A product of well-separated waves gains a power of the ratio of their frequencies on an interval whose length depends on the lower frequency. On unit intervals we shall also need a critical estimate for the cubic nonlinearity, uniform in the weight used to measure the highest frequency.

\subsection{The bilinear estimate}
The following argument follows the cube and strip decomposition of Herr, Tataru and Tzvetkov \cite[Prop.~3.5]{HTT11}, \cite[Prop.~2.8]{HTT14}. We keep track of the direction of the normal for a general quadratic form and of the length of the interval throughout the proof.

\begin{proposition}\label{prop:bilinear}
Assume the hypotheses of Lemma~\ref{lem:L4}(ii), and let $1\le L\le K/16$ be dyadic. If $\supp\wh f\subset A_K$ and $\supp\wh h\subset B_{2L}$, then
\begin{equation}\label{eq:bilinear}
\|U_G(t)f\,U_G(t)h\|_{L^2(J\times\T^4)}\lesssim L(L/K+1/L)^{\delta_1}\big[1+(|J|L^{-\gamma_0})^{1/2}\big]\|f\|_2\|h\|_2.
\end{equation}
\end{proposition}

\begin{proof}
We prove the estimate on an interval $I=[t_0,t_0+T]$ of length $T=L^{\gamma_0}\ge1$. The general case follows by covering $J$ with at most $1+|J|/T$ such intervals and summing squares.

Tile frequency space by disjoint half-open axis-parallel cubes $C$ of side $L$ and write $f_C=P_Cf$. At a fixed time the product $U_Gf_C\,U_Gh$ has spatial Fourier support in $C+B_{2L}$, so at each output mode only boundedly many cubes contribute. Cauchy--Schwarz at each output mode, followed by spatial Plancherel and integration in time, gives
\begin{equation}\label{eq:cubes}
\|U_Gf\,U_Gh\|^2_{L^2(I\times\T^4)}\lesssim\sum_C\|U_Gf_C\,U_Gh\|^2_{L^2(I\times\T^4)}.
\end{equation}

Fix a nonempty cube and choose $\xi\in C\cap A_K$. Put $e=G\xi/|G\xi|$ and $M=\max(1,L^2/K)$. Subdivide $C$ into the strips
\[
R_j=\{n\in C\cap\Z^4:jM\le(n-\xi)\cdot e<(j+1)M\},\qquad f_j=P_{R_j}f_C.
\]
For $n\in R_j$ and $|m|\le2L$ the quadratic expansion is
\[
Q_G(n)+Q_G(m)=Q_G(\xi)+2|G\xi|(n-\xi)\cdot e+Q_G(n-\xi)+Q_G(m).
\]
The diameter of $C$ is $2L$. If $\Lambda_G$ denotes the largest eigenvalue of $G$, the sum of the two quadratic remainders lies between zero and $8\Lambda_GL^2$. Hence, with $h_C=2|G\xi|M$, the sum of the phases belongs to
\[
D_j=Q_G(\xi)+jh_C+[0,h_C+8\Lambda_GL^2].
\]
Ellipticity and $|\xi|\ge K/2$ give $h_C\gtrsim_GKM=\max(K,L^2)$. Thus the overlap multiplicity of $D_j+[-1,1]$ is at most $2+(h_C+8\Lambda_GL^2+2)/h_C\lesssim_G1$.

To use this separation on $I$, choose $\chi\in\mathcal S(\R)$ with $|\chi|\ge1$ on $[0,1]$ and $\supp\wh\chi\subset[-1,1]$ (dilate and normalize the inverse transform of a smooth bump with nonzero integral), and put $\chi_I(t)=\chi((t-t_0)/T)$ and $F_j=U_Gf_j\,U_Gh$. The temporal Fourier transform of $\chi_IF_j$ is supported in $-D_j+[-T^{-1},T^{-1}]$, and $T\ge1$, so the overlap bound applies. Cauchy--Schwarz in $j$ at each temporal frequency, Plancherel in time and integration over $x$ give
\[
\Big\|\sum_jF_j\Big\|^2_{L^2(I\times\T^4)}\le\Big\|\sum_j\chi_IF_j\Big\|^2_{L^2(\R\times\T^4)}\lesssim_G\sum_j\|\chi_IF_j\|^2_{L^2(\R\times\T^4)}.
\]
The decay of the cutoff returns us to intervals of exactly the length covered by the linear estimate:
\[
\|\chi_IF_j\|^2_{L^2(\R\times\T^4)}\lesssim_\chi\sum_{k\in\Z}(1+|k|)^{-4}\|F_j\|^2_{L^2((I+kT)\times\T^4)}.
\]
On every translate the bracket in \eqref{eq:L4} is uniformly bounded at the scales $L$ and $4L$. By Lemma~\ref{lem:slab} the strip has at most $101ML^3$ points, so its $L^4$ estimate costs $L^{1/2}(M/L)^{\delta_1}$. For $h$ use a cube of side $4L$ containing $B_{2L}$, at cost $O(L^{1/2})$. H\"older now gives
\[
\|U_Gf_j\,U_Gh\|_{L^2((I+kT)\times\T^4)}\lesssim L(M/L)^{\delta_1}\|f_j\|_2\|h\|_2.
\]
The time translates contribute the finite sum of the decay weights. The strips partition each cube and the cubes are disjoint, so $\sum_C\sum_j\|P_{R_j}f_C\|_2^2=\|f\|_2^2$. Combining the two orthogonality estimates proves \eqref{eq:bilinear}, since $M/L=\max(1/L,L/K)$.
\end{proof}

Theorem~\ref{thm:bilinear} is the case $p=p_0$, $|J|\le L^{\gamma_0}$ of Proposition~\ref{prop:bilinear}: for a positive definite $G$ of finite projective type and $0<\gamma_0<\Gamma_{p_0}(Q)$, Corollary~\ref{cor:bridge}(ii) gives $\LT_{p_0,\gamma_0}$ and $\gamma_0<2(p_0-3)$, and on $|J|\le L^{\gamma_0}$ the bracket in \eqref{eq:bilinear} is at most two.

\begin{corollary}\label{cor:bilinear}
Assume $\LT_{p,\gamma_0}$ with $3<p<4$ and $0<\gamma_0<2(p-3)$. Put $\delta_2=(4-p)/16$, and let $1\le L\le K$ be dyadic. If $u,v\in Y^0(J)$ have spatial Fourier support in $A_K$, $B_{2L}$, respectively, then
\begin{equation}\label{eq:bilY}
\|uv\|_{L^2(J\times\T^4)}\lesssim L(L/K+1/L)^{\delta_2}\big[1+(|J|L^{-\gamma_0})^{1/2}\big]\|u\|_{Y^0(J)}\|v\|_{Y^0(J)}.
\end{equation}
The estimate also holds with either factor conjugated.
\end{corollary}

\begin{proof}
First take $|J|\le L^{\gamma_0}$. For $L>K/16$, H\"older, \eqref{eq:L4} and \ref{F5} give the claim directly. Otherwise fix a high cube $C$ as in \eqref{eq:cubes}. Consider two unit $U^2$ atoms with profiles $a_i,b_j$ on their respective intervals $I_i,I'_j$, the Hilbert spaces of the atoms being restricted to the prescribed Fourier supports. On the common refinement their product is a product of free waves on the intervals $I_i\cap I'_j$, which are disjoint up to endpoints and of length at most $L^{\gamma_0}$. Hence \eqref{eq:bilinear} gives
\[
\sum_{i,j}\|U_Ga_i\,U_Gb_j\|^2_{L^2((I_i\cap I'_j)\times\T^4)}\lesssim L^2(M/L)^{2\delta_1}\sum_{i,j}\|a_i\|_2^2\|b_j\|_2^2\le CL^2(M/L)^{2\delta_1}.
\]
Expanding the two atomic sums gives the same bound, after taking square roots, on $U^2\times U^2$. On $U^4\times U^4$, H\"older and the first bound in \ref{F5} give a bound $\lesssim L$, since both supports lie in cubes of side at most $4L$. Since $M/L\le1$, enlarging the $U^4$ constant if necessary we may take $A_2=CL(M/L)^{\delta_1}$ and $A_2\le A_4\lesssim L$ in \ref{F6}. By \ref{F6} and $0<M/L\le1$, the $V^2\times V^2$ bound is $\lesssim L(M/L)^{\delta_1}(1+\log(L/M))^2\lesssim L(M/L)^{\delta_2}$, since $x^{\delta_1/2}(1+|\log x|)^2$ is bounded on $0<x\le1$ and $\delta_2=\delta_1/2$. Apply the estimate to the interaction profiles of $P_Cu$ and $v$. Since \eqref{eq:cubes} only uses spatial Fourier supports, it remains valid after this transfer, and \ref{F1} with the definition of the modewise norm gives
\[
\sum_C\|P_Cu\|^2_{V^2_G(J;L^2)}\lesssim\sum_C\|P_Cu\|^2_{Y^0(J)}=\|u\|^2_{Y^0(J)}.
\]
Subdivide longer intervals into pieces of length at most $L^{\gamma_0}$, using uniform boundedness of restriction on $Y^0$, and sum squares. The conjugations preserve $|uv|$.
\end{proof}

\subsection{The weighted critical estimate and the Cauchy problem}
Let $\varpi(n)=w(\jb n_G)$, where $w$ is nondecreasing on $[1,\infty)$, $w(r)\ge r$ and $w(2r)\lesssim w(r)$. The proof of Proposition~\ref{prop:trilinear} uses only that $w$ is nondecreasing and doubling; the bound $w(r)\ge r$ gives $H^\varpi\subset H^1_G$ and $X^\varpi\subset X^1$, which are used in Lemma~\ref{lem:local}. We give the weighted estimate since the multiplier used below must be controlled uniformly in its frequency parameter. A tilde on a function denotes either that function or its complex conjugate.

\begin{proposition}\label{prop:trilinear}
If $G\in\Ggood$, $I=[t_1,t_2)$ and $|I|\le1$, then
\begin{equation}\label{eq:trilinear}
\|\Il_{t_1}(\tilde u_1\tilde u_2\tilde u_3)\|_{X^\varpi(I)}\lesssim\sum_{j=1}^3\|u_j\|_{X^\varpi(I)}\prod_{\ell\ne j}\|u_\ell\|_{X^1(I)}.
\end{equation}
The constant depends only on $G$ and the doubling constant of $w$.
\end{proposition}

\begin{proof}
We use the four-dimensional frequency decomposition of \cite[Prop.~4.1]{KV}; the choice $w(r)=r$ recovers the critical cubic bound used there. Write $v_0=P_{N_0}v$ and $u_{j,N_j}=P_{N_j}u_j$. By \ref{F1} and \ref{F3}, it suffices to show
\begin{equation}\label{eq:quadrilinear}
\sum_{N_0,N_1,N_2,N_3}\Big|\int_{I\times\T^4}\bar v_0\prod_{j=1}^3\widetilde{u_{j,N_j}}\,dx\,dt\Big|\lesssim\|v\|_{Y^{1/\varpi}}\sum_{j=1}^3\|u_j\|_{Y^\varpi}\prod_{\ell\ne j}\|u_\ell\|_{Y^1}.
\end{equation}
Order the inputs by $N_1\ge N_2\ge N_3$. By conservation of momentum the two largest of the four frequencies are comparable. In particular $N_0\le12N_1$, so the cost of passing from $Y^0$ to $Y^{1/\varpi}$ on the test factor and to $Y^\varpi$ on the first input is bounded by $\sup_{\supp P_{N_0}}\varpi/\inf_{\supp P_{N_1}}\varpi\lesssim_{G,w}1$, where $\supp P_N$ denotes the support of its symbol; this holds also for the lowest dyadic block, since ellipticity compares $\jb n_G$ to the scale of its block and finitely many applications of doubling then compare the weights. Put
\[
b_0(N)=\|P_Nv\|_{Y^{1/\varpi}},\quad b_1(N)=\|P_Nu_1\|_{Y^\varpi},\quad b_2(N)=\|P_Nu_2\|_{Y^1},\quad b_3(N)=\|P_Nu_3\|_{Y^1}.
\]
The two lower inputs contribute the additional factors $N_2^{-1}$ and $N_3^{-1}$ in these norms.

\emph{The test function is at high frequency.} If $N_0\ge N_2$, then $N_0\asymp N_1$. Decompose $v_0$ and $u_{1,N_1}$ into cubes of side $N_2$. For any such cube only $O(1)$ cubes of the other factor contribute, since the sum of the two lower frequencies lies in $B_{4N_2}$; frequency reflection under conjugation preserves this count. For one pair, H\"older with exponents $10/3,10/3,10/3,10$ and Lemma~\ref{lem:Lr} bound the coefficient of the four $Y^0$ norms by $(N_2^{1/5})^3N_3^{7/5}$, which becomes $(N_3/N_2)^{2/5}$ after the two lower inputs are put in $Y^1$. Write $C\sim C'$ for the contributing pairs and let $a_C,d_{C'}$ denote the localized weighted norms of the two high factors. Both multiplicities are bounded, so Cauchy--Schwarz and \ref{F4} give $\sum_{C\sim C'}a_Cd_{C'}\lesssim b_0(N_0)b_1(N_1)$. The two high indices differ by only boundedly many dyadic steps. For the low pair write $N_3=2^{-k}N_2$; Cauchy--Schwarz at each fixed $k$ gives
\[
\sum_{N_3\le N_2}(N_3/N_2)^{2/5}b_2(N_2)b_3(N_3)\le\sum_{k\ge0}2^{-2k/5}\|b_2\|_{\ell^2}\|b_3\|_{\ell^2},
\]
each sequence being extended by zero below scale one.

\emph{Two inputs are at high frequency.} If $N_0<N_2$, then $N_1\asymp N_2$. The same H\"older exponents, now on the full frequency balls, give $N_0^{1/5}N_1^{1/5}N_2^{1/5}N_3^{7/5}$, which after division by $N_2N_3$ is at most $C(N_0/N_1)^{1/5}(N_3/N_1)^{2/5}$. For a fixed $N_1$ and each $\alpha>0$ we have $\sum_{D\le N_1}(D/N_1)^\alpha b(D)\le(1-2^{-2\alpha})^{-1/2}\|b\|_{\ell^2}$. Use this first on $b_0$ with $\alpha=1/5$, then on $b_3$ with $\alpha=2/5$. The two remaining sequences are at comparable scales and sum by Cauchy--Schwarz.

In both cases the $\ell^2$ norm of each sequence is bounded by the full weighted norm, since the dyadic cutoffs have bounded overlap at every Fourier mode. Permuting the inputs proves \eqref{eq:quadrilinear}. Finally, apply \ref{F3} first to spatially truncated inputs. Their Duhamel terms converge in $X^\varpi$ by \eqref{eq:quadrilinear} and multilinearity, and the limit has the required nonlinearity because $X^1\hookrightarrow L^\infty_tH^1_G\hookrightarrow L^\infty_tL^4_x$.
\end{proof}

\begin{lemma}\label{lem:local}
Let $G\in\Ggood$ and $\varpi$ be as above. A solution of the equation in \eqref{eq:nls} on an interval $J$ is a function $u\in C(J;H^1_G)\cap X^1_{\loc}(J)$ with $u(t)=U_G(t-c)u(c)-i\Il_c(|u|^2u)(t)$ for all $c\le t$ in $J$.
\begin{enumerate}[label=(\roman*)]
\item The weighted trilinear and dual estimates \eqref{eq:trilinear} and \eqref{eq:quadrilinear} hold on intervals of length at most one.
\item There is $\eps_\varpi>0$, depending only on $G$ and the doubling constant, and nonincreasing in the latter, such that for $\|f\|_{H^1_G}\le\eps_\varpi$, $f\in H^\varpi$, the solution with $u(t_0)=f$ exists on $I=[t_0,t_0+1]$, is unique among solutions on $I$ with $u(t_0)=f$, and satisfies $\|u\|_{X^\varpi([t_0,t_0+1))}\le2\|f\|_{H^\varpi}$.
\item On this interval, for data $f,g\in H^\varpi$ with $\|f\|_{H^1_G},\|g\|_{H^1_G}\le\eps_\varpi$, the solution map obeys
\[
\|u-v\|_{X^\varpi}\lesssim(1+\|f\|_{H^\varpi}+\|g\|_{H^\varpi})\|f-g\|_{H^\varpi},\qquad(u(t_0),v(t_0))=(f,g).
\]
It is continuous into $C(J;H^\varpi)$ on every bounded interval on which the $H^1_G$ norms of the solutions remain below $\eps_\varpi$.
\end{enumerate}
\end{lemma}

\begin{proof}
Part (i) is Proposition~\ref{prop:trilinear} and its proof. For (ii) use the map $\Phi(u)=U_G(t-t_0)f-i\Il_{t_0}(|u|^2u)$ on the closed set
\[
\|u\|_{X^1}\le2\|f\|_{H^1_G},\qquad\|u\|_{X^\varpi}\le2\|f\|_{H^\varpi},
\]
with the $X^1$ distance. This set is complete: convergence in $X^1$ gives convergence in $U^2$ in each mode, and the second bound passes to the limit by Fatou's lemma. By \ref{F2} and \eqref{eq:trilinear}, the nonlinear term is bounded in $X^\varpi$ by $C\|u\|^2_{X^1}\|u\|_{X^\varpi}$, and expanding the cubic difference shows that its Lipschitz constant in the $X^1$ distance is $O(\eps_\varpi^2)$. The same estimates at weight $\jb n_G$ prove invariance and contraction if $\eps_\varpi$ is small enough. For continuity through the right endpoint, truncate all three inputs of the Duhamel term to finitely many modes; the resulting forcing is integrable in time with values in a finite-dimensional space, so its Duhamel integral is continuous up to that endpoint. The trilinear estimate gives convergence in $X^\varpi$ as the frequency cutoff tends to infinity, and by \ref{F1} the convergence is uniform in $H^\varpi$.

For uniqueness in $C_tH^1_G\cap X^1$, one can restrict the difference estimate to the right of any common small trace. Indeed $\limsup_{h\downarrow0}\|w\|_{X^1([c,c+h))}\le\|w(c)\|_{H^1_G}$: approximate the interaction profile by finitely many modes with step coefficients; such an approximation is constant on a right neighborhood of $c$, and restriction contracts the $U^2$ norm. At any time where two solutions agree with small trace, both norms on a sufficiently short right interval are therefore small enough to absorb the difference term. On the unit interval in (ii) the constructed solution has critical norm at most $2\eps_\varpi$, and the threshold can be chosen with a fixed margin for this factor. Continuity of the trace and this rightward extension give uniqueness by continuation. For (iii), write $z=u-v$. The critical difference bound and (i) give
\begin{align*}
\|z\|_{X^1}&\le2\|f-g\|_{H^1_G},\\
\|z\|_{X^\varpi}&\le\|f-g\|_{H^\varpi}+C\eps_\varpi^2\|z\|_{X^\varpi}+C\eps_\varpi(\|u\|_{X^\varpi}+\|v\|_{X^\varpi})\|z\|_{X^1}.
\end{align*}
Absorb the second term, use (ii), and iterate over finitely many unit intervals. The corresponding backward estimates follow by time reversal and complex conjugation.
\end{proof}

\begin{proposition}\label{prop:GWP}
Let $G\in\Ggood$ and $\sigma\ge1$. There exists $\eta_{\mathrm{GWP}}=\eta_{\mathrm{GWP}}(G,\sigma)>0$ such that each $f\in H^\sigma_G$ with $E_G(f)\le\eta^4$ and $0<\eta\le\eta_{\mathrm{GWP}}$ gives a unique global solution $u\in C(\R;H^\sigma_G)\cap X^1_{\loc}$ of \eqref{eq:nls}. Mass and energy are conserved, and $\sup_t\|u(t)\|_{H^1_G}\le C_H\eta$ with $C_H=1$.
\end{proposition}

\begin{proof}
Apply Lemma~\ref{lem:local} with $\varpi(n)=\jb n_G^\sigma$. Conservation follows by approximation on the local interval: for data in $H^4_G$ differentiation and integration by parts give the two conservation laws. Sharp Fourier truncations of $f$ have the same $H^1_G$ upper bound and converge in $H^1_G$. Taking the local threshold also below the one for $H^4_G$, part (iii) at weight $\jb n_G$ gives convergence in $C_tH^1_G$, and hence in $C_tL^4_x$.

Finally, whenever $E_G(h)\le\eta^4$ and $\eta\le1$, the gradient term is at most $2\eta^4$ and H\"older gives $\|h\|_2^2\le(2\pi)^2\|h\|_4^2\le2(2\pi)^2\eta^2$. Consequently
\[
\|h\|^2_{H^1_G}\le(2\pi)^{-4}\big(2\eta^4+2(2\pi)^2\eta^2\big)\le\eta^2.
\]
The local construction can therefore be restarted on each unit interval, in either time direction, with the same small threshold. Since $\|v\|_{U^2([a,c))}\le\|v\|_{U^2([a,b))}+\|v\|_{U^2([b,c))}$ for $a<b<c$ (extend each piece by zero), the solution lies in $X^1(I)$ for every bounded interval $I$.
\end{proof}

\section{Modified energy and its increment}\label{sec:energy}

We take the conserved energy as the starting point and add a quadratic term supported above a frequency $N$. At those frequencies its size records the higher Sobolev norm. We first compute its variation, then specify the spacetime bounds under which the variation is small on one interval of length $N^\gamma$.

\subsection{The modified energy and the quartic variation}
We use the multiplier $\D=\D_{N,s}$ and the symbols $\dd$, $W$, $R$ of Definition~\ref{def:mult}, with $r_n=\jb n_G$.

\begin{definition}\label{def:modenergy}
Fix $s>1$ and a dyadic $N\ge2$. The modified energy of the cubic equation \eqref{eq:nls} is
\begin{equation}\label{eq:modenergy}
F_\D(u)=\frac{(2\pi)^4}{2}\|\D u\|^2_{H^1_G}+\frac14\|u\|_4^4=E_G(u)+\frac12M(u)+\frac{(2\pi)^4}{2}\sum_nR(n)|\wh u(n)|^2.
\end{equation}
\end{definition}

Indeed, by Parseval's identity \eqref{eq:fourier}, $\frac{(2\pi)^4}{2}\sum_nr_n^2|\wh u(n)|^2=\frac12M(u)+\frac12\int_{\T^4}(G\nabla u)\cdot\overline{\nabla u}\,dx$; subtracting this from the weighted quadratic term gives the last sum in \eqref{eq:modenergy}.

\begin{lemma}\label{lem:W}
Uniformly for dyadic $N\ge2$, one has $W(n)\ge r_n^2$ and $W(n)\asymp_sr_n^2+N^{-2(s-1)}r_n^{2s}$. Consequently,
\begin{equation}\label{eq:F-equiv}
\frac{(2\pi)^4}{2}\|\D u\|^2_{H^1_G}\le F_\D(u)\lesssim_{G,s}\|u\|^2_{H^1_G}+N^{-2(s-1)}\|u\|^2_{H^s_G}+\|u\|^4_{H^1_G}.
\end{equation}
\end{lemma}

\begin{proof}
Apply \eqref{eq:mu-bounds} to $y=r_n/N$ and use the embedding $H^1_G(\T^4)\hookrightarrow L^4(\T^4)$. In particular $r_n\dd(n)$ satisfies the hypotheses of Lemma~\ref{lem:local}, with doubling constant independent of $N$.
\end{proof}

The choice of energy in \eqref{eq:modenergy} keeps the quartic term of the conserved energy. Thus its derivative comes entirely from the high frequency quadratic correction. Write $\Sigma=\{n_1-n_2+n_3-n_4=0\}$ and, for a symbol $A$, put $\Delta A=A(n_1)-A(n_2)+A(n_3)-A(n_4)$. Let $\Omega=\Delta Q_G$ and $\mathcal P=\wh u(n_1)\overline{\wh u(n_2)}\wh u(n_3)\overline{\wh u(n_4)}$.

\begin{lemma}\label{lem:quartic}
For any solution $u\in C(J;H^\sigma_G)$ with $\sigma\ge s+2$, one has
\begin{equation}\label{eq:quartic}
\frac{d}{dt}F_\D(u(t))=-\frac{(2\pi)^4}{4}\operatorname{Im}\sum_\Sigma\Delta R\,\mathcal P.
\end{equation}
\end{lemma}

\begin{proof}
Writing $\mathcal N=|u|^2u$, the Fourier equation gives $\partial_t|\wh u(n)|^2=2\operatorname{Im}(\wh{\mathcal N}(n)\overline{\wh u(n)})$. By conservation in \eqref{eq:modenergy}, only the $R$-term contributes, giving $(2\pi)^4\operatorname{Im}\sum_\Sigma R(n_4)\mathcal P$. Write $A_j=\operatorname{Im}\sum_\Sigma R(n_j)\mathcal P$. Interchanging the barred slots, or the unbarred slots, preserves the product. The permutation interchanging slots one and two and also slots three and four conjugates it and preserves the summation set. Hence
\[
A_2=A_4,\qquad A_1=A_3=-A_4,\qquad\operatorname{Im}\sum_\Sigma\Delta R\,\mathcal P=A_1-A_2+A_3-A_4=-4A_4.
\]
This proves the normalization and sign in \eqref{eq:quartic}.

For convergence, the two largest brackets on $\Sigma$ are comparable, so $\max_jr_{n_j}^{2s}$ splits into order-$s$ weights on two factors, in $\ell^2$, with $\ell^1$ on the others. As $H^\sigma_G$ is an algebra and $\sigma>2$, $u$ and $\mathcal N$ are bounded in $H^\sigma_G$ on compact time intervals. Their Fourier tails tend to zero uniformly there by continuity, which justifies the differentiation.
\end{proof}

On an interaction with a large phase, one can integrate the high part of \eqref{eq:quartic} by parts in time. We use the normal-form correction in the sense of \cite{CKSTT08,CKO12}.

\begin{lemma}\label{lem:normalform}
For $u$ as above, let $\chi$ be a real time-independent cutoff bounded by one on $\Sigma$, supported where $|\Omega|\ge cr_{n_1}^2$. On its support decompose $\Delta R=\Delta_1+\Delta_2$, with real time-independent symbols and $|\Delta_1|\lesssim W(n_1)+W(n_3)$. Define the quotient below to be zero off the support of $\chi$, and set
\begin{equation}\label{eq:C4}
\mathcal C_4=\frac{(2\pi)^4}{4}\operatorname{Re}\sum_\Sigma\frac{\chi\Delta_1}{\Omega}\mathcal P.
\end{equation}
Then
\begin{equation}\label{eq:normalform}
\frac{d}{dt}(F_\D+\mathcal C_4)=-\frac{(2\pi)^4}{4}\operatorname{Im}\sum_\Sigma\big[(1-\chi)\Delta R+\chi\Delta_2\big]\mathcal P+\mathcal R_6.
\end{equation}
Here $\mathcal R_6$ is the sum of four forms obtained from \eqref{eq:C4} by inserting $-i\wh{\mathcal N}(n_j)$ in place of $\wh u(n_j)$, with the indicated conjugation in slots two and four.
\end{lemma}

\begin{proof}
With $\mathcal P_j^{\mathrm{nl}}$ the product with $\wh u(n_j)$ replaced by $-i\wh{\mathcal N}(n_j)$ (conjugated in a barred slot), the Fourier equation gives
\[
\partial_t\mathcal P=-i\big(Q_G(n_1)-Q_G(n_2)+Q_G(n_3)-Q_G(n_4)\big)\mathcal P+\sum_{j=1}^4\mathcal P_j^{\mathrm{nl}}.
\]
As the symbols in \eqref{eq:C4} are independent of time and $\operatorname{Re}(-iz)=\operatorname{Im}z$, this cancels the $\chi\Delta_1$ term in \eqref{eq:quartic}. The four nonlinear derivatives give $\mathcal R_6$. Termwise differentiation is justified as before: the quotient is $O(\max_jr_{n_j}^{2s})$, the linear contributions cost $O(\max_jr_{n_j}^{2s+2})$, absorbed by weights $s+1$ on the two largest inputs, and the nonlinear terms use $\mathcal N\in C(J;H^\sigma_G)$.
\end{proof}

\begin{lemma}\label{lem:C4}
Suppose $\min(r_{n_1},r_{n_3})\ge4\max(r_{n_2},r_{n_4})$ on the support of $\chi$, and take $\Delta_1=R(n_1)+R(n_3)$. Then
\begin{equation}\label{eq:C4-symbol}
\Omega\ge\tfrac12r_{n_1}^2,\qquad\tfrac12r_{n_1}\le r_{n_3}\le2r_{n_1},\qquad|\Delta_1/\Omega|\lesssim_s\dd(n_1)\dd(n_3),
\end{equation}
and
\begin{equation}\label{eq:C4-bound}
|\mathcal C_4(u)|\lesssim_{G,s}\|\D u\|^2_{H^1_G}\|u\|^2_{H^1_G}.
\end{equation}
The corresponding estimates hold with the two pairs interchanged and the sign of $\Omega$ reversed.
\end{lemma}

\begin{proof}
The constants in $r_n^2=1+Q_G(n)$ cancel in $\Delta Q_G$, so $\Omega\ge(1-2/16)r_{n_1}^2$. From $n_3=-n_1+n_2+n_4$ and the triangle inequality for $Q_G^{1/2}$ we get $r_{n_3}\le r_{n_1}+r_{n_2}+r_{n_4}\le2r_{n_1}$, and conversely. The doubling bound in \eqref{eq:mu-bounds} now gives $\dd(n_3)\asymp_s\dd(n_1)$, proving the symbol estimate. For \eqref{eq:C4-bound}, take absolute values: by Fourier inversion and H\"older the sum is bounded by the product of the squared $L^4$ norms of the series with coefficients $|\wh u(n)|$ and $\dd(n)|\wh u(n)|$, and Sobolev embedding gives the result.
\end{proof}

\subsection{A polynomial bound from a single time interval}

\begin{definition}\label{def:AC}
For a fixed $G,s,\gamma$ we write $\AC(G,s,\gamma)$ if there exist a dyadic $N_0\ge2$, a nonincreasing positive function $\eta_{\AC}(C_b)$ and a nondecreasing function $\CAC(C_b)$ for $C_b\ge1$ with the following property. On every interval $J$ of length at most $N^\gamma$, for every dyadic $N\ge N_0$ and every solution $u\in C(J;H^s_G)\cap X^1_{\loc}(J)$ satisfying
\[
E_G(u)\le\eta^4,\qquad0<\eta\le\eta_{\AC}(C_b),\qquad\sup_{t\in J}\big(\|u(t)\|_{H^1_G}+\|\D u(t)\|_{H^1_G}\big)\le C_b\eta,
\]
one has $\sup_{t_0,t_1\in J}|F_\D(u(t_1))-F_\D(u(t_0))|\le\CAC(C_b)\eta^4$.
\end{definition}

\begin{proposition}\label{prop:poly}
Let $G\in\Ggood$, $s>1$, $\gamma>0$ and assume $\AC(G,s,\gamma)$. There exists $\eta_*>0$ such that if $f\in H^s_G$ and $E_G(f)\le\eta_*^4$, the global solution with initial data $f$ satisfies
\begin{equation}\label{eq:poly}
\|u(t)\|_{H^s_G}\le C_{G,s,\gamma,f}\jb t^{(s-1)/\gamma},\qquad t\in\R.
\end{equation}
\end{proposition}

\begin{proof}
Put $\eta=E_G(f)^{1/4}$ and suppose $\eta>0$, the zero case being immediate. Choose a dyadic $N_f\ge N_0$ so that $N_f^{-(s-1)}\|f\|_{H^s_G}\le\eta$. For $N\ge N_f$, the high-frequency part on the right of \eqref{eq:F-equiv} is at most $\eta^2$. The conserved energy and Proposition~\ref{prop:GWP} also give $\sup_t\|u(t)\|_{H^1_G}\le\eta$. Thus $F_{\D_{N,s}}(f)\le B\eta^2$ whenever $N\ge N_f$, with $B\ge1$ depending only on $G,s$.

Fix one such $N$. We claim that $F_{\D_{N,s}}(u(t))\le3B\eta^2/2$ for $|t|\le N^\gamma$. Until a first crossing of $2B\eta^2$ in either time direction, \eqref{eq:F-equiv} gives $\|\D u(t)\|_{H^1_G}\le2(2\pi)^{-2}\sqrt B\,\eta$. Fix $C_b=1+2(2\pi)^{-2}\sqrt B$. Choose $\eta_*$ below the threshold in Proposition~\ref{prop:GWP} and $\eta_{\AC}(C_b)$ and so small that $\CAC(C_b)\eta_*^2\le B/2$. Applying Definition~\ref{def:AC} on the segment joining zero to $t$ gives the improved bound $3B\eta^2/2$. Since $\D:H^s_G\to H^1_G$ is bounded for fixed $N$, the energy is continuous, and this excludes a crossing anywhere in the window.

To estimate a given time $t$, choose the smallest dyadic scale satisfying $N\ge\max\{N_f,|t|^{1/\gamma}\}$. One interval then reaches $t$ from zero. The preceding bound and the pointwise lower estimate $W(n)\gtrsim_sN^{-2(s-1)}r_n^{2s}$ imply $\|u(t)\|_{H^s_G}\lesssim_{G,s}\eta N^{s-1}$. This is \eqref{eq:poly}.
\end{proof}

\subsection{Spacetime bounds and almost conservation}
In what follows we use the radial multiplier $\D=\D_{N,s}$ in \eqref{eq:symbols}. Write $\dd(\xi)=m_s(\jb\xi_G/N)$, $\dd_M=m_s(M/N)$ and $u_M=P_Mu$. Let $\Lambda_G$ be the largest eigenvalue of $G$, and put
\[
\vartheta_G=\frac{2^{-11}}{\sqrt{1+\Lambda_G}},\qquad\mathcal E=\{7/2,7,28/3\},\qquad b_{M,p}(I)=M^{6/p-1}\|P_M\D u\|_{L^p(I\times\T^4)}.
\]
The two estimates below will allow us to sum the differentiated energy over frequencies. Only the two largest inputs in each interaction need a square-summable bound.

\begin{definition}\label{def:LTS}
We say that $\LTS(G,s,\gamma)$ holds if there are a dyadic $N_0'$, a nonincreasing threshold $\eta_{\LTS}(C_b)>0$ and a nondecreasing constant $\Cenv(C_b)$ with the following property. Let $C_b\ge1$, $N\ge N_0'$ be dyadic, and let $u\in C(J;H^s_G)\cap X^1_{\loc}(J)$ solve \eqref{eq:nls} on an interval of length at most $N^\gamma$. Assume
\[
E_G(u)\le\eta^4,\qquad\sup_{t\in J}\big(\|u(t)\|_{H^1_G}+\|\D u(t)\|_{H^1_G}\big)\le C_b\eta,\qquad0<\eta\le\eta_{\LTS}(C_b).
\]
Then for each $p\in\mathcal E$ we require
\begin{align}
\Big(\sum_{M\ge\vartheta_GN}b_{M,p}(J)^2\Big)^{1/2}&\le\Cenv(C_b)\eta,\label{eq:LTS-sum}\\
b_{M,p}(I)&\le\Cenv(C_b)\eta\qquad(I\subset J,\ |I|\le M^\gamma,\ M\ge1).\label{eq:LTS-window}
\end{align}
\end{definition}

All frequency sums in this section run over dyadic integers.

\begin{theorem}\label{thm:AC}
Fix $s>1$, $0<\gamma<1$ and $G\in\Ggood$. If $\LTS(G,s,\gamma)$ holds, then the almost conservation property $\AC(G,s,\gamma)$ holds for $\D_{N,s}$.
\end{theorem}

\subsection{Summation of the energy increment}

\begin{proof}[Proof of Theorem~\ref{thm:AC}]
We first work with a solution of regularity $m=\max\{4,s+2\}$ and estimate the increment between any two times in $J$. We abbreviate $b_{M,p}(J)$ to $b_{M,p}$. By covering $J$ with intervals of length at most $M^\gamma$, \eqref{eq:LTS-window} gives
\begin{equation}\label{eq:cover}
b_{M,p}\lesssim\Cenv(C_b)\eta\max(1,N/M)^{\gamma/p}.
\end{equation}
By Lemma~\ref{lem:translations}, a translated shell at scale $M$ has $L^p$ norm at most $C\dd_M^{-1}M^{1-6/p}b_{M,p}$. Applying $R(D)$ to it multiplies this upper bound by $M^2\dd_M^2$. The powers and the price of covering a short window are
\[
\begin{array}{c|ccc}
p&7/2&7&28/3\\\hline
1/p&2/7&1/7&3/28\\
1-6/p&-5/7&1/7&5/14\\
\gamma/p&2\gamma/7&\gamma/7&3\gamma/28.
\end{array}
\]
In the quartic identity \eqref{eq:quartic}, order the four dyadic scales by $H\ge H'\ge P\ge L$. Momentum conservation gives $H'\ge H/12$, since for $H>1$ the largest Fourier vector has length at least $H/2$ and the other three have total length at most $6H'$. Since $R$ vanishes on $\{\jb n_G\le N\}$, every contributing block satisfies $H>N/(4\sqrt{\Lambda_G})$ for $N\ge2$. In particular, $H,H'\ge\vartheta_GN$. Fix $C_0\ge2^{10}$ sufficiently large in terms of the ellipticity constants of $G$.

\emph{Three comparable frequencies.} Suppose $P\ge H/C_0$. Expand $\Delta R$ into its four terms and put the three largest inputs in $L^{7/2}_{t,x}$ and the last in $L^7_{t,x}$. Here and below $q_j\in\mathcal E$ is the exponent of the $j$-th input; $3(2/7)+1/7=1$. An $R$ on any input costs at most $H^2\dd_H^2$, and the two high input weights absorb $\dd_H^2$. By Lemma~\ref{lem:translations}, the block is bounded by
\[
CH^2(HH'P)^{-5/7}L^{1/7}\prod_jb_{M_j,q_j}\lesssim(L/H)^{1/7}\prod_jb_{M_j,q_j}.
\]

\emph{Two high frequencies with opposite signs.} Now $P<H/C_0$. Take the high slots to be $1,2$, so $k=n_1-n_2=n_4-n_3$ has size $O(P)$. A term with $R$ on either low input costs at most $P^2\dd_P^2$, the two high factors absorb $\dd_P^2$, and $P^2(HH'P)^{-5/7}L^{1/7}\lesssim(P/H)^{9/7}(L/H)^{1/7}$; with the same exponents it is bounded by
\[
C(P/H)^{9/7}(L/H)^{1/7}\prod_jb_{M_j,q_j}.
\]
For the remaining difference use
\[
R(n_1)-R(n_2)=\int_0^1k\cdot\nabla R(n_2+\theta k)\,d\theta.
\]
Its size is $O(H^2\dd_H^2P/H)$. With smooth enlarged cutoffs on the two high annuli, the segment stays at distance $\gtrsim H$ from zero for $|n_j|\le4M_j$, $j=3,4$. A scaled derivative in a low variable costs at most $4P$ on $k$ and gains $P/H$ on $\nabla R$, and one in the high variable costs a constant. So, by Lemma~\ref{lem:mult}, every rescaled derivative in $n_2,n_3,n_4$ at scales $H,M_3,M_4$ required by Lemma~\ref{lem:translations} is bounded by $CH^2\dd_H^2(P/H)$, and Lemma~\ref{lem:translations} reduces the estimate to H\"older on translated factors:
\[
CH^2(P/H)(HH'P)^{-5/7}L^{1/7}\prod_jb_{M_j,q_j}\lesssim(P/H)^{2/7}(L/H)^{1/7}\prod_jb_{M_j,q_j}.
\]

\emph{Two high frequencies with the same sign.} Take the two high slots to be $1,3$; the reversed case follows by conjugation. The low $R$ terms have just been estimated. On the high terms use the normal form \eqref{eq:normalform} with $\Delta_1=R(n_1)+R(n_3)$. Here we fix the threshold of Definition~\ref{def:AC}: let $N_0\ge N_0'$ be dyadic, with $N_0'$ as in Definition~\ref{def:LTS}, and so large in terms of $G$ that for $N\ge N_0$ every such block with $P<H/C_0$ satisfies $\min(r_{n_1},r_{n_3})\ge4\max(r_{n_2},r_{n_4})$ on its support. Such an $N_0$ exists, the only obstruction being the additive constant in $r_n^2=1+Q_G(n)$. With $\lambda_G$ the smallest eigenvalue of $G$, on such a block $|n_1|,|n_3|\ge H/24$ and $|n_2|,|n_4|\le2P<2H/C_0$, so $r_{n_1}^2,r_{n_3}^2\ge1+\lambda_GH^2/576$ and $r_{n_2}^2,r_{n_4}^2\le1+4\Lambda_GH^2/C_0^2$; as $C_0$ is large in terms of $G$ and $H>N/(4\sqrt{\Lambda_G})$, the first bound is at least sixteen times the second once $N$ is large in terms of $G$. Let $\chi$ be the sum of $\psi_{M_1}(n_1)\psi_{M_2}(n_2)\psi_{M_3}(n_3)\psi_{M_4}(n_4)$ over these blocks, where $\psi_M$ is the symbol of $P_M$. It is real and takes values in $[0,1]$, since the $\psi_M$ are nonnegative and sum to one, and it satisfies the hypothesis of Lemma~\ref{lem:C4}, which gives $\Omega\ge\tfrac12r_{n_1}^2\gtrsim_GH^2$ on its support. Thus \eqref{eq:C4-bound}, applied to this single cutoff $\chi$ before taking absolute values of its Fourier coefficients, bounds both time endpoints by $C(C_b\eta)^4$.

In the remaining time integral one slot of the quartic form contains a projection of $|u|^2u$. Fix the three surviving dyadic slots. If the cubic occupies a high slot, the other high frequency fixes its output scale within a factor of $12$. If it occupies a low slot, the two high scales already determine $H$, and the condition on the replaced slot is exactly $M_i<H/C_0$, and we sum in $M_i$ here: with $D$ the largest dyadic member of the range, \eqref{eq:LP} and telescoping give
\[
\sum_{1\le M_i<H/C_0}\psi_{M_i}(\xi)=\psi_0(\xi/D),
\]
with $\psi_M$ the symbol of $P_M$ as above ($P_1$ inhomogeneous). The two surviving high scales and the normal-form quotient are fixed throughout this sum. This is one smooth projection with an $L^1$ kernel bound independent of $D$; absolute values on each shell would cost a logarithm.

For the multiplier after this summation, use $n_2,n_3,n_4$ as independent variables, $n_1=n_2-n_3+n_4$, let the low scales be $h_2,h_4$ ($D$ for a summed slot), and insert enlarged annular cutoffs on $n_1,n_3$; for $|n_j|\le4h_j$ the lower bound for $\Omega$ persists after increasing $C_0$. Here
\[
\Omega=2(n_3-n_2)^{\mathsf T}G(n_3-n_4),
\]
with first and second derivatives $O_G(H)$ and $O_G(1)$ and no higher ones, so a derivative of order $j$ of the reciprocal is $O_{G,j}(H^{-2-j})$, and normalizing at $h_2,h_4\le H$ only reduces this. Hence the quotient $\Delta_1/\Omega$, with these cutoffs, satisfies Lemma~\ref{lem:translations} at scales $(h_2,H,h_4)$ with $A\lesssim\dd_H^2$; for a smooth extension replace $1/\Omega$ by $H^{-2}g(\Omega/H^2)$, with $g(z)=1/z$ for $|z|\ge c_G$ and $g$ smooth near zero. We are left with three translated factors and one translated, projected cubic product.

Let $S_1\ge\dots\ge S_6$ be the six input scales after decomposing the cubic. A surviving high frequency gives $S_1\ge H/12$, and the six-frequency momentum identity gives $S_2\ge S_1/20$. Thus both high inputs exceed $\vartheta_GN$, and their weights absorb $\dd_H^2$. Assign $7/2$ to these inputs and $28/3$ to the other four. If $1/r$ is the sum of the three reciprocals assigned to the cubic input, then
\[
\frac1r\le\frac27+\frac27+\frac3{28}=\frac{19}{28}<1,\qquad2\cdot\frac27+4\cdot\frac3{28}=1.
\]
At each time Young's inequality bounds the projected product on $L^r_x$ by the unprojected one, whatever the bandwidth; H\"older in time gives its $L^r_{t,x}$ bound, which translations preserve. H\"older on the four resulting factors gives
\[
C(S_1S_2)^{-5/7}\prod_{j=3}^6S_j^{5/14}\prod_{j=1}^6b_{S_j,q_j}\lesssim\prod_{j=3}^6(S_j/S_1)^{5/14}\prod_{j=1}^6b_{S_j,q_j}.
\]
For fixed input scales and slots the three surviving shells are fixed, so all intermediate scales are accounted for.

It remains to sum these bounds. At a smaller input with scale $M$ and largest input $S\gtrsim_GN$, \eqref{eq:cover} costs at most $C(S/M)^{\gamma/p}\Cenv(C_b)\eta$. The quartic estimates retain the power $(1-\gamma)/7$ on $L/H$ and, when $P$ is also separated, at least $2(1-\gamma)/7$ on $P/H$. In the sextic term each of the four small inputs retains the power $\alpha=5/14-3\gamma/28>0$ on $S_j/S_1$, so for fixed $S_1$ the entire lower-frequency part of the sextic sum is bounded, after dropping the ordering restrictions, by
\[
\prod_{j=3}^6\sum_{M\le S_1}(M/S_1)^\alpha\le(1-2^{-\alpha})^{-4}.
\]
The quartic sum uses the same geometric series once or twice. When $P\ge H/C_0$ its possible labels number at most $1+\log_2C_0$. For each fixed dyadic ratio of the largest two scales, write their labels as $S$ and $2^{-\ell}S$. Restricting both to $[\vartheta_GN,\infty)$ and using Cauchy--Schwarz gives
\[
\sum_Sb_{S,7/2}b_{2^{-\ell}S,7/2}\le\sum_{M\ge\vartheta_GN}b^2_{M,7/2}.
\]
Only boundedly many values of $\ell$ occur, by the momentum constraint. The total increment is bounded by $C(C_b^4+\Cenv(C_b)^4+\Cenv(C_b)^6)\eta^4$ for $\eta\le1$.

Finally approximate the data at a fixed time by Fourier polynomials in $H^s_G$. Use the small-energy threshold at regularity $m$ and decrease $\eta$ so that the estimates above apply with $2C_b$ and $(1+\eps)\eta$ for a fixed $\eps\in(0,1]$; explicitly, we take $\eta_{\AC}(C_b)=\min\{1,\eta_{\LTS}(2C_b),\eta_{\mathrm{GWP}}(G,m)\}/(1+\eps)$, which is nonincreasing in $C_b$ as Definition~\ref{def:AC} requires. On each fixed compact interval the solutions converge in $C_tH^s_G$ by Lemma~\ref{lem:local}, and for fixed $N$ the modified energy is continuous there. Passage to the limit proves the required increment on every compact subinterval, with constants independent of $N$.
\end{proof}

\section{Long-time control of the nonlinear evolution}\label{sec:nonlinear}

\emph{Relation to the unit-interval scheme.} In Deng's argument \cite{Den19} the increment of the modified energy is estimated on each unit interval $I_m=[m,m+1)$ and summed over the $N^\gamma$ unit intervals of the window. Boratko \cite[(3.140)--(3.145)]{Bor18} identified an obstruction to this summation for the four-dimensional cubic equation (see \cite[Section~1.1]{Zhu}): one cubic interaction calls for an $\ell^{7/4}_m$ bound on two block norms, while the long-time Strichartz estimate requires $q>3$, so the summation does not close. Zhu \cite{Zhu} keeps the unit-interval increments, retains the block norms of all three inputs, and sums them over $m$ by H\"older's inequality. This leads to an $\ell^2_m$-based spacetime norm and to the square-function estimate
\[
\Big(\sum_{m}\|U_G(t)P_Kf\|^2_{L^p((I_m\cap J)\times\T^4)}\Big)^{1/2}\lesssim K^{2-6/p}\|P_Kf\|_2,\qquad |J|\le K^\gamma,
\]
for $p>3$ and $0<\gamma<1-3/p$, which is proved on almost every rectangular $\T^4$ \cite[Proposition~4.2]{Zhu}. Since $p>2$, the $\ell^2_mL^p$ norm dominates the $L^p$ norm over $J$. Zhu sums over unit intervals with an $\ell^2_m$-based norm, which is why the linear estimate there has the above form.

Our argument does not decompose the window into unit intervals when the increment is estimated. In Section~\ref{sec:energy} every input is placed in a space--time Lebesgue norm on $J$ itself, and H\"older's inequality in time is applied once on $J$. The price is that every shell must be controlled on a common long interval, the condition $\LTS(G,s,\gamma)$, which we prove in this section. Each shell $M$ is followed in the atomic norm $B_M(I)$ of \S\ref{sec:intervals}, a $U^2$-type norm on the whole interval and not a sum over unit blocks. The interaction singled out by Boratko is the near-diagonal case of Proposition~\ref{prop:forcing}, where the highest input keeps its norm $B_{M_1}(I)$ and each lower input is paired with a higher one by the bilinear estimate \eqref{eq:bilY}. The square summation in $M$ is carried out once, on $J$, in \S\ref{sec:completion}. The linear input is the $L^q$ estimate \eqref{eq:LT} on long intervals together with its bilinear consequence, and no $\ell^2_m$ square-function estimate is needed.

Let $G$ be a positive definite matrix of finite projective type, and fix a solution satisfying the assumptions of Definition~\ref{def:LTS} on $J$. By Lemma~\ref{lem:good}, $G\in\Ggood$. We use the radial multiplier throughout. We first work with smooth solutions, and approximate at the end of the proof.

Our aim is to control each shell on an interval whose length grows with its frequency, then to sum the high shells on a single interval. This organization follows Deng's treatment of the three-dimensional quintic equation \cite[Proposition~3.3]{Den19}. We use the scalar phase correction of \cite{Den19} and the observation that concentration on thin frequency sets improves the free estimate \cite[(2.14), (3.26)--(3.29)]{Den19}. That argument also collects near-resonant high frequencies in a union of strips and exploits the modulation on its complement \cite[(3.38)--(3.39) and the paragraph following (3.39)]{Den19}.

We specify the parameters once. Set
\[
\alpha_1=1/200,\qquad\alpha_2=1/100,\qquad\beta=1/2,\qquad r_*=4000,\qquad p=3r_*/(r_*-1),\qquad p_0=(3+p)/2,
\]
and put
\[
\delta=(4-p_0)/16,\qquad e(q)=\tfrac12(1-p_0/q)(1-4\alpha_2-\beta),\qquad\tau=e(4)/4.
\]
Thus $\delta$ is the constant $\delta_2$ of Corollary~\ref{cor:bilinear} with $p_0$ in place of $p$.
Fix $\gamma_0$ with $0<\gamma_0<\Gamma_{p_0}(Q)$. This is possible by Corollary~\ref{cor:bridge}, which also gives $\LT_{p_0,\gamma_0}$ and $\gamma_0<2(p_0-3)$; in particular the hypotheses of Lemma~\ref{lem:L4}(ii), Proposition~\ref{prop:bilinear} and Corollary~\ref{cor:bilinear} hold with $p_0$ in place of the exponent $p$ there. Choose $\gamma>0$ such that
\begin{equation}\label{eq:gamma}
8\gamma\le\min\{\gamma_0,\ \delta\min(\alpha_1,\tau),\ e(p),\ \alpha_2-\alpha_1-7/r_*\}.
\end{equation}
For example, $\gamma=\min\{\gamma_0/8,10^{-6}\}$ is admissible. Indeed, $\alpha_1<\tau$, and the minimum of the last three terms on the right is $e(p)>8\cdot10^{-6}$, as follows from
\[
\delta\alpha_1>1/4000,\qquad e(p)=23/800000,\qquad \alpha_2-\alpha_1-7/r_*=13/4000.
\]
Thus $\gamma$ depends on $G$ only through $\gamma_0$, that is, through a lower bound for $\Gamma_{p_0}(Q)$.
In particular $e(q)-\gamma>0$ for $q\ge p$. The gap between $\alpha_1$ and $\alpha_2$ pays for the term with one very low input in Proposition~\ref{prop:forcing}, while the inequality $2\alpha_2<\beta$ separates the phase of the two low inputs from that of the two high modes in Proposition~\ref{prop:nonres}, and $8\alpha_2+3\gamma<\beta$ makes the exponent $c_1$ there positive. Implicit constants may depend on these parameters, on $\gamma_0$ and on $G,s$.

\subsection{A phase correction and the exceptional frequencies}
Fix a dyadic $K$, put $R=K^{\alpha_2}$ and $A=K^\beta$, and let $P_{\le R}$ be the sharp Fourier projection on the ball of radius $R$. Write
\[
w=P_{\le R}u,\qquad v=u-w,\qquad c_K(t)=\frac1{(2\pi)^4}\int_{\T^4}|w(t,x)|^2\,dx,\qquad\rho=|w|^2-c_K.
\]
On an interval $I$ with left endpoint $t_I$ let $g(t)=\exp\big(2i\int_{t_I}^tc_K(t')\,dt'\big)$; changing the endpoint used to normalize $g$ multiplies it by a constant of modulus one. For $K\ge16R$ choose a real even cutoff $\Theta_K$, bounded by one, supported where $K/4\le|n|\le3K$ and equal to one within distance $2R$ of $\supp\psi_K$. Define
\[
\Psi_K=\Theta_K\D u,\qquad\mathcal C(h,f)=\D(h\D^{-1}f)-hf,\qquad\mathcal P_{\mathrm{hi}}=2w|v|^2+\bar wv^2+|v|^2v.
\]

\begin{proposition}\label{prop:gauge}
Let $K\ge16R$. Then the following identity holds on $I$.
\begin{align}
(i\partial_t+\Delta_G)(gP_K\D u)&=gP_K\D\mathcal P_{\mathrm{hi}}+F_K,\label{eq:gauged}\\
F_K&=gP_K\big(2\rho\Psi_K+w^2\overline{\Psi_K}+2\mathcal C(\rho,\Psi_K)+\mathcal C(w^2,\overline{\Psi_K})\big).\label{eq:FK}
\end{align}
\end{proposition}

\begin{proof}
Expanding according to the number of high inputs gives
\[
|w+v|^2(w+v)=|w|^2w+2|w|^2v+w^2\bar v+\mathcal P_{\mathrm{hi}}.
\]
The first term has Fourier support in the ball of radius $3R$ and disappears after applying $P_K$, and $P_Kv=P_Ku$. The mean part of the second term is therefore $2c_KgP_K\D u$ in the gauged equation, cancelled by $ig'(t)P_K\D u=-2c_K(t)g(t)P_K\D u$.

It remains to expand products with coefficients $\rho$ and $w^2$, whose Fourier supports lie in the ball of radius $2R$. For an output frequency $n'$ and a coefficient frequency $k$, the input frequency of $v$ is $n'-k$, or $k-n'$ in the conjugated product, and evenness of $\Theta_K$ gives $\Theta_K(n'-k)=\Theta_K(k-n')=1$. Inside $P_K$ we may thus replace $v$ by $\D^{-1}\Psi_K$ and $\bar v$ by $\D^{-1}\overline{\Psi_K}$, using also that the radial symbol is real and even. Writing $\D(h\D^{-1}f)=hf+\mathcal C(h,f)$ now proves both identities.
\end{proof}

The potential $\rho$ can still connect high modes of almost equal energy. We single out the possible output frequencies by setting
\[
\NK_K=A_K\cap\bigcup_{\substack{k\in\Z^4\\0<|k|\le2R}}\{n\in\Z^4:|k\cdot Gn|\le2A\}.
\]
Each slab has width $4A/|Gk|\lesssim_GA$, so Lemma~\ref{lem:slab} bounds its lattice count in a cube of side $4K$ by $C_G(A+1)K^3$; summing over $O(R^4)$ differences gives
\begin{equation}\label{eq:NK}
\#\NK_K\lesssim R^4AK^3.
\end{equation}
For low frequencies $m_1,m_2$ with nonzero difference $k=m_1-m_2$, write $n'=n+k$ for the output; the subtraction in $\rho$ removes every pair with $k=0$. Since $Q_G(n')-Q_G(n)=2k\cdot Gn+Q_G(k)$ and $Q_G(m_1)-Q_G(m_2)=2k\cdot Gm_2+Q_G(k)$, their difference is $2k\cdot G(n'-m_1)$. If $n'\in A_K\setminus\NK_K$, its absolute value exceeds $2A$ for $K\ge K_*$, since $|k\cdot Gm_1|\lesssim_GR^2=o(A)$. Increase $K_*$ so that $K\ge16R$ there as well. In the term $w^2\overline{\Psi_K}$ the momentum relation is $n'=m_1+m_2-n$, and the phase satisfies
\[
Q_G(n')+Q_G(n)-Q_G(m_1)-Q_G(m_2)\ge c_GK^2-C_GR^2\gtrsim_GK^2.
\]
Thus both leading products have a phase gap on the same regular output set.

On subintervals of length at most one, Lemma~\ref{lem:local} and the energy bound give $\|u\|_{X^1}\lesssim\eta$ and $\|\D u\|_{X^1}\lesssim C_b\eta$. The restricted $X^1$ norm is subadditive on consecutive intervals (cut off the modewise atomic extensions and use Minkowski's inequality). Hence
\begin{equation}\label{eq:crude}
\|u\|_{X^1(I)}+C_b^{-1}\|\D u\|_{X^1(I)}\lesssim(1+|I|)\eta.
\end{equation}

\begin{lemma}\label{lem:exceptional}
For $K\ge K_*$, $q\ge p$, $q<\infty$, and $|I|\le\vartheta_G^{-\gamma}K^\gamma$,
\[
K^{6/q-1}\|P_{\NK_K}P_K\D u\|_{L^q(I\times\T^4)}\lesssim_qK^{-e(q)+\gamma}C_b\eta.
\]
\end{lemma}

\begin{proof}
For data supported on $S\subset\NK_K$, interpolate \eqref{eq:loc} on the enclosing ball at $p_0$, with weight $p_0/q$, against the pointwise Cauchy--Schwarz bound $(\#S)^{1/2}\|f\|_2$. The time factor is bounded because $\gamma<\gamma_0$. Since \eqref{eq:NK} bounds the density $\#S/K^4$ by $CK^{-(1-4\alpha_2-\beta)}$, this gives
\[
\|U_G(t)f\|_{L^q(I\times\T^4)}\lesssim_qK^{2-6/q}(\#S/K^4)^{(1-p_0/q)/2}\|f\|_2\lesssim_qK^{2-6/q-e(q)}\|f\|_2.
\]
Transfer this as in Section~\ref{sec:transfer}; on the shell the $Y^0$ norm is at most $CK^{-1}$ times the $X^1$ norm, which \eqref{eq:crude} bounds by $CK^\gamma C_b\eta$. The same applies to any further restriction of the Fourier support.
\end{proof}

\subsection{The nonresonant output}

\begin{proposition}\label{prop:nonres}
Suppose $K\ge K_*$ and $|I|\le\vartheta_G^{-\gamma}K^\gamma$. For a test function $\phi\in Y^{-1}(I)$ with spatial Fourier support in $A_K\setminus\NK_K$,
\[
|\langle F_K,\phi\rangle_{I\times\T^4}|\lesssim K^{-c_1}C_b\eta^3\|\phi\|_{Y^{-1}(I)},\qquad c_1=\min\{\beta/2-3\gamma/2-4\alpha_2,\ 1-5\alpha_2-\gamma\}>0.
\]
\end{proposition}

\begin{proof}
Normalize the test function to have norm one and put $X=1+|I|$. \emph{Time localization.} The $L^\infty_tL^2_x$ bounds for $w,\Psi_K,P_K\phi$ are $C\eta$, $CK^{-1}C_b\eta$, $C_GK$, and by \eqref{eq:crude} and $Y^0\subset V^2_GL^2$ their $V^2$ bounds are at most $CX$ times these. Multiplication of either input by $g$ preserves these bounds, since for a Hilbert-valued profile $h$
\[
\|gh\|_{V^2(I)}\lesssim\|h\|_{V^2(I)}+\Var_I(g)\|h\|_{L^\infty(I)},\qquad\Var_I(g)\le2\int_Ic_K\lesssim|I|\eta^2.
\]

Extend each of the four factors by zero outside $I$; the two endpoint jumps cost at most twice the supremum norm in $V^2_G$, so we can test for a zero time frequency on the full line. Cut each free profile into modulations below and above $\lambda$ by a smooth multiplier equal to one on $[-\lambda/2,\lambda/2]$ and supported in $[-\lambda,\lambda]$; both pieces preserve spatial supports, are bounded on $L^j_tL^2_x$, $j=2,\infty$, and
\[
\|\Pi_{\ge\lambda}f\|_{L^2_{t,x}}\lesssim\lambda^{-1/2}\|f\|_{V^2_G}.
\]
Indeed $\|h(\cdot+z)-h\|^2_{L^2_tL^2_x}\le|z|\|h\|^2_{V^2}$, by integrating the variation on partitions of mesh $|z|$ over their offset, and $\int_\R|\chi_\lambda(z)||z|^{1/2}dz=\lambda^{-1/2}\int_\R|\chi(z)||z|^{1/2}dz$ for the time convolution kernel $\chi_\lambda(z)=\lambda\chi(\lambda z)$ of the low modulation cutoff. The zero extension, and both its modulation pieces, have $L^2_tL^2_x$ norm at most $C|I|^{1/2}$ times its supremum norm.

\emph{The two principal products.} In the first product of \eqref{eq:FK}, take as inputs $w,w,g\Psi_K,P_K\phi$, conjugating the second and fourth; the spatial mean is removed from the two low factors. For $\lambda=A/2$ the term with four low modulations integrates to zero: for any surviving spatial tuple the sum of the four time frequencies lies within $4\lambda$ of $Q_G(n')-Q_G(n)-Q_G(m_1)+Q_G(m_2)$, whose absolute value is strictly larger than $2A=4\lambda$, so the time Fourier transform of this product vanishes at the origin. For the second product take $gw,w,\Psi_K,P_K\phi$, conjugating the last two; the center $Q_G(n')+Q_G(n)-Q_G(m_1)-Q_G(m_2)$ has size at least $c_GK^2$.

In every surviving term put one high-modulation factor in $L^2_t$, a different factor in $L^2_t$ with its $|I|^{1/2}$ bound, and the other two in $L^\infty_t$; use the Bernstein factor $CR^2$ on each low input and pair the two high frequencies in $L^2_x$. Subtracting the spatial mean costs at most a factor two. This yields
\[
R^4|I|^{1/2}XA^{-1/2}C_b\eta^3\lesssim K^{4\alpha_2+3\gamma/2-\beta/2}C_b\eta^3.
\]

\emph{The commutators.} At output $n'$ the summand of $\wh{\mathcal C(h,f)}(n')$ is
\[
\Big(\frac{\dd(n')}{\dd(n'-k)}-1\Big)\wh h(k)\wh f(n'-k).
\]
For $|k|\le2R$ and $n'\in A_K$ the segment from $n'-k$ to $n'$ stays at distance $\asymp K$ from the origin, so Lemma~\ref{lem:mult} and the mean value theorem bound the factor in parentheses by $C|k|/K$. At each time, Cauchy--Schwarz on the low ball gives
\[
\|\wh w\|_{\ell^1}\lesssim R^2\eta,\qquad\|\wh\rho\|_{\ell^1}+\|\wh{w^2}\|_{\ell^1}\lesssim R^4\eta^2.
\]
Young's inequality for the convolution and the supremum norms of the two high factors bound the commutator pairing by $C|I|R^5K^{-1}C_b\eta^3$. Substituting $R=K^{\alpha_2}$ and $A=K^\beta$ gives $c_1$.
\end{proof}

\subsection{Frequency-dependent intervals and the two components}\label{sec:intervals}
At frequency $M$ work on intervals of length at most
\[
\ell_M=\min\{(M/\vartheta_G)^\gamma,N^\gamma\}.
\]
These lengths are nondecreasing, $\ell_M=N^\gamma$ for $M\ge\vartheta_GN$, and an interval of length at most $\ell_K$ is covered by at most $2\max(1,K/M)^\gamma$ intervals of length at most $\ell_M$. Use the gauge and exceptional set above at each scale $M\ge K_*$, and the trivial ones at the remaining scales. On a subinterval $I'\subset J$ define
\[
Y_M^{I'}=g_M^{I'}P_{\NK_M^c}P_M\D u,\qquad T_M=P_{\NK_M}P_M\D u,\qquad B_M(I)=\sup_{\substack{I'\subset I\\|I'|\le\ell_M}}\|Y_M^{I'}\|_{X^1(I')}.
\]
Here $g_M^{I'}$ is normalized at the left endpoint of $I'$, and on overlapping intervals the gauges at a fixed scale agree up to a constant phase. 

For any set $S\subset\Z^4$ and any $I'\subset I$ with $|I'|\le\ell_M$, write
\[
P_SP_Mu=\overline{g_M^{I'}}y_M+t_M,\qquad y_M=P_S\D^{-1}Y_M^{I'},\qquad t_M=P_S\D^{-1}T_M.
\]
For $q\ge p$, $q<\infty$, on $I'$ we have
\begin{align}
\|y_M\|_{Y^0}&\lesssim\dd_M^{-1}M^{-1}B_M(I),&\|y_M\|_{L^q}&\lesssim_q\dd_M^{-1}M^{1-6/q}B_M(I),\label{eq:y-bounds}\\
\|t_M\|_{Y^0}&\lesssim\dd_M^{-1}M^{-1+\gamma}C_b\eta,&\|t_M\|_{L^q}&\lesssim_q\dd_M^{-1}M^{1-6/q-c(q)}C_b\eta,\label{eq:t-bounds}
\end{align}
where $c(q)=e(q)-\gamma$. Indeed both spatial multipliers are bounded by $C\dd_M^{-1}$ on the shell; the first line follows by transferring the free bound at $p_0$ interpolated with Bernstein (Section~\ref{sec:transfer}), and for the second use \eqref{eq:crude} and the free estimate on $S\cap\NK_M$ proved in Lemma~\ref{lem:exceptional}.

\subsection{The cubic forcing estimate}
Take $K_\sharp\ge(2K_*)^{1/\alpha_1}$ and $N\ge K_\sharp/\vartheta_G$. For $K\ge K_\sharp$ split the low input in \eqref{eq:gauged} once more,
\[
w=w_1+w_2,\qquad w_1=P_{\le K^{\alpha_1}}u,\qquad w_2=P_{\{K^{\alpha_1}<|n|\le K^{\alpha_2}\}}u.
\]
Let $I\subset J$, $|I|\le\ell_K$, and put $Z=C_b\eta+\sup_MB_M(I)$.

\begin{proposition}\label{prop:forcing}
Let $\phi$ be supported in $\supp\psi_K\setminus\NK_K$ in space frequency with $\|\phi\|_{Y^{-1}(I)}\le1$. For some $c>0$,
\begin{equation}\label{eq:forcing}
|\langle gP_K\D\mathcal P_{\mathrm{hi}}+F_K,\phi\rangle|\lesssim Z^2\sum_M\mathcal K(K,M)B_M(I)+K^{-c}Z^3,
\end{equation}
where the sum runs over dyadic scales and
\[
\mathcal K(K,M)=\mathbf 1_{\{|\log_2(M/K)|\le5\}}+(K/M)^{9/7}\mathbf 1_{\{M>8K\}}.
\]
\end{proposition}

\begin{proof}
By Proposition~\ref{prop:nonres} it suffices to treat $\mathcal P_{\mathrm{hi}}$. Move $P_K\D$ onto the test function and denote the result by $h$. The shell support and the free estimate transferred to $Y^0$ give
\[
\|h\|_{Y^0(I)}\lesssim K\dd_K,\qquad\|h\|_{L^q(I\times\T^4)}\lesssim_qK^{3-6/q}\dd_K.
\]
First restrict the sum using the original spatial Fourier supports, since the gauges depend only on time. For input scales $M_1\ge M_2\ge M_3$ the output relation gives $K/2\le2(M_1+M_2+M_3)\le6M_1$, and if $M_1>16K$ it gives $M_1/2\le2K+4M_2$, hence $M_2\ge M_1/12$; this also holds when one input is conjugated. We may now take absolute values in each block and discard the scalar phases, including $g$. The bound $\dd_K\lesssim\dd_{M_1}$ absorbs the test weight, the other inverse weights are at most one, and the sharp projections defining $v,w_2$ are included in $S$ above.

\emph{One input below $K^{\alpha_1}$.} The terms containing $w_1$ have two other inputs in $v$, of scales $M_1\ge M_2>K^{\alpha_2}/2$. Cauchy--Schwarz gives $\|w_1\|_{L^\infty_{t,x}}\lesssim K^{\alpha_1}\eta$ since $\sum_{|n|\le K^{\alpha_1}}\jb n^{-2}\lesssim K^{2\alpha_1}$. Use $w_1$ in $L^{r_*}_tL^\infty_x$ and the other three factors in $L^p_{t,x}$; time H\"older is exact since $3/p+1/r_*=1$. At this exponent $3-6/p=1+2/r_*$ and $1-6/p=-1+2/r_*$, and the $L^{r_*}_t$ norm of the low input contributes $CK^{\gamma/r_*}$ in addition to its supremum bound. If $M_1\le16K$, then $M_1\asymp K$, its weight together with the test gives $CK^{4/r_*}$, and \eqref{eq:y-bounds}--\eqref{eq:t-bounds} bound the integral by
\[
CK^{\alpha_1+(4+\gamma)/r_*}M_2^{-1+2/r_*}\max(1,K/M_2)^\gamma\eta Z^2,
\]
the last factor being the cost of partitioning the interval at the $M_2$ scale. There are only boundedly many $M_1$. Since $-1+2/r_*<0$, summing from $K^{\alpha_2}/2$ upwards costs at most $CK^{\gamma-\alpha_2(1-2/r_*)}$, so the total is $O(K^{-(\alpha_2-\alpha_1)+7/r_*+2\gamma}\eta Z^2)$. If $M_1>16K$, then $M_2\ge M_1/12>K$, so the whole interval is admissible at both scales. The blocks are bounded by $CK^{\alpha_1+1+(2+\gamma)/r_*}M_1^{-2+4/r_*}\eta Z^2$, and with boundedly many $M_2$ for each $M_1$ this part sums to $CK^{\alpha_1-1+(6+\gamma)/r_*}\eta Z^2$.

\emph{High inputs above the output.} Every remaining input has scale $M_j\ge K^{\alpha_1}/2$. If $M_1>16K$, then $M_2\ge M_1/12$. Use exponent $7/2$ on $h$ and the two largest inputs, and $7$ on the smallest. The four powers of the scales are $9/7,-5/7,-5/7,1/7$, and the shorter windows of the smallest input cost $C\max(1,K/M_3)^{\gamma/7}$. Since $\max(1,K/M_3)\le M_1/M_3$ and $M_2\asymp M_1$, the factor from the four scales is bounded by
\[
K^{9/7}M_1^{-5/7}M_2^{-5/7}M_3^{1/7}\max(1,K/M_3)^{\gamma/7}\lesssim(K/M_1)^{9/7}(M_3/M_1)^{(1-\gamma)/7}.
\]
For fixed $M_1$ the $M_3$ sum is geometric and $M_2$ has boundedly many choices. If the first input is $y_{M_1}$, keep $B_{M_1}(I)$ and bound the other two factors by $CZ$. If it is $t_{M_1}$, its gain is at least $M_1^{-c(p)}$. Summation gives the second term of the kernel and an error $O(K^{-c(p)}Z^3)$.

\emph{Highest input comparable to the output.} Now $K/12\le M_1\le16K$. Split $I$ into at most $C\max(1,K/M_3)^\gamma$ intervals of length $\ell_{M_3}$ or less, so all three inputs satisfy \eqref{eq:y-bounds}--\eqref{eq:t-bounds}. Write $\Upsilon(L,H)=(L/H+1/L)^\delta$. When all inputs are regular, with $y_j=y_{M_j}$, the pairing on a piece $I_0$ is bounded, whatever the placement of the conjugations, by
\[
\|hy_2\|_{L^2(I_0\times\T^4)}\|y_1y_3\|_{L^2(I_0\times\T^4)}.
\]
By Corollary~\ref{cor:bilinear}, on each interval this gives
\[
C\Upsilon(M_2,K)\Upsilon(M_3,M_1)B_{M_1}(I)Z^2,
\]
since the bilinear prefactors $M_2M_3$ cancel the corresponding $Y^0$ weights, leaving $K/M_1=O(1)$. The time factor in \eqref{eq:bilY} is bounded on $I_0$ because $|I_0|\le\vartheta_G^{-\gamma}M_3^\gamma$ and $\gamma<\gamma_0$. For $M_2>K$, the first pair has comparable scales and the same estimate follows from the two $L^4$ bounds. For fixed $M_3$ there are $O(1+\log(16K/M_3))$ choices of $M_2$. The first gain is bounded, and the second is at most $C((M_3/K)^\delta+M_3^{-\delta})$. For the first power and $M_3\le K$, put $K/M_3=2^j$; including the cover and the count of $M_2$, the sum is bounded by
\[
C\sum_{j\ge0}(1+j)2^{-j(\delta-\gamma)}<\infty,
\]
and there are only finitely many dyadic ratios with $K<M_3\le16K$. For the second power, $M_3\ge K^{\alpha_1}/2$ gives $M_3^{-\delta}\lesssim K^{-\alpha_1\delta}$, the cover costs at most $CK^\gamma$, and the logarithmic factor contributes at most $C(1+\log K)^2K^{\gamma-\alpha_1\delta}$. This proves the near-diagonal kernel bound.

It remains to gain a power of $K$ when at least one input is exceptional. If $M_3<K^{1-\tau}$, apply the same two bilinear estimates using the $Y^0$ bound in \eqref{eq:t-bounds}. The three inputs lose at most $CK^{3\gamma}$ and the second bilinear factor gains $CK^{-\delta\min(\tau,\alpha_1)}$, since $M_3/K\le K^{-\tau}$ while $1/M_3\le2K^{-\alpha_1}$; the cover and the $O((1+\log K)^2)$ dyadic choices cost at most $CK^{2\gamma}$. If $M_3\ge K^{1-\tau}$, use four $L^4$ estimates instead. Their scale factor on each piece is $K^{3/2}(M_1M_2M_3)^{-1/2}$, so with $M_1\asymp K$ and the number of pieces we get at most
\[
C(K/M_2)^{1/2}(K/M_3)^{1/2}\max(1,K/M_3)^\gamma\lesssim K^{\tau+\gamma},
\]
and one thin input saves $K^{-(1-\tau)c(4)}$. With the $O((1+\log K)^2)\lesssim_\gamma K^\gamma$ pairs of smaller scales, the exponent is
\[
\tau+2\gamma-(1-\tau)(e(4)-\gamma)\le-e(4)/2+3\gamma,
\]
where $\tau=e(4)/4\le1/8$. Thus this part is $O(K^{-e(4)/2+3\gamma}Z^3)$. Consequently \eqref{eq:forcing} holds with
\[
c=\min\{c_1,\ \alpha_2-\alpha_1-7/r_*-2\gamma,\ c(p),\ \delta\min(\tau,\alpha_1)-5\gamma,\ e(4)/2-3\gamma\}>0.\qedhere
\]
\end{proof}

\subsection{Completion of the proof}\label{sec:completion}

\begin{theorem}\label{thm:LTS}
Let $G$ be positive definite of finite projective type, $s>1$, and let $\gamma_0$ and $\gamma$ be as in \eqref{eq:gamma}. Then the property $\LTS(G,s,\gamma)$ holds.
\end{theorem}

\begin{proof}
\emph{Uniform control on each shell.} Write $B_M(T)$ in this proof for the supremum defining $B_M(J)$ with the additional restriction $|I'|\le T$. On a unit interval the regular equation has right-hand side
\[
P_{\NK_K^c}g\big(P_K\D(|u|^2u)-2c_KP_K\D u\big).
\]
For a unit $Y^{-1}$ test function the gauged test has $Y^{-1}$ norm $O(1+\eta^2)$ by the variation estimate for $g$ in the proof of Proposition~\ref{prop:nonres}. The weighted quadrilinear estimate of Lemma~\ref{lem:local}, with weight $\varpi(n)=\jb n_G\dd(n)$ and test $\D P_KP_{\NK_K^c}(\bar g\phi)$, whose $Y^{1/\varpi}$ norm is at most the $Y^{-1}$ norm of $\bar g\phi$, and \eqref{eq:crude} bound the first term in duality by $CC_b\eta^3$. The mean term obeys the same estimate by $|c_K|\lesssim\eta^2$ and the uniform $H^1_G$ bound on $\D u$. The free evolution bound and Duhamel duality from Section~\ref{sec:transfer} therefore give $B_K(1)\lesssim C_b\eta$. For $K<K_*$ this follows directly from \eqref{eq:crude}. For $K<K_\sharp$ the window lengths are bounded, so concatenating unit intervals gives $B_K(T)\lesssim_{G,K_\sharp}C_b\eta$ for every $T$.

We next prove a bound uniform in the window length. For $K\ge K_\sharp$, \eqref{eq:gauged}, projected off $\NK_K$, and Duhamel duality give
\begin{equation}\label{eq:duhamel}
\|Y_K^I\|_{X^1(I)}\lesssim\|P_K\D u(t_I)\|_{H^1_G}+\sup_\phi|\langle gP_K\D\mathcal P_{\mathrm{hi}}+F_K,\phi\rangle|,
\end{equation}
where the tests are as in Proposition~\ref{prop:forcing}. Fix $C_0$ large compared to the constants just obtained, including the coefficient of the initial value. Suppose $B_M(T)\le C_0C_b\eta$ at every scale. Splitting an interval in two and changing gauge normalizations by constant phases yields $B_M(2T)\le2C_0C_b\eta$, so on each output interval of length at most $\min(2T,\ell_K)$ the quantity $Z$ in Proposition~\ref{prop:forcing} is at most $3C_0C_b\eta$. Since $\mathcal K$ has uniformly bounded row sums, \eqref{eq:forcing} and \eqref{eq:duhamel} improve this to
\[
B_K(2T)\le\tfrac12C_0C_b\eta+C(3C_0C_b\eta)^3\le C_0C_b\eta
\]
for $K\ge K_\sharp$ and $\eta$ sufficiently small depending on $C_b$. Starting at $T=1$ and doubling until $T\ge N^\gamma$ proves $\sup_MB_M(J)\le C_0C_b\eta$.

\emph{Square summation from a common initial time.} The preceding supremum allows a different left endpoint at each frequency, so we now use the cap on $\ell_K$. For $K\ge\vartheta_GN$ the interval $J$ itself is admissible, and restriction and constant-phase invariance show that $B_K(J)=\|Y_K^J\|_{X^1(J)}$. Put $b_K=B_K(J)$ on these indices. For $K\ge64\vartheta_GN$ every participating input in $\mathcal K$ also has $M\ge\vartheta_GN$. Thus \eqref{eq:duhamel} and \eqref{eq:forcing}, and the uniform estimate on the remaining six dyadic scales, give the componentwise inequality
\[
b\le h+\theta_\eta\mathcal Kb,\qquad\theta_\eta=C(C_0C_b\eta)^2,
\]
where $\mathcal K$ is now restricted to the high indices and one may take
\[
h_K=C\|P_K\D u(t_J)\|_{H^1_G}+CK^{-c}(C_0C_b\eta)^3+C_0C_b\eta\,\mathbf 1_{\{\vartheta_GN\le K<64\vartheta_GN\}}.
\]
By finite overlap of the shells, $c>0$, and the six scales in the indicator, $\|h\|_{\ell^2}\lesssim C_b\eta$.

In every row and column of $\mathcal K$ there are at most eleven near-diagonal terms, and the tail is bounded in either direction by $\sum_{j\ge4}2^{-9j/7}$. By Schur's test and the row bound we can shrink $\eta$ so that $\theta_\eta\mathcal K$ has norm at most $1/2$ on both $\ell^2$ and $\ell^\infty$. This plays the role of the acausal summation in \cite[Lemma~3.4]{Den19}; the positive kernel allows us to write its iteration directly. For each $j\ge1$,
\[
b\le\sum_{i=0}^{j-1}(\theta_\eta\mathcal K)^ih+(\theta_\eta\mathcal K)^jb.
\]
The final term tends to zero in $\ell^\infty$ by the uniform bound, and the series converges in $\ell^2$ to a limit that dominates $b$ coordinatewise, with $\ell^2$ norm at most $2\|h\|_{\ell^2}$. This proves the square-sum estimate without assuming that the unknown sequence is square summable.

Finally, removing the phase and applying the free estimate and Lemma~\ref{lem:exceptional}, for $q\in\mathcal E$ and $|I|\le\ell_M$,
\[
M^{6/q-1}\|P_M\D u\|_{L^q(I\times\T^4)}\lesssim B_M(I)+M^{-c(q)}C_b\eta.
\]
The uniform bound gives \eqref{eq:LTS-window}, since $|I|\le\min(M^\gamma,|J|)\le\ell_M$ for $I\subset J$; at high frequencies take $I=J$ and sum the squares, using $c(q)>0$, for \eqref{eq:LTS-sum}.

To remove the smoothness assumption, fix $N,J$ and truncate the data at the left endpoint of $J$. Apply Proposition~\ref{prop:GWP} at a fixed regularity $m\ge\max(4,s+2)$, with a margin in the energy threshold, and Lemma~\ref{lem:local} at $s$: the approximants converge in $C(J;H^s_G)$, hence in $C(J;H^1_G)$ after applying $\D$. For large truncations the hypotheses hold with doubled constants, uniformly, with a smallness threshold chosen in advance, nonincreasing in $C_b$. Each fixed Fourier shell converges uniformly on $J\times\T^4$, and Fatou's lemma passes the square sum to the limit.
\end{proof}

\begin{corollary}\label{cor:main}
Let $s>1$ and let $G$ be a positive definite real symmetric matrix of order four of finite projective type. Let $\gamma>0$ be as in \eqref{eq:gamma}, for instance $\gamma=\min\{\gamma_0/8,10^{-6}\}$ with $0<\gamma_0<\Gamma_{p_0}(Q)$. There exists $\eta_*>0$ such that data $f\in H^s_G(\T^4)$ of energy at most $\eta_*^4$ give a global solution $u\in C(\R;H^s_G)\cap X^1_{\loc}$ satisfying
\[
\|u(t)\|_{H^s_G}\le C_{G,s,f}\jb t^{(s-1)/\gamma},\qquad t\in\R.
\]
\end{corollary}

\begin{proof}
By Lemma~\ref{lem:good}, $G\in\Ggood$, and Proposition~\ref{prop:GWP} gives the global solution. The linear estimate \eqref{eq:LT} holds at $q=p_0$ by Corollary~\ref{cor:bridge}(ii). Fix $\gamma$ as in \eqref{eq:gamma}, so that $0<\gamma<1$. By Theorem~\ref{thm:LTS}, \eqref{eq:LTS-sum} and \eqref{eq:LTS-window} hold on each window of length $N^\gamma$, so Theorem~\ref{thm:AC} bounds the increment of the modified energy by $C(C_b)\eta^4$ there, that is, $\AC(G,s,\gamma)$ holds. Proposition~\ref{prop:poly} now gives the bound, with a constant depending on $\gamma$, hence only on $G,s,f$.
\end{proof}
Corollary~\ref{cor:main} is Theorem~\ref{thm:growth}.

\begin{remark}[Generic and rectangular tori]\label{rem:ae-finite}
Finite projective type holds for almost every positive definite matrix, and for almost every positive diagonal matrix. Indeed, let $k\ge1$, $A>0$ and $\nu>1+1/k$. For fixed $b\in\N$ the set of $u\in[-A,A]^k$ with $\min_{m\in\Z^k}|u-m/b|_\infty<b^{-\nu}$ has measure at most $(2Ab+3)^k(2b^{-\nu})^k\lesssim_{A,k}b^{k(1-\nu)}$, which is summable in $b$. By the Borel--Cantelli lemma, $\omega(u)\le\nu$ for almost every $u\in\R^k$, for every $\nu>1+1/k$; hence $\omega(u)\le1+1/k$ almost everywhere. For a positive definite $G$ we may divide by the entry $G_{11}>0$; the remaining nine normalized entries depend on $G$ through a submersion, so that $\omega(G)\le1+1/9$ for almost every $G$. For $G=\diag(\beta_1,\dots,\beta_4)$ the off-diagonal entries vanish, so that $\omega(G)=\omega(\beta_2/\beta_1,\beta_3/\beta_1,\beta_4/\beta_1)\le1+1/3$ for almost every $\beta\in(0,\infty)^4$. With $\beta_j=\lambda_j^{-2}$ and the change of variables $y_j=\lambda_jx_j$, Corollary~\ref{cor:main} therefore applies on almost every rectangular torus $\prod_j\R/(2\pi\lambda_j\Z)$, $\lambda\in(0,\infty)^4$.
\end{remark}


\begin{thebibliography}{99}

\bibitem{AM18}
J.~S.~Athreya and G.~A.~Margulis, Values of random polynomials at
integer points, \emph{J. Mod. Dyn.} \textbf{12} (2018), 9--16.
\href{https://arxiv.org/abs/1802.00792}{arXiv:1802.00792}.

\bibitem{BCTbin}
J.~Bennett, A.~Carbery and T.~Tao, On the multilinear restriction and Kakeya conjectures, \emph{Acta Math.} \textbf{196} (2006), 261--302. \href{https://arxiv.org/abs/math/0509262}{arXiv:math/0509262}.

\bibitem{Bor18}
M.~J.~Boratko, On the growth of Sobolev norms for the nonlinear
Schr\"odinger equation on tori and boundary unique continuation for
elliptic PDE, Ph.D. thesis, University of Massachusetts Amherst, 2018.

\bibitem{Bourgain93}
J.~Bourgain,
\newblock Fourier transform restriction phenomena for certain lattice subsets
and applications to nonlinear evolution equations. I. Schr\"odinger equations,
\newblock \emph{Geom. Funct. Anal.} \textbf{3} (1993), no.~2, 107--156.

\bibitem{Bourgain07}
J.~Bourgain,
\newblock On Strichartz's inequalities and the nonlinear Schr\"odinger
equation on irrational tori,
\newblock in \emph{Mathematical Aspects of Nonlinear Dispersive Equations},
Ann. of Math. Stud. \textbf{163}, Princeton Univ. Press, Princeton, NJ,
2007, 1--20.

\bibitem{BD}
J.~Bourgain and C.~Demeter, The proof of the $\ell^2$ decoupling conjecture, \emph{Ann. of Math.} \textbf{182} (2015), 351--389. \href{https://arxiv.org/abs/1403.5335}{arXiv:1403.5335}.

\bibitem{BD17}
J.~Bourgain and C.~Demeter, Decouplings for curves and hypersurfaces with
nonzero Gaussian curvature, \emph{J. Anal. Math.} \textbf{133} (2017),
279--311. \href{https://arxiv.org/abs/1409.1634}{arXiv:1409.1634}.

\bibitem{CKSTT02}
J.~Colliander, M.~Keel, G.~Staffilani, H.~Takaoka and T.~Tao, Almost
conservation laws and global rough solutions to a nonlinear
Schr\"odinger equation, \emph{Math. Res. Lett.} \textbf{9} (2002),
no.~5--6, 659--682.

\bibitem{CKSTT08}
J.~Colliander, M.~Keel, G.~Staffilani, H.~Takaoka and T.~Tao, Resonant
decompositions and the $I$-method for the cubic nonlinear
Schr\"odinger equation on $\mathbb R^2$, \emph{Discrete Contin. Dyn.
Syst.} \textbf{21} (2008), no.~3, 665--686.

\bibitem{CKO12}
J.~Colliander, S.~Kwon and T.~Oh, A remark on normal forms and the
``upside-down'' $I$-method for periodic NLS: growth of higher Sobolev
norms, \emph{J. Anal. Math.} \textbf{118} (2012), 55--82.

\bibitem{DY24}
M.~Deng and K.~Yang, On the growth of high Sobolev norms of the cubic
nonlinear Schr\"odinger equation on $\mathbb R\times\mathbb T$,
\emph{Differential Integral Equations} \textbf{37} (2024), no.~5--6,
337--358.

\bibitem{Den19}
Yu~Deng, On growth of Sobolev norms for energy critical NLS on
irrational tori: small energy case, \emph{Comm. Pure Appl. Math.}
\textbf{72} (2019), no.~4, 801--834.
arXiv version:
\href{https://arxiv.org/abs/1702.05617v1}{arXiv:1702.05617v1}, titled ``Growth
of higher Sobolev norms for energy critical NLS on irrational tori: small
energy case''; the numbering of statements and equations cited in this paper
refers to this version.

\bibitem{DDMYY}
Yangkendi~Deng, B.~Di, J.~Ma, D.~Yan and K.~Yang, Long-time Strichartz estimates
on 3D waveguide with applications,
\href{https://arxiv.org/abs/2601.20392}{arXiv:2601.20392}, 2026.

\bibitem{DFYZZ24}
Yangkendi~Deng, C.~Fan, K.~Yang, Z.~Zhao and J.~Zheng, On bilinear Strichartz
estimates on waveguides with applications, \emph{J. Funct. Anal.}
\textbf{287} (2024), no.~9, Paper No.~110595.
\href{https://arxiv.org/abs/2402.02916}{arXiv:2402.02916}.

\bibitem{DG19}
Yu~Deng and P.~Germain, Growth of solutions to NLS on irrational tori,
\emph{Int. Math. Res. Not. IMRN} (2019), no.~9, 2919--2950.
\href{https://arxiv.org/abs/1702.04978}{arXiv:1702.04978}.

\bibitem{DGG}
Yu~Deng, P.~Germain and L.~Guth,
\newblock Strichartz estimates for the Schr\"odinger equation on irrational tori,
\newblock \emph{J. Funct. Anal.} \textbf{273} (2017), no.~9, 2846--2869. \href{https://arxiv.org/abs/1702.05618}{arXiv:1702.05618}.

\bibitem{DGGM}
Yu~Deng, P.~Germain, L.~Guth and S.~L.~Rydin Myerson, Strichartz estimates for the Schr\"odinger equation on non-rectangular two-dimensional tori, \emph{Amer. J. Math.} \textbf{144} (2022), no.~3, 701--745. \href{https://doi.org/10.1353/ajm.2022.0014}{doi:10.1353/ajm.2022.0014}. \href{https://arxiv.org/abs/1810.05630}{arXiv:1810.05630}.

\bibitem{EMM}
A.~Eskin, G.~Margulis and S.~Mozes, Quadratic forms of signature $(2,2)$ and eigenvalue spacings on rectangular $2$-tori, \emph{Ann. of Math.} \textbf{161} (2005), 679--725. \href{https://doi.org/10.4007/annals.2005.161.679}{doi:10.4007/annals.2005.161.679}.

\bibitem{FSWW18}
C.~Fan, G.~Staffilani, H.~Wang and B.~Wilson, On a bilinear Strichartz
estimate on irrational tori, \emph{Anal. PDE} \textbf{11} (2018),
no.~4, 919--944. \href{https://arxiv.org/abs/1612.08460}{arXiv:1612.08460}.

\bibitem{Ford}
K.~Ford, \href{https://ford126.web.illinois.edu/sieve2023.pdf}{\emph{Sieve Methods}}, lecture notes, Spring 2023.

\bibitem{GMO}
L.~Guth, D.~Maldague and C.~Oh, $\ell^2$ decoupling theorem for surfaces in $\mathbb R^3$, \emph{Anal. PDE} \textbf{19} (2026), 167--202. \href{https://doi.org/10.2140/apde.2026.19.167}{doi:10.2140/apde.2026.19.167}. \href{https://arxiv.org/abs/2403.18431}{arXiv:2403.18431}.

\bibitem{HHK09}
M.~Hadac, S.~Herr and H.~Koch, Well-posedness and scattering for the
KP-II equation in a critical space, \emph{Ann. Inst. H. Poincar\'e
Anal. Non Lin\'eaire} \textbf{26} (2009), 917--941. Erratum,
\textbf{27} (2010), 971--972.

\bibitem{HR74}
H.~Halberstam and H.-E.~Richert, \emph{Sieve Methods}, London Mathematical
Society Monographs \textbf{4}, Academic Press, London, 1974.

\bibitem{HTT11}
S.~Herr, D.~Tataru and N.~Tzvetkov, Global well-posedness of the
energy-critical nonlinear Schr\"odinger equation with small initial
data in $H^1(\mathbb T^3)$, \emph{Duke Math. J.} \textbf{159} (2011),
no.~2, 329--349.

\bibitem{HTT14}
S.~Herr, D.~Tataru and N.~Tzvetkov, Strichartz estimates for partially
periodic solutions to Schr\"odinger equations in $4d$ and
applications, \emph{J. Reine Angew. Math.} \textbf{690} (2014),
65--78.

\bibitem{KV}
R.~Killip and M.~Vi\c{s}an,
\newblock Scale invariant Strichartz estimates on tori and applications,
\newblock \emph{Math. Res. Lett.} \textbf{23} (2016), no.~2, 445--472. \href{https://arxiv.org/abs/1409.3603}{arXiv:1409.3603}.

\bibitem{KO}
W.~Kim and H.~Oh, Quantitative Oppenheim in signature $(2,2)$ via determinant values, \href{https://arxiv.org/abs/2607.18037}{arXiv:2607.18037}, 2026.

\bibitem{LSW}
R.~Liang, S.~Shen and Y.~Wang, Sharp Strichartz estimates on quadratic irrational tori, \href{https://arxiv.org/abs/2609.21069}{arXiv:2609.21069}, 2026.

\bibitem{LZ}
B.~Liu and X.~Zheng, Symmetric hyperbolic Schr\"odinger equations on tori,
\href{https://arxiv.org/abs/2604.00403}{arXiv:2604.00403}, 2026.

\bibitem{NT98}
M.~Nair and G.~Tenenbaum, Short sums of certain arithmetic functions,
\emph{Acta Math.} \textbf{180} (1998), 119--144.

\bibitem{Strichartz77}
R.~S.~Strichartz, Restrictions of Fourier transforms to quadratic surfaces
and decay of solutions of wave equations, \emph{Duke Math. J.} \textbf{44}
(1977), no.~3, 705--714.

\bibitem{Zhu}
X.~Zhu, Polynomial upper bounds on Sobolev norms for the 4D energy-critical NLS
on irrational tori: the small-energy case,
\href{https://arxiv.org/abs/2612.00977}{arXiv:2612.00977}, 2026.

\end{thebibliography}
\end{document}